\documentclass[12pt, leqno]{amsart}

\usepackage{graphicx}
\usepackage{amssymb,amsmath,amsthm,amscd,accents,mathdots}
\usepackage{stackengine,scalerel}
\usepackage{mathrsfs}
\usepackage{lscape}
\usepackage{ytableau}
\usepackage{enumerate}
\usepackage[vcentermath,enableskew]{youngtab}
\usepackage{tcolorbox}

\usepackage{upgreek}
\usepackage[colorlinks=true, pdfstartview=FitV, linkcolor=blue,citecolor=blue,urlcolor=blue]{hyperref}
\usepackage{cleveref}
\usepackage{tikz}
\tikzset{dynkdot/.style={circle,draw,scale=.38}}
\usetikzlibrary{arrows.meta,arrows}
\usetikzlibrary{patterns}
\usetikzlibrary{shapes.geometric}

\tikzset{dynkdot/.style={circle,draw,scale=.38}}
\usetikzlibrary{shapes.geometric, calc}

\usepackage{bm}
\usepackage{xspace}

\usepackage[all]{xy}

\allowdisplaybreaks[3]

\newcommand{\nc}{\newcommand}
\numberwithin{equation}{section}

\nc{\hs}{\hspace*}
\nc{\ms}{\mspace}

\nc{\qR}[1]{\ttq_{\mspace{-2mu}\raisebox{-.8ex}{${\scriptstyle{#1}}$}}}

\theoremstyle{plain}
\newtheorem{lemma}{Lemma}[section]
\newtheorem{proposition}[lemma]{Proposition}
\newtheorem{theorem}[lemma]{Theorem}

\newtheorem{corollary}[lemma]{Corollary}
\newtheorem{conjecture}{Conjecture}

\theoremstyle{definition}
\newtheorem{remark}[lemma]{Remark}
\newtheorem{example}[lemma]{Example}

\newtheorem{definition}[lemma]{Definition}

\renewcommand{\le}{\leqslant}
\renewcommand{\ge}{\geqslant}

\newcommand{\seteq}{\mathbin{:=}}

\newcommand{\soplus}{\mathop{\mbox{\normalsize$\bigoplus$}}\limits}

\newcommand{\tens}{\mathop\otimes}
\newcommand{\Lto}{\longrightarrow}

\newcommand{\gmod}{\text{-}\mathrm{gmod}}

\newcommand{\gMod}{\text{-}\mathrm{gMod}}

\newcommand{\gproj}{\text{-}\mathrm{gproj}}

\newcommand{\g}{\mathfrak{g}}
\newcommand{\h}{\mathfrak{h}}
\newcommand{\n}{\mathfrak{n}}

\newcommand{\R}{\mathbb{R}}
\newcommand{\C}{\mathbb{C}}
\newcommand{\Q}{\mathbb{Q}}
\newcommand{\Z}{\mathbb{Z}\ms{1mu}}
\newcommand{\N}{\mathbb{N}\ms{1mu}}

\newcommand{\al}{\alpha}

\newcommand{\la}{\lambda}
\newcommand{\be}{\beta}

\newcommand{\La}{\Lambda}

\newcommand{\wt}{{\rm wt}}
\newcommand{\cowt}{{\rm cowt}}
\newcommand{\scowt}{\widetilde{{\rm co}}{\rm wt}}

\newcommand{\df}{{\rm def}}

\newcommand{\Hom}{\operatorname{Hom}}

\newcommand{\codeg}{\operatorname{codeg}}

\newcommand{\res}{\mathrm{res}}
\newcommand{\cont}{\mathrm{cont}}

\newcommand{\txi}{\widetilde{\xi}}

\newcommand{\frakA}{\mathfrak{A}}
\newcommand{\frakB}{\mathfrak{B}}

\newcommand{\frakN}{\mathfrak{N}}

\newcommand{\frakS}{\mathfrak{S}}

\newcommand{\frake}{\mathfrak{e}}

\newcommand{\sfA}{\mathsf{A}}
\newcommand{\sfB}{\mathsf{B}}
\newcommand{\sfC}{\mathsf{C}}

\newcommand{\sfE}{\mathsf{E}}

\newcommand{\sfN}{\mathsf{N}}

\newcommand{\sfP}{\mathsf{P}}
\newcommand{\sfQ}{\mathsf{Q}}

\newcommand{\sfS}{\mathsf{S}}

\newcommand{\sfW}{\mathsf{W}}

\newcommand{\sfe}{\mathsf{e}}

\newcommand{\sfh}{\mathsf{h}}

\newcommand{\bbA}{\mathbb{A}}

\newcommand{\bbT}{\mathbb{T}}

\newcommand{\bmu}{{\boldsymbol{\mu}}}
\newcommand{\bnu}{{\boldsymbol{\nu}}}

\newcommand{\bfa}{\mathbf{a}}

\newcommand{\bfk}{\mathbf{k}}

\newcommand{\calA}{\mathcal{A}}
\newcommand{\calB}{\mathcal{B}}

\newcommand{\calD}{\mathcal{D}}

\newcommand{\calF}{\mathcal{F}}

\newcommand{\calI}{\mathcal{I}}

\newcommand{\calL}{\mathcal{L}}

\newcommand{\calN}{\mathcal{N}}

\newcommand{\calP}{\mathcal{P}}
\newcommand{\calQ}{\mathcal{Q}}

\newcommand{\calU}{\mathcal{U}}
\newcommand{\calV}{\mathcal{V}}

\newcommand{\scrC}{\mathscr{C}}

\newcommand{\scrS}{\mathscr{S}}
\newcommand{\scrT}{\mathscr{T}}

\newcommand{\ttD}{\mathtt{D}}

\newcommand{\ttL}{\mathtt{L}}

\newcommand{\ttS}{\mathtt{S}}
\newcommand{\ttT}{\mathtt{T}}

\newcommand{\ttq}{\mathtt{q}}

\newlength{\mylength}
\newcommand*{\para}{%
  \rlap{\rotatebox{-30}{\rule[.05ex]{.4pt}{.77em}}}%
  \kern.04em%
  \rlap{\kern.36em\raisebox{0.649519052835em}{\rule{.6em}{.4pt}}}%
  \rule{.6em}{.4pt}\kern-.04em%
  \rotatebox{-30}{\rule[.05ex]{.4pt}{.77em}}}

\newcommand{\peak}{\mathrm{peak}}

\newcommand{\qi}{q^{-1}}
\newcommand{\rl}{\sfQ}

\newcommand{\lan}{\langle}
\newcommand{\ran}{\rangle}

\newcommand{\floor}[1]{ \lfloor #1 \rfloor }
\newcommand{\Ang}[1]{ \langle #1 \rangle }

\newcommand{\qtq}[1][{and}]{\quad\text{{#1}}\quad}

\newcommand{\ang}[1]{\langle#1\rangle}

\newcommand{\Uqg}{ U_q(\g)}
\newcommand{\RLa}{R^\La}
\newcommand{\UAg}{ U_{\bbA}(\g)}

\newcommand{\ee}{\end{enumerate}}
\newcommand{\bitem}{\begin{itemize}}
\newcommand{\eitem}{\end{itemize}}
\newcommand{\ben}{\begin{enumerate}[{\rm (1)}]}
\newcommand{\bnum}{\begin{enumerate}[{\rm (i)}]}
\newcommand{\bnump}{\begin{enumerate}[{\rm (i)$'$}]}
\newcommand{\bna}{\begin{enumerate}[{\rm (a)}]}
\newcommand{\bnA}{\begin{enumerate}[{\rm (A)}]}
\newcommand{\bc}{\begin{cases}}
\newcommand{\ec}{\end{cases}}
\newcommand{\ba}{\begin{array}}
\newcommand{\ea}{\end{array}}

\nc{\eqs}[1]{\underset{\raisebox{.4ex}[.7ex][0ex]{$\scriptstyle{#1}$}}{=}}

\newcommand{\grad}{{\mathrm{grdim}}}
\newcommand{\cograd}{{\mathrm{cogrdim}}}

\newcommand\Hyper[5]{
  {}_{#1}F_{#2} \left( 
    \begin{matrix}
      #3\\
      #4\\
    \end{matrix}
    ; #5
    \right)
}

\newcommand{\interleave}{\le \hspace{-1.2ex}|   \ }
\newcommand{\sinterleave}{< \hspace{-1.2ex}|   \ }

\title[Graded dimensions of Specht modules]
{Graded dimensions of Specht modules:\\
formulas and coefficient properties}

\author[B.-H. Hwang]{Byung-Hak Hwang}
\thanks{The research of B.-H. Hwang was supported by a KIAS Individual Grant (AP098201) via the Center for Artificial Intelligence and Natural Sciences at Korea Institute for Advanced Study.}
\address[B.-H Hwang]{ Korea Institute for Advanced Study, Seoul, South Korea}
\email[B.-H Hwang]{byunghakhwang@gmail.com}

\author[J. Jang]{Jihyeug Jang}
\thanks{The research of J. Jang was supported by the SNSF Eccellenza grant PCEFP2 202784.}
\address[J. Jang]{Department of Mathematics and Institute of Mathematical Science, Pusan National University, Busan, Republic of Korea}
\email[J. Jang]{jihyeugjang@pusan.ac.kr}

\author[J. Oh]{Jaeseong Oh}
\thanks{ The research of J. Oh was partially supported by NRF grant funded by the Korea government (RS-2026-25469155).}
\address[J. Oh]{ Department of Mathematics, Sungkyunkwan University, Suwon, South Korea}
\email[J. Oh]{jaeseongoh@skku.edu}

\author[S.-j. Oh]{Se-jin Oh}
\thanks{ The research of S.-j.\ Oh was supported by the National Research Foundation of
	Korea (NRF) Grant funded by the Korea government(MSIT) (NRF-2022R1A2C1004045).}
\address[S.-j. Oh]{ Department of Mathematics, Sungkyunkwan University, Suwon, South Korea}
\email[S.-j. Oh]{sejin092@gmail.com}

\begin{document}

\begin{abstract} We study the graded dimensions of Specht modules indexed by thin
partitions---partitions with at most two rows or two columns, or of
hook shape---for cyclotomic quiver Hecke algebras of affine type
\(A_{e-1}^{(1)}\) at level one, where \(e\ge2\) is the quantum characteristic.
Using $q$-weighted path models arising from the graded branching
rule, we obtain recursions and closed formulas for these graded
dimensions.

For these families, we prove unimodality for every \(e\ge2\),
with unimodality understood in the parity convention when \(e=2\),
and negative-heaviness of the graded dimensions shifted by the defect.
At \(e=2\), connections with Jacobi polynomials and their
interlacing properties also yield real-rootedness and log-concavity.
We also give computed examples in which log-concavity holds without
real-rootedness.

The graded cell structure of the Temperley--Lieb algebra expresses
its graded dimension as a sum of squares of two-column Specht
graded dimensions.
We prove unimodality and positive-heaviness of this graded dimension
and identify it, at \(e=2\), with a Narayana polynomial.

We further construct, at \(e=2\), polyhedral complexes related to
associahedra and cyclohedra whose \(h\)-polynomials recover the
corresponding graded dimensions.
\end{abstract}

\setcounter{tocdepth}{1}

\maketitle
\tableofcontents

\section*{Introduction}

The representation theory of the symmetric group \(\mathfrak S_d\) is
governed by Specht modules \(S(\lambda)\), indexed by partitions
\(\lambda\vdash d\). They connect partitions and Young tableaux with
irreducible representations and, under the Frobenius characteristic map,
with Schur functions \cite{Ja81,Fu97,Sa01}.
This interaction among representations, tableaux, and symmetric functions
makes Specht modules a natural setting in which to study coefficient
sequences arising from tableau statistics.

The type-$A$ Hecke algebra is a $q$-deformation of the group algebra of
\(\mathfrak S_d\), and its cyclotomic affine analogues at quantum characteristic
$e\ge2$ are denoted $H_e^\Lambda(d)$. Through the Lascoux--Leclerc--Thibon--Ariki theory
\cite{LLT96,Ariki96}, in characteristic zero, their module categories categorify the integrable
highest weight module $V(\Lambda)$ of affine type $A_{e-1}^{(1)}$, with
simple modules corresponding to the dual canonical basis.

Quiver Hecke, or Khovanov--Lauda--Rouquier, algebras
\cite{KL1,KL2,R08} give this categorification a grading. In affine type
\(A_{e-1}^{(1)}\), Brundan--Kleshchev identified the cyclotomic quiver
Hecke algebras $R_e^\La(d)$ with the cyclotomic affine Hecke algebras of
type \(A\) \cite{BK08}, yielding
$$
\soplus_{d \in \N} [R_e^\La(d)\gproj] \simeq V_{\Z[q^{\pm1}]}(\La) \qtq
\soplus_{d \in \N} [R_e^\La(d)\gmod] \simeq V_{\Z[q^{\pm1}]}(\La)^\vee
$$
(see also \cite{R08,KK12}) and hence graded Specht modules.
Their graded dimensions refine the ordinary dimensions of Specht modules
and are the Laurent polynomials considered in this paper.

The case $e=2$ corresponds to affine type $A_1^{(1)}$, whose Cartan matrix
has off-diagonal entries $-2$, whereas for $e\ge3$ the entries between
adjacent distinct vertices of type $A_{e-1}^{(1)}$ are $-1$.  This
difference is reflected in the quiver Hecke grading.  In particular, when
$e=2$, the algebra $R_2^\La(d)$ is concentrated in even degrees and each
graded Specht module in a single parity, which accounts for
the parity convention used below for unimodality.  For $e\ge3$, we use
ordinary unimodality.

Brundan--Kleshchev introduced two statistics on standard tableaux, the
degree $\deg_e(\ttT)$ and codegree $\codeg^e(\ttT)$, in their study of
graded dimensions of blocks $R_e^\La(\beta)$ \cite{BK09}.
Brundan--Kleshchev--Wang
\cite{BKW11} showed that
\[
\grad_q S_e^\Lambda(\lambda)
=
\sum_{\ttT\in\bbT(\lambda)}q^{\deg_e(\ttT)}.
\]
At level one, the cyclotomic Hecke algebra is the type-$A$ Hecke
algebra.
We restrict to this setting and take $\Lambda=\Lambda_0$,
since the graded dimensions are independent of the choice of
level-one weight $\Lambda_i$.
We study their coefficient sequences.

The Robinson--Schensted--Knuth correspondence gives an $e$-degree and
an $e$-codegree on the symmetric group:
\[
\begin{aligned}
\deg_e(w)=\deg_e(P(w))+\deg_e(Q(w)) \qtq 
\codeg^e(w)=\codeg^e(P(w))+\codeg^e(Q(w)),
\end{aligned}
\]
where $(P(w),Q(w))$ is the pair of standard tableaux corresponding to
$w\in\frakS_d$.
Tableau transposition exchanges degree and codegree, as in
Lemma~\ref{lem: transpose}.  Applying it simultaneously to the two
RSK tableaux therefore proves that these statistics have the same
distribution over all permutations.
Their common generating polynomial is the graded dimension of
$R_e^\Lambda(d)$, an $e$-dependent $q$-deformation of $d!$.
Its coefficient sequence motivates the following conjecture.

\begin{conjecture}
\label{conj:qN}
For each $e\ge2$ and $d\ge1$, the Laurent polynomial
\[
\grad_q(R_e^\Lambda(d))
=\sum_{w\in\frakS_d}q^{\deg_e(w)}
=\sum_{w\in\frakS_d}q^{\codeg^e(w)} \ \ \text{is unimodal.}
\]
 At $e=2$, it is also log-concave, with both properties
understood in the occupied parity.
\end{conjecture}

The Hu--Mathas graded cellular basis~\cite{HM10}, indexed by
pairs of standard tableaux of the same shape, gives 
\[
\grad_q(R_e^\Lambda(d))
=
\sum_{\lambda\vdash d}\grad_q(S_e^\Lambda(\lambda))^2.
\]
This motivates the following conjecture for fixed shapes.

\begin{conjecture}
\label{conj:specht-shape}
Let \(\lambda\) be a partition.
\ben
\item If \(e=2\), then \(\grad_q S_2^\Lambda(\lambda)\) is log-concave in the occupied parity.
\item Let \(e\ge3\). 
If \(\lambda\) is a hook partition, or if
\(\lambda=(m,n)\) is a two-row partition satisfying
\(m-n\equiv_e -1\), then \(\grad_q S_e^\Lambda(\lambda)\) is log-concave.
By Lemma~\ref{lem: transpose}, the corresponding assertion for the
two-column partition $(m,n)'$ is equivalent.
\ee
\end{conjecture}
\noindent

\medskip 

Conjecture~\ref{conj:specht-shape} concerns $\grad_q S_e^\Lambda(\lambda)$.
To compare these questions with the symmetry arising from the
Shapovalov form, we consider the cograded dimension
\[
\cograd^q S_e^\Lambda(\lambda)
:=
q^{-\df(\Lambda,\cont(\lambda))}
\grad_q S_e^\Lambda(\lambda)
=
\sum_{\ttT\in\bbT(\lambda)}
q^{-\codeg^e(\ttT)}.
\]
By a result of
Oh--Park~\cite{OP14}, the shifted graded dimensions of the blocks
$R_e^\Lambda(\beta)$ are identified with sums of matrix coefficients of the
Shapovalov form on vectors of the form
$f_{i_1}\cdots f_{i_r}v_\Lambda$.  More precisely,
Proposition~\ref{prop: bar-inv} identifies these Shapovalov pairings
with defect-shifted graded dimensions, which are bar-invariant.
Although this does not imply
symmetry of the cograded dimension of each Specht module, it
motivates the study of symmetry, negative-heaviness, unimodality,
real-rootedness, and log-concavity of
$\cograd^q S_e^\Lambda(\lambda)$.
 Roughly speaking, negative-heaviness replaces the symmetry condition by a one-sided inequality favoring the negative-degree side (Definition~\ref{def: bottom-heavy}).

We study two-line partitions (at most two rows or two columns) and hook
partitions, together called \emph{thin} partitions, for which the graded branching rule has at most two terms.
These are the simplest infinite families in which the branching rule still
produces nontrivial recursions.

Two-line shapes also lead to the Temperley--Lieb algebras, introduced
in statistical mechanics~\cite{TL71}.
These algebras are connected with the Jones polynomial and quantum
$\mathfrak{sl}_2$ representation theory, while their basis of noncrossing
diagrams has Catalan cardinality~\cite[\S\S~1 and~2.5]{DG23}.
In characteristic zero, the two-column part of this graded
cellular basis descends to the Temperley--Lieb quotient
for every $e\ge2$
(Proposition~\ref{prop: TL graded quotient all e}).
Its graded cell modules are the corresponding Specht modules,
so \eqref{eq: TL graded dimension} expresses the graded
dimension of the algebra as the sum of their squared graded dimensions.
Lemma~\ref{lem: transpose} relates these two-column graded dimensions
to the two-row ones.

For a two-row shape \((m,n)\) (and, by
transpose, a two-column shape), the number of standard tableaux is the
Catalan triangular number
\[
\sfC_{m,n}
=
\frac{m-n+1}{m+1}\binom{m+n}{n}.
\]
For a hook \((m|n)=(m+1,1^n)\), the number is the binomial coefficient
\[
\sfB_{m|n}=\binom{m+n}{n}.
\]
The corresponding graded dimensions are
therefore \(e\)-dependent \(q\)-analogues of these sequences. They arise
from graded Specht modules and generally differ from the usual
\(q\)-Catalan, Narayana, and Gaussian binomial polynomials, although some
special cases agree after rescaling. This distinction is important, since
our polynomials are determined by the residue-dependent grading on standard
tableaux, not by choosing one of the standard combinatorial
\(q\)-analogues.

Our proofs start from $q$-weighted path models obtained from graded
branching.  The models encode the grading by residue-dependent weights on Dyck
paths for two-line shapes and lattice paths for hooks
(Propositions~\ref{prop: two row graded model},
\ref{prop: two column graded model}, and~\ref{prop: hook graded model}).
Write $$G_\lambda^{(e)}(q):=\cograd^q S_e^\Lambda(\lambda).$$

For two-row shapes, the basic family is
\[
B_n^{(e)}(q):=G_{(n+e-1,n)}^{(e)}(q)\qquad(n\ge0).
\]
The factorization in Theorem~\ref{thm: building block with twisted part}
and Corollary~\ref{cor: basic family power} reduces the distinguished
class $m-n\equiv_e-1$ to this family.  Its generating function has a
Catalan expression \eqref{eq: basic Catalan solution}, which yields the
closed formula of Theorem~\ref{thm:formula_q-number}.
Together with the generating functions in
Theorem~\ref{thm: all two-row generating functions}, this gives closed
formulas for every two-row shape and every $e\ge2$.
For hooks, the additional normalization
$H_{m,n}^{(e)}(q):=q^{\lfloor n/e\rfloor}G_{(m|n)}^{(e)}(q)$ is an
\emph{elementary symmetric function} specialized at weights in $\{1,q,q^{-1}\}$
\eqref{eq: hook elementary product}, giving a closed formula for every
$e\ge2$ (Theorem~\ref{thm:formula hook shape for general n}).

For $e\ge3$, a key consequence of the Catalan expression is the
positive expansion
\[
B_n^{(e)}(q)
=\sum_{j\ge0}\gamma_{n,j}^{(e)}(q+1+q^{-1})^j,
\qquad \gamma_{n,j}^{(e)}\in\Z_{\ge0};
\]
see \eqref{eq: gamma nje}.  It makes the basic family symmetric and
unimodal about $0$.  Factorization and the symmetric decomposition
then give unimodality for every two-line shape (Theorems~\ref{thm: m-n equiv -1 enough} and~\ref{thm: two row unimodality}).
The hook family is also unimodal for $e\ge3$
(Theorem~\ref{thm: unimodal hook}).
At $e=2$, Jacobi polynomials and interlacing give real-rootedness after
a degree shift and the substitution $x=q^2$, and hence log-concavity,
for all thin partitions (Section~\ref{sec: log-concavity}).
The computed examples in
Subsection~\ref{subsec: log-concavity without real-rootedness}
illustrate the distinction between log-concavity and real-rootedness.
For every $e\ge2$ and every thin partition $\lambda$, the cograded
dimension is negative-heavy: $[q^{-j}]G_\lambda^{(e)}(q)\ge[q^j]G_\lambda^{(e)}(q)$ for $j\ge1$
(Corollary~\ref{cor: summary of unimodality and bottom heaviness}).

Through the graded cell structure, the path models also determine
the graded dimension $\mathrm{TL}_d^{(e)}(q)$ of the Temperley--Lieb algebra.
For $e\ge3$, we prove ordinary unimodality and positive-heaviness,
with a peak at $0$ or $1$
(Theorem~\ref{thm: TL unimodality top heaviness}).
Writing $\frakN_{A_d}(x)=\sum_{k=1}^d\frac1d\binom dk\binom d{k-1}x^k$
for the Narayana polynomial, Theorem~\ref{thm: TL Narayana formula} gives
\[
\mathrm{TL}_d^{(2)}(q)
=q^{-2\lceil d/2\rceil}\frakN_{A_d}(q^2)
\qquad(d\ge1).
\]
Thus the quiver Hecke grading realizes the Narayana refinement of the ordinary
Catalan dimension of the Temperley--Lieb algebra.
The symmetry and log-concavity consequences are recorded in
Corollary~\ref{cor: TL coefficient properties}.

The $e$-codegree generating polynomial for fully commutative
(FC) elements of $\frakS_d$ is $\mathrm{TL}_d^{(e)}(q)$.
Their RSK shapes have at most two rows.
Tableau transposition turns their codegree sum into the
two-column degree sum defining the Temperley--Lieb graded dimension
(see~\eqref{eq: FC two-row square sum}).
Thus the unimodality, positive-heaviness, and Narayana results apply directly
to FC codegrees, with the $e=2$ formula valid for every $d\ge1$
(Proposition~\ref{prop: FC codegree TL}).

At $e=2$, we also give a geometric interpretation of the
two-line and hook graded dimensions.
In Section~\ref{sec: hedron}, we construct polyhedral complexes
from faces of associahedra and cyclohedra and show that their
$h$-polynomials recover these graded dimensions after a change of variable
and a degree shift.
The cases $(n,n)$ and $(n|n)$ recover the type-$A$ and type-$B$
Narayana polynomials, respectively.
These constructions extend the classical associahedral and
cyclohedral interpretations of Narayana polynomials to the
graded dimensions for general two-line and hook shapes.

\subsection*{Organization of the paper}

Sections~\ref{sec: qH alg} and~\ref{sec: Graded specht} recall quiver
Hecke algebras, Temperley--Lieb algebras, graded Specht modules, and the graded branching rule.
Sections~\ref{sec: path model}--\ref{Closed formulas} develop the
weighted path models, recursions, factorizations, symmetric decompositions, and closed formulas.
Section~\ref{sec: log-concavity} proves real-rootedness and log-concavity
for thin partitions when $e=2$.
Section~\ref{sec: unimodal} proves ordinary unimodality for $e\ge3$
and negative-heaviness for all $e\ge2$.

Section~\ref{sec: TL graded dimensions} treats Temperley--Lieb
square-sums and the codegree distributions of fully commutative elements.

The paper ends with the geometric interpretations at $e=2$ in
Section~\ref{sec: hedron}.

\subsection*{Conventions}
Throughout this paper, we use the following conventions:
\bnum
\item For a statement $P$, we set $\delta(P)$ to be $1$ or $0$
depending on whether $P$ is true or false.
\item For a formal Laurent series $f(t)=\sum_{i\in\Z} a_i t^i$
over a commutative ring $A$, we set
$$
[t^n] f(t) \seteq a_n \quad \text{for $n\in\Z$.}
$$
\item  For integers \(a,b\) and a positive integer \(m\), we write
\(a\equiv_m b\) if \(a\equiv b\pmod m\).  
\ee

\subsection*{Declaration on Generative AI}
An earlier version of this manuscript was written without the use of
AI tools. AI was subsequently used to assist with some edge cases and
language editing. The authors take full responsibility for the content
of this paper.

\section{Quiver Hecke algebras of affine type $A$ and Temperley--Lieb algebras}
\label{sec: qH alg}

We briefly recall quantum affine algebras and quiver Hecke algebras,
which provide the framework for the graded representation theory
studied here. We also introduce Temperley--Lieb algebras and their
cellular structure.

\subsection{Quantum affine algebras} Let $e\in\Z_{\ge2}$ and let $I=\{0,1,\ldots,e-1\}$,
which we identify with $\Z/e\Z$.  The \emph{affine Dynkin diagrams} of type $A_{e-1}^{(1)}$ are depicted as follows:
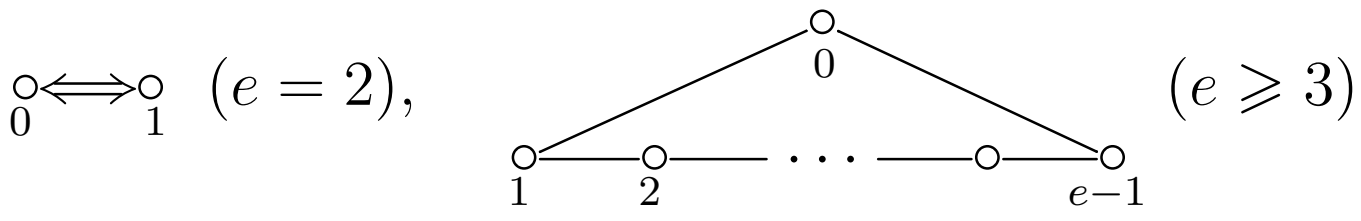
\begin{align} \label{eq: Dynkin diagram}
\xymatrix@C=3.4ex@R=3ex{ 
*{ \circ }<3pt> \ar@{<=>}[r]_<{0 \ \ }  &*{\circ}<3pt>\ar@{}[l]^<{ \ \ 1} } \ (e=2), \ \ 
\raisebox{1.3em}{ \xymatrix@C=3.4ex@R=3ex{
&& *{ \circ }<3pt> \ar@{-}[drr]_<{0 }
\\ *{ \circ }<3pt> \ar@{-}[urr] \ar@{-}[r]_<{1 \ \ } & *{ \circ }<3pt> \ar@{-}[r]_<{2 \ \ }  & \cdots \ar@{-}[r] & *{ \circ }<3pt> 
& *{ \circ }<3pt> \ar@{-}[l]^<{ \ e-1}}}  (e \ge 3)
\end{align}

The \emph{affine Cartan datum} of type $A_{e-1}^{(1)}$ consists of (i) an \emph{affine Cartan matrix} $\sfA = (a_{i,j})_{i,j \in I}$ such that
$$
a_{i,j} = -(1+\delta(e=2))\delta(i \equiv_e j \pm 1) +2 \delta_{i,j},
$$
(ii) a \emph{weight lattice} $\sfP$, (iii) a set of \emph{simple roots} $\Pi = \{ \al_i \}_{i \in I}$, (iv) a \emph{coweight lattice} $\sfP^\vee \seteq \Hom_\Z(\sfP,\Z)$ and (v) a set of \emph{simple coroots} $\Pi^\vee = \{ h_i \}_{i \in I}$. 

Let $\g$ be the \emph{affine Kac--Moody algebra} of type
$A^{(1)}_{e-1}$ associated with the above Cartan datum.
Note that the center of $\g$ is generated by the \emph{canonical central element} $c = \sum_{i \in I} h_i$
and the imaginary roots of $\g$ are nonzero integral multiples of the \emph{null root}
$$
\updelta= \al_0 + \al_1 + \cdots  + \al_{e-1}. 
$$

For each $i \in I$, we choose $\La_i$ to be the $i$th fundamental weight satisfying $\Ang{h_j,\La_i} = \delta_{i,j}$ for $j \in  I$, where
$\Ang{ \cdot , \cdot }$ denotes the canonical pairing on $\sfP^\vee \times \sfP$.
Then we have 
$$
\sfP = \Z \La_0  \oplus \Z \La_1 \oplus \cdots \oplus \Z \La_{e-1} \oplus \Z \updelta. 
$$

We denote by $\sfP^+= \{ \La \in \sfP \ | \  \Ang{h_i,\La} \ge 0, i \in I \} $
the set of \emph{dominant weights}.
For $\La \in \sfP^+$, we call $\Ang{c,\La}$ the \emph{level} of $\La$. 

We use the symmetric bilinear form $(\cdot,\cdot)$ on $\sfP$
such that
\[
(\alpha_i,\alpha_j)=a_{i,j},
\qquad
(\alpha_i,\Lambda)=\langle h_i,\Lambda\rangle
\quad (i,j\in I,\ \Lambda\in\sfP).
\]

We call $\sfQ= \bigoplus_{i \in I} \Z \al_i$ the \emph{root lattice},
and $\sfQ^+ = \sum_{i\in I} \Z_{\ge 0} \al_i$ the \emph{positive cone}
of the root lattice. For $\be = \sum_{i \in I}k_i\al_i \in \sfQ^+$, the \emph{height} of $\be$ is defined by $|\be| = \sum_{i \in I} k_i$.

Let $q$ be an indeterminate. We denote by $U_q(\g)$ the quantum
affine algebra over $\Q(q)$ associated with
$(\sfA,\sfP,\sfP^\vee, \Pi,\Pi^\vee)$, generated by $e_i$, $f_i$
$(i\in I)$ and $q^h$ $(h\in\sfP^\vee)$ subject to the standard
defining relations. See~\cite[Chapter~3]{CP95}.

Let $\bbA = \Z[q,q^{-1}]$. We denote by $\UAg$ the $\bbA$-form of $\Uqg$. 
For a dominant integral weight $\La \in \sfP^+$, let $V(\La)$ be the irreducible highest weight $\Uqg$-module of highest weight $\La$
and $V_{\bbA}(\La)$ be its $\bbA$-form. Let $\Ang{ - , - }_\La$ be the Shapovalov form on $V(\La)$.  

\subsection{Quiver Hecke algebras}

We now recall the definition of the quiver Hecke algebra of type $A_{e-1}^{(1)}$ and its cyclotomic quotients.
For $i,j \in I$ such that $i+1 \equiv_e j$, let us set
$$
\calQ_{i,j}(u,v) \seteq   (u-v)^{-a_{i,j}}, \quad \calQ_{j,i}(v,u) \seteq \calQ_{i,j}(u,v).
$$
For $i=j$, set $\calQ_{i,i}=0$ and for nonadjacent distinct vertices,
set $\calQ_{i,j}=1$.

Note that, for each $d \in \Z_{\ge1}$, the symmetric group $\frakS_d= \lan s_k \ | \  k=1,\ldots,d-1 \ran$ acts on $I^d$ by place permutations. Let $\bfk$ be a field. 

For $d\in\Z_{\ge1}$, let $R_e(d)$ be the quiver Hecke algebra over
$\bfk$ associated with
$(\calQ_{i,j}(u,v))_{i,j\in I}$. It is the $\Z$-graded algebra with
standard generators $\frake(\bnu)$ $(\bnu\in I^d)$, $x_k$
$(1\le k\le d)$, and $\tau_l$ $(1\le l<d)$, subject to the standard
defining relations. See~\cite[Section~2]{KL1} and~\cite{KL2,R08}.
For a dominant integral weight $\La\in\sfP^+$, the \emph{cyclotomic
quotient} $R_e^\La(d)$ of $R_e(d)$ is obtained by imposing the additional
relations
\[
x_1^{\ang{h_{\nu_1},\La}}\frake(\bnu)=0.
\]

The $\Z$-grading on $R_e(d)$ and $R_e^\La(d)$ is given as follows:
\begin{align} \label{eq: grading}
\deg(\frake(\bnu))=0, \quad \deg(x_k\frake(\bnu))= 2,  \quad \deg(\tau_l\frake(\bnu)) = -a_{\nu_l,\nu_{l+1}}. 
\end{align}

For $\be \in \sfQ^+$ with $|\be|=d$, let
$I^\be = \{ \bnu = (\nu_1,\ldots,\nu_d) \ | \  \sum_{i=1}^d \al_{\nu_i} = \be\}$. As $I^\be$ is invariant under the action of $\frakS_d$, the element $\frake(\be) = \sum_{\bnu \in I^\be} \frake(\bnu)$ is a central idempotent of $R_e(d)$
and $R_e^\La(d)$. We set
$$
R_e(\be) \seteq R_e(d)\frake(\be) \qtq R_e^\La(\be) \seteq R_e^\La(d)\frake(\be). 
$$

We denote by $R_e(\be)\gMod$ the category of graded $R_e(\be)$-modules with degree-preserving homomorphisms. We write $R_e(\be)\gmod$ for the full subcategory of $R_e(\be)\gMod$ consisting of the graded modules that are finite dimensional over $\bfk$, and 
$R_e(\be)\gproj$ for the full subcategory
of $R_e(\be)\gMod$ consisting of the finitely generated graded projective modules. 
We set
\[
[R_e^\La\gproj] = \soplus_{\be \in \sfQ^+} [R_e^\La(\be)\gproj] 
\quad \text{ and } \quad
[{R_e^\La}\gmod] = \soplus_{\be \in \sfQ^+} [{R_e^\La(\be)}\gmod],
\] 
where $[\scrC]$ denotes the Grothendieck group of a category $\scrC$.

Note that $[R_e^\La\gproj]$ and $[{R_e^\La}\gmod] $ are free $\bbA$-modules with the action of $q$ induced
by the $\Z$-grading on $R_e^\La(\be)$, 
i.e., $(qM)_k = M_{k-1}$
for a graded module $M =\bigoplus_{k\in \Z} M_k$. Let $\frake(\bnu,i)$ be the idempotent corresponding to the concatenation of $\bnu$ and $(i)$, and set 
$\frake(\be,i) = \sum_{\bnu \in I^\be} \frake(\bnu,i)$ for $\be \in \rl^+$. Define functors 
\begin{align*}
E_i^\Lambda & :  R_e^\La(\be+\al_i)\gMod     \Lto R_e^\La(\be)\gMod, \\
F_i^\Lambda & :  R_e^\La(\be)\gMod     \Lto R_e^\La(\be+\al_i)\gMod, 
\end{align*}
between categories $R_e^\La(\be+\al_i)\gMod $ and $ R_e^\La(\be)\gMod$ by
$$
E^\La_i(N) = \frake(\be,i)N \qtq 
F^\La_i(M) = \RLa_e(\be+\al_i)\frake(\be,i) \tens_{\RLa_e(\be)}M,
$$
for $M \in R_e^\La(\be)\gMod$ and $N \in R_e^\La(\be+\al_i)\gMod$,
respectively. These are the unshifted restriction and induction functors.
The grading-shift functor gives the action of $q$ on the Grothendieck
groups, and, with the normalization in~\cite{BK09,KK12}, the maps induced by
$E_i^\La$ and $F_i^\La$ realize the corresponding Chevalley operators.

\begin{theorem} \cite{BK09,KK12} There exist isomorphisms 
$$[R_e^\La\gproj]\simeq V_\bbA(\La) \quad \text{ and } \quad
[R_e^\La\gmod]\simeq V_\bbA(\La)^\vee, 
$$
where $V_\bbA(\La)^\vee$ denotes the graded dual of $V_\bbA(\La)$.  
\end{theorem}

For a graded module $M = \bigoplus_{k \in \Z} M_k$, the \emph{graded dimension} of $M$ is defined by 
$$
\grad_q M \seteq \sum_{k \in \Z} \dim(M_k)q^k. 
$$

Note that $\grad_q(q^tM) =q^t \grad_q(M)$. For $\La \in \sfP^+$ and $\be \in \rl^+$, define the \emph{defect}
$$
\df(\La,\be) \seteq (\be,\La) - \dfrac{1}{2}(\be,\be).  
$$
It is known that, for $\La-\be$ contained in the weight set of $V(\La)$, we have 
\begin{align} \label{eq: defect is non-negative}
\df(\La,\be) \ge 0,
\end{align}
and equality holds if and only if $\La-\be$ is an extremal weight.
Equivalently, $\La-\be=w(\La)$ for some $w$ in the Weyl group $\sfW$.  

The following proposition, which plays a crucial role in our approach, arises naturally from the categorification of integrable highest weight modules by cyclotomic quiver Hecke algebras.

\begin{proposition} \cite[Proposition 3.3]{OP14} 
\label{prop: bar-inv}
Let $\bnu=(\nu_1,\ldots,\nu_d),\bnu'=(\nu'_1,\ldots,\nu'_d) \in I^\beta$. 
\bnum
\item Let $v_\La$ be the highest weight vector of the highest weight $\Uqg$-module $V(\La)$. Then we have
\begin{align} \label{eq: qdim 1}
e_{\nu_1} \cdots e_{\nu_d} f_{\nu'_d} \cdots f_{\nu'_1} v_\La = q^{-\df(\La,\be)} (\grad_q \frake(\bnu)\RLa_e(\be)\frake(\bnu')) v_\La,   
\end{align}
which, by the definition of $\Ang{ - , - }_\La$, is equivalent to
$$
 \Ang{f_{\nu_d} \cdots f_{\nu_1} v_\La,f_{\nu'_d} \cdots f_{\nu'_1} v_\La}_\La    = q^{-\df(\La,\be)}(\grad_q \frake(\bnu)\RLa_e(\be)\frake(\bnu')).
$$
\item \label{it: bar-inv Shapo} Let $\overline{ \phantom{q} }: \bbA \to \bbA$ be the \emph{bar involution} defined by $\overline{q}=\qi$. Then 
$$
\overline{q^{-\df(\La,\be)}(\grad_q \frake(\bnu)\RLa_e(\be)\frake(\bnu'))  } = q^{-\df(\La,\be)}(\grad_q \frake(\bnu)\RLa_e(\be)\frake(\bnu')). 
$$
\ee
\end{proposition}

We say that a Laurent polynomial $f(q)$ is \emph{symmetric} if it is invariant under the bar involution, that is,
$f(q)=\overline{f(q)}$.

\subsection{Temperley--Lieb algebras}

\label{subsec: TL algebras}
Temperley--Lieb algebras connect the representation theory
of Hecke algebras with Catalan combinatorics.
We recall their definition and cellular structure,
which relate the graded dimensions studied in this paper
to the graded dimensions of these algebras.

Let $\bfk$ be a field and let $v\in\bfk^\times$.
The parameter $v$ is distinct from the grading variable $q$.

\begin{definition}
For $d\ge2$, the \emph{Temperley--Lieb algebra}
$\mathrm{TL}_d(v)$ is the unital $\bfk$-algebra generated by
$U_1,\ldots,U_{d-1}$ subject to
\[
\begin{aligned}
&U_i^2=(v+v^{-1})U_i,\qquad 
U_iU_j=U_jU_i \ \ \ \quad(|i-j|>1),\\
&U_iU_{i+1}U_i=U_i,\qquad
U_{i+1}U_iU_{i+1}=U_{i+1}
\quad (1\le i\le d-2).
\end{aligned}
\]
For $d=0,1$, we set $\mathrm{TL}_d(v)=\bfk$.
\end{definition}

These relations admit a diagrammatic interpretation.
Place $d$ marked points on each of the upper and lower
edges of a rectangle.
A basis diagram is a pairing of these $2d$ points by
nonintersecting curves inside the rectangle, considered
up to deformation fixing the boundary.
The generator $U_i$ joins the $i$th and $(i+1)$st points
on each edge, and joins all other upper points to the
corresponding lower points.
Multiplication is given by stacking the first diagram
above the second and identifying the intermediate points.
Each closed loop is removed and replaced by the scalar
$v+v^{-1}$.

The basis diagrams are in bijection with noncrossing
perfect matchings of $2d$ points on a circle.
These matchings are counted by the $d$th Catalan number.
Consequently,
\[
\dim\mathrm{TL}_d(v)=\frac{1}{d+1}\binom{2d}{d}.
\]
In particular, the dimension is independent of $v$,
although the representation theory depends on this parameter.

The Temperley--Lieb algebra is also a quotient of the Hecke algebra of type $A$.
We use the convention in which the Hecke generators
$T_i$ satisfy $(T_i-v^2)(T_i+1)=0$.
The assignment
\[
T_i\longmapsto vU_i-1
\]
defines a surjective homomorphism onto $\mathrm{TL}_d(v)$.
In this convention, the cell modules of the quotient
are indexed by partitions with at most two columns.
The alternative convention obtained by the sign
automorphism uses partitions with at most two rows.

We next recall the cellular structure
of an algebra~\cite{GL96}.

\begin{definition}
Let $A$ be a finite-dimensional $\bfk$-algebra.
A \emph{cellular datum} for $A$ consists of a finite poset
$\calL$, finite sets $T(\lambda)$ for
$\lambda\in\calL$, a basis
\[
\{c^\lambda_{s,t}\mid
  \lambda\in\calL,\ s,t\in T(\lambda)\},
\]
and a $\bfk$-linear anti-involution $*$ satisfying:
\bnum
\item
$(c^\lambda_{s,t})^*=c^\lambda_{t,s}$.
\item
For every $a\in A$,
\[
a c^\lambda_{s,t}
\equiv
\sum_{u\in T(\lambda)}
r_a(u,s)c^\lambda_{u,t}
\pmod{A^{>\lambda}},
\]
where the coefficients $r_a(u,s)\in\bfk$ are independent
of $t$, and $A^{>\lambda}$ is the span of the basis
elements $c^\mu_{u,v}$ with $\mu>\lambda$.
\ee
An algebra with a cellular datum is called a
\emph{cellular algebra}.
\end{definition}

For each $\lambda\in\calL$, the corresponding
\emph{cell module} $\Delta(\lambda)$ has basis
$\{c_s\mid s\in T(\lambda)\}$ and action
\[
a c_s=\sum_{u\in T(\lambda)}r_a(u,s)c_u.
\]
The independence of $r_a(u,s)$ from $t$
makes this action well defined.
The cellular basis therefore gives
\[
\dim A
=\sum_{\lambda\in\calL}|T(\lambda)|^2
=\sum_{\lambda\in\calL}
 \bigl(\dim\Delta(\lambda)\bigr)^2.
\]
This identity holds without assuming semisimplicity.
For $\mathrm{TL}_d(v)$, cutting a basis diagram horizontally
gives two halves with the same number $d-2k$ of strands crossing the cut.
These halves index its cellular basis, and those with $d-2k$ crossing
strands number $|\bbT(\lambda)|$ for $\lambda=(2^k,1^{d-2k})$, where
$\bbT(\lambda)$ is the set of standard tableaux of shape $\lambda$.
Thus
\[
\frac{1}{d+1}\binom{2d}{d}
=\sum_{\substack{\lambda\vdash d\\\lambda_1\le2}}
|\bbT(\lambda)|^2.
\]
Here $|\bbT(\lambda)|$ is a Catalan triangular number,
whose graded refinement we study below.

Hu and Mathas~\cite[Theorem~5.8]{HM10} construct a graded
cellular basis for cyclotomic quiver Hecke algebras of type $A$.
Plaza and Ryom-Hansen~\cite{PRH14} obtain graded cellular bases
for Temperley--Lieb quotients under an odd-order assumption
on the root parameter.
Proposition~\ref{prop: TL graded quotient all e} establishes
such a graded cellular basis in our convention for every $e\ge2$
in characteristic zero.
Since a graded cellular basis satisfies
$\deg c^\lambda_{s,t}=\deg(s)+\deg(t)$, its cell modules
$\Delta(\lambda)$ give
\[
\grad_q A
=\sum_{\lambda\in\calL}
\bigl(\grad_q\Delta(\lambda)\bigr)^2.
\]
For Temperley--Lieb algebras, this is a graded refinement
of the Catalan number.
We identify the graded cell modules in
Subsection~\ref{subsec: TL graded cell modules}
and study the square-sum in
Section~\ref{sec: TL graded dimensions}.

\section{Graded Specht modules} \label{sec: Graded specht}
We recall the graded Specht modules for cyclotomic quiver Hecke algebras, following Brundan--Kleshchev--Wang~\cite{BKW11}. Their graded dimensions admit explicit descriptions in terms of standard Young tableaux.

The degree combinatorics and the graded branching rule play a central role in our approach. Throughout this paper, we fix $\Lambda = \Lambda_0$, since the results for arbitrary $\Lambda_i$ are identical.

\subsection{Tableaux}

For \(d\in\Z_{\ge1}\), a partition of \(d\) is a nonincreasing
sequence \(\la=(\la_1,\ldots,\la_\ell)\) of positive integers such
that \(\sum_{i=1}^{\ell}\la_i=d\). The notation \(\la\vdash d\)
indicates that \(\la\) is a partition of \(d\). We set \(\calP\) to be
the set of all partitions and \(\calP(d)\) the set of all partitions
of \(d\).

The \emph{Young diagram} of \(\la=(\la_1,\ldots,\la_\ell)\) is the set
\[
[\la] \seteq \{ [i,j] \in \Z_{>0}^2 \ | \ 1 \le i \le \ell, \  1 \le j \le \la_i \}
\]
whose elements are called the \emph{nodes} of \(\la\). More generally,
a \emph{node} is an element of \(\Z_{>0}^2\). The \emph{transpose} (or
\emph{conjugate}) partition \(\lambda'\) of \( \lambda \) is obtained
by interchanging the rows and columns of its Young diagram.

\ytableausetup{boxsize = 1 em}
We draw Young diagrams in English notation, with left-justified rows
of boxes and \( \lambda_i \) boxes in the \( i \)th row from the top.
For instance, the Young diagram of the partition $\la=(3,2) \vdash 5$
is depicted as
\begin{align} \label{eq: (3,2)-YD}
\young(~~~,\star~).
\end{align}
Here, $\star$ is placed at the node $[2,1]$. The transpose of the
partition \( (3,2) \) is \( (3,2)' = (2,2,1) \), whose Young diagram
is given by
\begin{align} \label{eq: (3,2)-YD tr}
\ydiagram{2,2,1}.
\end{align}

For a node $A=[i,j]\in[\la]$, its \emph{hook length} is defined by
\[
h_\la(A)=\la_i-j+\la'_j-i+1.
\]
Thus $h_\la(A)$ counts the node $A$ itself, the nodes to its right in
the same row, and the nodes below it in the same column. For example,
the node $[1,2]$ in~\eqref{eq: (3,2)-YD} has hook length $3$.

Let $e\ge 2$. A partition $\la$ is called an \emph{$e$-core partition}
if no node of $\la$ has hook length divisible by $e$.

A partition $\lambda$ is said to be \emph{two-line} if its Young
diagram has at most two rows or at most two columns. A partition
$\lambda$ is called a \emph{hook} if
\[
\lambda = (m+1,1^{n})
\quad \text{for some } m,n \ge 0.
\]
In Frobenius notation, we write such a hook partition as $(m|n)$. Note
that $(m|n)'=(n|m)$.

For instance, the hook partition $(4|3)=(5,1,1,1)$ has the Young
diagram
\begin{align} \label{eq: (5,1,1,1)-YD}
\ydiagram{5,1,1,1}.
\end{align}

A partition $\la$ is called \emph{thin} if it is either a two-line
partition or a hook.

A node $A \in [\la]$ is called \emph{removable} if
$[\la] \setminus \{ A \}$ is the Young diagram of a partition.
Similarly, a node $B \not\in [\la]$ is called \emph{addable} if
$[\la] \sqcup \{ B \}$ is the Young diagram of a partition. For a
removable node \( A \) and an addable node \( B \) of \( \lambda \),
we denote the resulting partitions by \( \lambda_A \) and
\( \lambda^B \), respectively. That is,
$$
[\la_A] = [\la] \setminus \{A\} \quad \text{and}\quad [\la^B] = [\la] \sqcup \{B\}. 
$$

A \emph{standard Young tableau} of shape $\lambda \vdash d$ is a
filling of the Young diagram $[\lambda]$ with the integers
$1,2,\ldots,d$, each appearing exactly once, such that the entries are
strictly increasing from left to right along each row and from top to
bottom along each column. For instance, the following are two standard
Young tableaux of shape $\lambda =(3,2)$:
\[
\young(123,45)
\qquad\text{and}\qquad
\young(124,35).
\] 

We fix \(e \in \Z_{\ge 2}\) and hence \(I=\{0,1,\dots,e-1\}\). For a
node \(A=[a,b]\in\Z_{\ge1}^2\), its \emph{\(e\)-residue} is defined to
be the unique element \(\res(A)\in I\) such that
\[
\res(A) \equiv_e b-a. 
\]
For \( i \in I \), a node \( A \) is called an \(i\)-node if
\(\res(A) = i \in I\). The \emph{residue content} of a partition
\(\la\) is defined by
\[
  \cont(\la) = \sum_{A \in [\la]} \al_{\res(A)} \in \rl^+.
\]

At level one, $\df(\La_0,\cont(\lambda))$ equals the
$e$-weight of $\lambda$
\cite[\S 2.1 and Proposition~2.1]{Fayers2006}.
Since transposition preserves $e$-weight, we have
\bna
\item $\df(\La_0,\cont(\la))
=\df(\La_0,\cont(\la'))$ for every partition $\la$;
\item $\df(\La_0,\cont(\la))=0$ if and only if
$\la$ is an $e$-core.
\ee

\begin{lemma}\label{lem: def 0 cond}
  Let $m\ge n\ge0$ and $\lambda=(m,n)'$. Then $\lambda$ is an $e$-core
  if and only if the following conditions hold:
\begin{eqnarray} &&
\parbox{85ex}{
\bnum
\item $0\le n\le e-1$,
\item $0\le m-n\le e-1$,
\item $m-n=e-1$ or $m\le e-2$.
\ee
}\label{eq: no intersect condition}
\end{eqnarray}
\end{lemma}

This follows by checking when none of the hook lengths of
$\lambda=(2^n,1^{m-n})$ is divisible by $e$.

\smallskip 

For a partition \( \lambda \vdash d \), let \(\bbT(\la)\) denote the
set of all standard Young tableaux of shape \(\la\). To each tableau
\(\ttT \in \bbT(\la)\), we associate its \emph{residue sequence}
\[
\bmu^\ttT = (i_1,\ldots,i_d) \in I^d,
\]
where \(i_r\) is the \(e\)-residue of the node \(\boxed{r}\)
containing \( r \) in \(\ttT\).

For \(\ttT \in \bbT(\la)\) and \(1 \le k \le d\), we denote by
\(\ttT_{\le k}\) the subtableau of \( \ttT \) consisting of nodes
\(\boxed{r}\) for \(r = 1, \dots, k\).

\subsection{Graded Specht modules} 
We fix \(e \in \Z_{\ge 2}\) as in the previous subsection. Let
\( \lambda \) be a partition, and let \(A\) and \( B \) be a removable
\(i\)-node and an addable \(i\)-node of \(\la\), respectively.
Following \cite[\S 4.2]{LLT96}, we define
\begin{align*}
d_A(\la) \seteq & \sharp\{ \text{addable $i$-nodes of $[\la]$ strictly below  $A$} \}    \\
& - \sharp\{ \text{removable $i$-nodes of $[\la]$ strictly below  $A$} \},  \\
d^B(\la) \seteq & \sharp\{ \text{addable $i$-nodes of $[\la]$ strictly above  $B$} \}    \\
& - \sharp\{ \text{removable $i$-nodes of $[\la]$ strictly above  $B$} \}.   
\end{align*}

Following \cite[\S 3.5]{BKW11}, we define the \emph{$e$-degree}
and \emph{$e$-codegree} of a standard Young tableau recursively.
For the empty tableau $\emptyset$, we set
\[
\deg_e(\emptyset)=\codeg^e(\emptyset)=0.
\]
For $\ttT\in\bbT(\la)$ with $\la\vdash d$ and $d\ge 1$,
let $A$ be the node containing $d$ in $\ttT$.
Then $\ttT_{\le d-1}$ is a standard Young tableau of shape
$\la_A$, and we set
\begin{align}
\deg_e(\ttT)
&\seteq d_A(\la)+\deg_e(\ttT_{\le d-1}), \label{eq: degree}\\
\codeg^e(\ttT)
&\seteq d^A(\la_A)+\codeg^e(\ttT_{\le d-1}). \label{eq: codegree}
\end{align}

\begin{lemma} \cite[Lemma 3.12]{BKW11} \label{lem: deg codeg def}
  Let \(\la\) be a partition with \(\cont(\la) = \be\).
  Then, for every \(\ttT \in \bbT(\la)\), we have
\[
\deg_e(\ttT) + \codeg^e(\ttT) = \df(\La_0,\be). 
\]
\end{lemma}

We now introduce graded Specht modules, which are the main objects of
study in this paper. For a partition $\la \vdash d$ with
$\cont(\la)=\be$, set
$$
S^\La_e(\la) = \soplus_{\ttT \in \bbT(\la)} \bfk v_\ttT.
$$

\begin{theorem} \cite[Theorem 4.10]{BKW11}  \label{thm: graded Specht module}
The $\bfk$-vector space $S^\La_e(\la)$
has a graded $R^\La_e(\be)$-module structure satisfying the following properties:
\begin{align*}
\frake(\bnu)v_\ttT
&=\delta_{\bnu,\bmu^\ttT}v_\ttT,
\qquad \deg(v_\ttT)=\deg_e(\ttT),\\
\deg(x_kv_\ttT)
&=\deg(x_k\frake(\bmu^\ttT))+\deg_e(\ttT)
\quad(1\le k\le d),\\
\deg(\tau_lv_\ttT)
&=\deg(\tau_l\frake(\bmu^\ttT))+\deg_e(\ttT)
\quad(1\le l<d).
\end{align*}
\end{theorem}
The module $S^\La_e(\la)$ is called the \emph{graded Specht module}
associated with $\la$. Since we fix $\La$ as $\La_0$ throughout this
paper, we simply write $S_e(\la)$ for $S^{\La_0}_e(\la)$. We denote
the graded dimension of \( S_e(\la) \) by \( F_{\la}^{(e)}(q) \). By
Theorem~\ref{thm: graded Specht module}, we have
\begin{align} \label{eq: grad S}
F_{\la}^{(e)}(q)\seteq \grad_q S_e(\la)
 = \sum_{\ttT \in \bbT(\la)} q^{\deg_e(\ttT)}.
\end{align}

Note that there exists a canonical embedding 
$$
R^\La_e(d-1) \hookrightarrow R^\La_e(d).
$$

\begin{theorem} \cite[Theorem 4.11]{BKW11} \label{thm: branching}
  Let \( \lambda \vdash d \), and let \(A_1,\ldots,A_r\) be all the
  removable nodes of \(\la\) in order from bottom to top. The
  restriction of \(S_e(\la)\) to \(R_e^\La(d-1)\) has a filtration
  \[
  \{0\} = V_0 \subset V_1 \subset \cdots \subset V_r = S_e(\la)
  \]
  as a graded \(R_e^\La(d-1)\)-module such that
  \(V_m/V_{m-1} \simeq q^{d_{A_m}(\la)} S_e(\la_{A_m})\) for all
  \(1 \le m \le r\).
\end{theorem}

This branching rule is
compatible with the (co)degree combinatorics in~\eqref{eq: degree} and~\eqref{eq: codegree}. 

\begin{theorem} [{\cite[Theorem~4.20]{BK09},\cite[Theorem~5.8]{HM10}}] \label{thm: q_N}
For $\be \in \sfQ^+$, the graded dimension of $R_e^\La(\be)$ is 
$$
\grad_q(R_e^\La(\be)) = \sum_{\substack{ \la \in \calP \\ \cont(\la)=\be}} \grad_q(S_e(\la))^2. 
$$
\end{theorem}

Proposition~\ref{prop: bar-inv}~\eqref{it: bar-inv Shapo} shows that
multiplication by \(q^{-\df(\Lambda_0,\beta)}\) makes the graded
dimensions of the blocks bar-invariant. Motivated by this
normalization, for a partition \(\lambda\) with
\(\cont(\lambda)=\beta\), we define
\begin{equation}\label{eq: G definition}
G_{\lambda}^{(e)}(q)
  \seteq q^{-\df(\Lambda_0,\beta)}F_{\lambda}^{(e)}(q).
\end{equation}
By Lemma~\ref{lem: deg codeg def},
\begin{align}\label{eq: codim tableaux form}
G_{\lambda}^{(e)}(q)
 =\sum_{\ttT \in \bbT(\lambda)} q^{-\codeg^e(\ttT)}.
\end{align}
We call \( G_{\lambda}^{(e)}(q) \) the \emph{$($negative$)$ cograded
  dimension} of \(S_e(\lambda)\).

By definition of degree and codegree, we have the following lemma:
\begin{lemma} \label{lem: transpose}
For every standard Young tableau $\ttT$ and its transpose $\ttT'$, we have
$\deg_e(\ttT')=\codeg^e(\ttT)$. Hence, for any $\la \in \calP$, we have $\overline{F_{\la'}^{(e)}(q)}  = G_{\la}^{(e)}(q)$.
\end{lemma}

\subsection{Graded cell modules of Temperley--Lieb algebras}

\label{subsec: TL graded cell modules}
Work over a field $\bfk$ of characteristic zero.
We use the Hu--Mathas graded cellular basis
$\{\psi_{\ttS,\ttT}\}$ of $R_e^{\La_0}(d)$
\cite[Theorems~5.8 and~5.14]{HM10}, indexed by standard tableau
pairs of the same shape, with
$\deg\psi_{\ttS,\ttT}=\deg_e(\ttS)+\deg_e(\ttT)$.
For every $e\ge2$, set
\[
\calI_e(d):=\operatorname{span}_{\bfk}
\{\psi_{\ttS,\ttT}\mid \lambda\vdash d,\ \lambda_1>2,
\ \ttS,\ttT\in\bbT(\lambda)\}.
\]
For the Temperley--Lieb parameter $v$ of Subsection~\ref{subsec: TL algebras},
with $v^2$ of quantum characteristic $e$, let
$\pi:R_e^{\La_0}(d)\longrightarrow\mathrm{TL}_d(v)$ be the composite
of the Brundan--Kleshchev isomorphism~\cite[Theorem~3.5]{HM10}
and the Hecke quotient $T_i\mapsto vU_i-1$.

\begin{proposition}\label{prop: TL graded quotient all e}
For every $e\ge2$ and $d\ge0$, $\ker\pi=\calI_e(d)$ is homogeneous.
The quotient $\mathrm{TL}_e(d):=R_e^{\La_0}(d)/\calI_e(d)$ has
as a graded cellular basis the images of $\psi_{\ttS,\ttT}$ with
$\lambda_1\le2$.  Its cell modules are the graded Specht modules
$S_e(\lambda)$.
\end{proposition}

Plaza and Ryom-Hansen~\cite[Theorems~3.2 and~6.12]{PRH14}
prove this identification over $\C$ under an odd-order assumption
on $v$.
\begin{proof}
To identify the kernel for all $e\ge2$, we work in the Hecke algebra
through the Brundan--Kleshchev isomorphism~\cite[Theorem~3.5]{HM10}.
For $d\ge3$, the symmetrizer
$x_{(3)}=\sum_{w\in\frakS_3}T_w$ has Temperley--Lieb image
\[
v^3U_1U_2U_1-v^2U_1^2+vU_1=0.
\]
Writing $x_\lambda=\sum_{w\in\frakS_\lambda}T_w$, parabolic coset
factorization gives $x_\lambda=(\sum_aT_a)x_{(3)}$ when $\lambda_1>2$.
Thus the Murphy elements $m_{\ttS,\ttT}$ of these shapes lie in the
Hecke kernel~\cite[Definition~3.6 and Theorem~3.7]{HM10}.
The remaining Murphy basis elements number
$\sum_{\lambda\vdash d,\,\lambda_1\le2}|\bbT(\lambda)|^2
=\dim\mathrm{TL}_d(v)$, so dimension comparison identifies the
kernel with the span of the Murphy elements of shapes with
$\lambda_1>2$.  For $d<3$, the kernel is zero.
No quantum factorial is inverted.

Under the Brundan--Kleshchev isomorphism,
Hu--Mathas triangularity~\cite[Lemma~5.4]{HM10} identifies
the inverse image of this kernel in $R_e^{\La_0}(d)$
with $\calI_e(d)$. 
Thus $\calI_e(d)$ is a homogeneous cellular ideal, and the remaining
basis elements descend to the quotient.
The cell modules retain their tableau degrees, so they are the graded
Specht modules $S_e(\lambda)$ of Theorem~\ref{thm: graded Specht module},
without a further shift~\cite[Corollary~5.10]{HM10}.
\end{proof}

Summing the degrees of the surviving tableau pairs gives
\begin{equation}\label{eq: TL graded dimension}
\grad_q\mathrm{TL}_e(d)
=\sum_{\substack{\lambda\vdash d\\\lambda_1\le2}}
 \bigl(F_\lambda^{(e)}(q)\bigr)^2.
\end{equation}

\subsection{Coefficient-sequence properties} 
We recall and introduce the coefficient-sequence properties used throughout the paper.

\begin{definition} \label{def: unimodal} \hfill
\ben
\item A sequence $\bfa = (a_1,\ldots,a_r) \in \Z_{\ge 0}^r$  is said to be \emph{unimodal} if
$$
 a_1 \le a_2 \le \ldots \le  a_{k-1} \le  a_{k} \ge a_{k+1} \ge \ldots \ge a_r  \quad  \text{ for some $1 \le k \le r$.}
$$

\item A Laurent polynomial $L(x) = \sum_{i=-s}^r a_i x^{i}$ in $\Z_{\ge 0}[x^{\pm 1}]$
is said to be \emph{unimodal}
if $(a_{-s},\ldots,a_r) \in \Z_{\ge 0}^{r+s+1}$  is unimodal. It has a \emph{peak at} $j$ if $a_j=\max_i a_i$.
\ee
\end{definition}

\begin{definition} \label{def: bottom-heavy} \hfill
\ben
\item A sequence $\bfa = (a_1,\ldots,a_r) \in \Z_{\ge 0}^r$ is said to be \emph{log-concave} if
$$
a_k^2 \ge a_{k-1}a_{k+1} \qquad \text{ for all } 1 < k < r.
$$
\item A Laurent polynomial
$\sum_{i=m}^{n}a_ix^i
\in\mathbb Z_{\ge0}[x^{\pm1}]$
with $a_m,a_n>0$ is \emph{log-concave} if
$a_i>0$ for all $m\le i\le n$ and
\[
a_i^2\ge a_{i-1}a_{i+1}
\qquad\text{for all }m<i<n.
\]
\item A Laurent polynomial
$\sum_{j\in\mathbb Z}a_jx^j
\in\mathbb Z_{\ge0}[x^{\pm1}]$
 is \emph{negative-heavy} (resp. \emph{positive-heavy})  if
\[
a_{-k}\ge a_k
\quad
(\text{resp. }a_k\ge a_{-k})
\qquad\text{for all }k\in\mathbb Z_{\ge1}.
\]
\ee
\end{definition}

Every positive log-concave sequence is unimodal.

When \(e=2\), all generators in the grading
\eqref{eq: grading} have even degree. Since each graded Specht
module is generated by a homogeneous vector, its graded dimension,
and any degree shift of it, is supported on a single parity
of degrees.
  In statements specifically for $e=2$, unimodality and log-concavity 
are tested on the coefficient sequence in that occupied parity.  
This convention does not mean
that zeros are inserted in the degrees of the opposite parity.

\begin{remark}\label{rmk: bottom-heavy}

Hodge theory provides important tools for studying coefficient
inequalities in combinatorics (\cite{Stanley1987,HuhKatz2012}).
For a sequence $(a_k,\ldots,a_l)$, top-heaviness means
$a_i\le a_{k+l-i}$ for $k\le i<(k+l)/2$. We call the reverse
inequalities bottom-heaviness.
These properties compare coefficients at equal distances from
the midpoint $(k+l)/2$ and are unchanged by a degree shift.

In contrast, our negative- and positive-heaviness compare
$a_{-i}$ with $a_i$ for $i\ge1$, with coefficients outside
the given range understood to be zero.
Thus they use the fixed origin of the grading and depend on
the degree shift.
For $G_\lambda^{(e)}(q)$, the shift by
$-\df(\Lambda,\cont(\lambda))$ is motivated by the
categorification of the Shapovalov form.
See Proposition~\ref{prop: bar-inv} and~\cite{OP14}.

\end{remark}

\section{Weighted path models from the graded branching rule} \label{sec: path model}

In this section, we introduce $q$-weighted path models arising from the graded branching rule in Theorem~\ref{thm: branching}. 
These models provide explicit realizations of the graded dimensions of $S_e(\lambda)$ for thin partitions, giving a combinatorial description of the grading.

Although the constructions are simple, they play a central role in our approach, allowing us to derive explicit formulas and analyze structural properties such as unimodality.

\subsection{Lattice paths and Dyck paths}

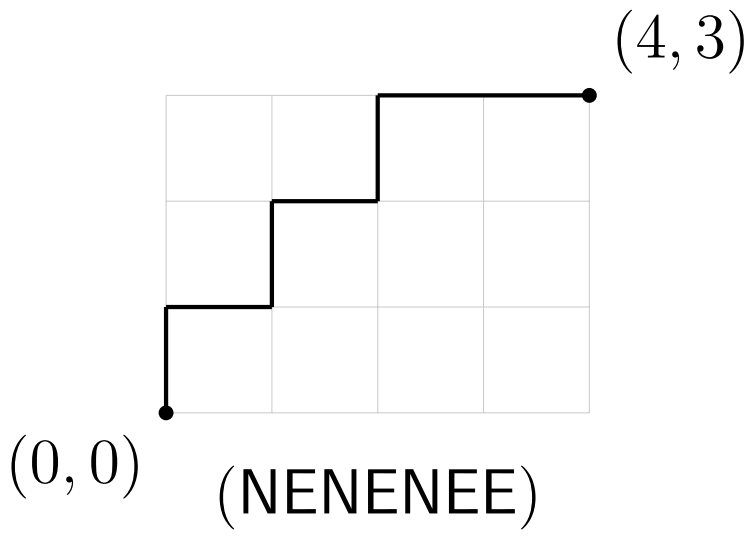
\begin{figure}[h]
\centering
\begin{tikzpicture}[scale=0.7]
\draw[step=1cm, gray!40, very thin] (0,0) grid (4,3);

\draw[thick, black]
(0,0)--(0,1)
(1,1)--(1,2)
(2,2)--(2,3);

\draw[thick, black]
(0,1)--(1,1)
(1,2)--(2,2)
(2,3)--(3,3)
(3,3)--(4,3);

\fill (0,0) circle (2pt) node[below left] {$(0,0)$};
\fill (4,3) circle (2pt) node[above right] {$(4,3)$};

\node at (2, -0.8) {
$ (\sfN\sfE\sfN\sfE\sfN\sfE\sfE) $
};

\end{tikzpicture}
\caption{A lattice path from $(0,0)$ to $(4,3)$.}
\label{figure:1}
\end{figure}

Unless otherwise specified, all lattice paths considered in this paper
consist of \emph{east steps} $\sfE=(1,0)$ and \emph{north steps}
$\sfN=(0,1)$.
For a vertex $v=(x,y)$, we call $\sfh(v):=x-y$ its \emph{height}.
For a step $\sfS:u\to v$, we call
\begin{equation}\label{eq: path heights}
\overset{\gets}{\sfh}(\sfS):=\sfh(u)
\qquad\text{and}\qquad
\overset{\to}{\sfh}(\sfS):=\sfh(v)
\end{equation}
its \emph{starting height} and \emph{ending height}, respectively.
An east step increases height by $1$, while a north step decreases it by $1$.
Under the change of coordinates $(t,\sfh)=(x+y,x-y)$, east and north steps
become northeast and southeast steps, respectively.
Thus $\sfh(v)$ is the vertical coordinate in these coordinates.
We continue to draw paths in the original $(x,y)$-plane.
For nonnegative integers $m$ and $n$, a lattice path from $(0,0)$
to $(m,n)$ is a sequence of $m$ east steps and $n$ north steps.
See Figure~\ref{figure:1}.

We denote by \(\calL_{m,n}\) the set of all lattice paths from
\( (0,0) \) to \((m,n)\). Note that the number of lattice paths in
\(\calL_{m,n}\) is the binomial coefficient
\[
\binom{m+n}{n} =\binom{m+n}{m},
\]
which, for $m,n\ge0$ with $m+n>0$, satisfies the recurrence relation
\begin{align} \label{eq: recurrence binomial}
\binom{m+n}{n} =\binom{m+n-1}{n} + \binom{m+n-1}{n-1}.    
\end{align}
Here, $\binom{0}{0}=1$, and for $N\ge0$ we set
$\binom{N}{k}=0$ if $k<0$ or $k>N$.

Note that the number of lattice paths in $\calL_{m,n}$ is exactly the same as the number of standard tableaux of shape $(m|n)=(m+1,1^{n})$,
which is of hook shape. For instance, the lattice path in Figure~\ref{figure:1}
corresponds to the hook partition $\la=(4|3)$,
whose Young diagram is 
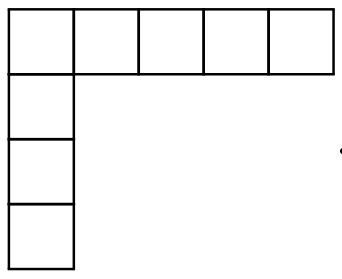
\[
\raisebox{1.3em}{\ydiagram{5,1,1,1}}.
\]
The bijection between $\calL_{m,n}$ and standard Young tableaux of shape
$\lambda=(m|n)$ is described as follows. 
Given a lattice path $\ttL\in\calL_{m,n}$, read the steps of $\ttL$  in order from
$(0,0)$ to $(m,n)$ and label them by the integers $2,3,\dots,m+n+1$.
For each east step $\sfE$, place its label in the first row of the tableau (from left to right), and for each north step $\sfN$, place its label in the first column (from top to bottom), excluding the corner node $[1,1]$.
Finally, put the label $1$ in the corner node. Thus the standard tableau corresponding to Figure~\ref{figure:1} is
$$
\young(13578,2,4,6).
$$

A \emph{Dyck path} is a lattice path that never goes above the
diagonal \(y=x\). We denote by \(\calD_{m,n}\) the set of all Dyck
paths from \( (0,0) \) to \((m,n)\). Note that, at every point along
such a path, the number of east steps taken is at least the number of
north steps taken. Thus we have \(m \ge n\). The number of Dyck paths
in \(\calD_{m,n}\) is given by
\begin{align*}
\sfC_{m,n}  :=  \dfrac{m-n+1}{m+1} \binom{m+n}{n},  
\end{align*}
which is known as the \emph{Catalan triangular number at $(m,n)$}. In particular, when $m=n$, $\sfC_{n,n}$
is the \emph{$n$th Catalan number}. 
For $m\ge n\ge0$ with $m+n>0$, the Catalan triangular numbers
satisfy the recurrence
\begin{align} \label{eq: Catalan recurrence}
\sfC_{m,n} = \sfC_{m-1,n} + \sfC_{m,n-1}.    
\end{align}
Here, $\sfC_{0,0}=1$, and we set $\sfC_{m,n}=0$
whenever $m<n$ or $n<0$.

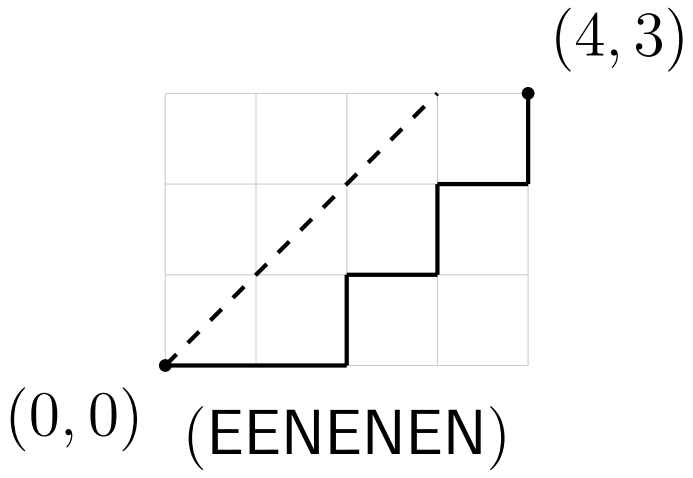
\begin{figure}[h]
\centering
\begin{tikzpicture}[scale=0.6]

\draw[step=1cm, gray!40, very thin] (0,0) grid (4,3);

\draw[dashed, thick] (0,0) -- (3,3);

\draw[thick, black]
(2,0)--(2,1)
(3,1)--(3,2)
(4,2)--(4,3);

\draw[thick, black]
(0,0)--(1,0)
(1,0)--(2,0)
(2,1)--(3,1)
(3,2)--(4,2);

\node at (2, -0.8) {
$ (\sfE\sfE\sfN\sfE\sfN\sfE\sfN) $
};

\fill (0,0) circle (2pt) node[below left] {$(0,0)$};
\fill (4,3) circle (2pt) node[above right] {$(4,3)$};

\end{tikzpicture}
\caption{A Dyck path from $(0,0)$ to $(4,3)$.}
\label{figure:2}
\end{figure}

Note that the number of Dyck paths in $\calD_{m,n}$ is exactly the same as
the number of standard tableaux of two-row shape $(m,n)$. For instance,
the partition corresponding to Figure~\ref{figure:2} is $\la= (4,3)$,
whose Young diagram is 
$$
\raisebox{0.4em}{\ydiagram{4,3}}. 
$$
The bijection between $\calD_{m,n}$ and standard Young tableaux of shape
$\lambda=(m,n)$ is described as follows. 
Given a Dyck path $\ttD\in\calD_{m,n}$, read the steps of $\ttD$ in order from $(0,0)$ to $(m,n)$ and label them by the integers $1,2,\dots,m+n$.
For each east step $\sfE$, place its label in the first row of the tableau (from left to right), and for each north step $\sfN$, place its label in the second row (from left to right).

Similarly, the number of Dyck paths in $\calD_{m,n}$ is exactly the same as the number of standard tableaux of two-column shape $(m,n)'=(2^n,1^{m-n})$. The bijection between them is obtained by interchanging rows and columns
in the construction above.
Thus the standard tableaux corresponding to Figure~\ref{figure:2} are
$$
\young(1246,357) \qtq  \young(13,25,47,6) \ .
$$
The two tableaux are related by taking the transpose.

These classical path models will serve as the backbone for our $q$-weighted constructions.

\subsection{$q$-Dyck path model for two-line shapes}
In this subsection, we construct $q$-Dyck path models that realize
the (co)graded dimensions of Specht modules of two-line shapes. 

\smallskip
We first consider two-column shapes.
Recall \( e\in \Z_{\ge 2} \).
For each step $\sfS$ in a Dyck path $\ttD\in\calD_{m,n}$, we assign an \emph{$e$-weight} $\wt_e(\sfS)$, which is a monomial in $\Z[q^{\pm1}]$ as follows:
\begin{eqnarray} &&
\parbox{85ex}{
\begin{enumerate}
\item[{\rm (C1)}] $\wt_e((x-1,y) \to (x,y)) = 1$,
\item[{\rm (C2)}] $\wt_e((x,y-1) \to (x,y)) = \bc
q & \text{ if } x-y \equiv_e -2, \\
q^{-1} & \text{ if } x-y \equiv_e -1, \\
1& \text{ otherwise.}
\ec$
\end{enumerate}
}\label{eq: two column model}
\end{eqnarray}
The \emph{$e$-weight} of $\ttD$ is given by the product of the $e$-weights of each step in $\ttD$. 

\begin{proposition} \label{prop: two column graded model}
Let $\la=(m,n)'=(2^{n},1^{m-n})$  $(m \ge n \ge 0)$ be a partition with at most two columns. Then we have
$$
F_{\la}^{(e)}(q) = \sum_{\ttD \in \calD_{m,n}} \wt_e(\ttD). 
$$
\end{proposition}

\begin{proof}  
It suffices to show that for a standard tableau $\ttT$ of shape \( \la \)
and the corresponding Dyck path $\ttD$, we have
\[
q^{\deg_e(\ttT)} = \wt_e(\ttD).
\]
Let $r \in \{1,2,\dots,m+n\}$. If the node $A=\boxed{r}$ lies in the first column of $\ttT$, 
then it does not contribute to $\deg_e(\ttT)$ by definition.
On the other hand, suppose that $\boxed{r}$ lies in the second column of $\ttT$, and let $(2^{b},1^{a-b})$ be the shape of $\ttT_{\le r-1}$.
Then $\boxed{r}$ is located at $[b+1,2]$, and hence its residue is $1-b$ modulo $e$.
The only addable node of $\ttT_{\le r}$ strictly below
$\boxed{r}$ that can have the same residue as $\boxed{r}$
is $[a+1,1]$, whose residue is $-a$ modulo $e$.
If $a>b+1$, the other addable node strictly below $\boxed{r}$
is $[b+2,2]$, whose residue $-b$ differs from $1-b$ modulo $e$.
If $a>b+1$, the unique removable node of $\ttT_{\le r}$
strictly below $\boxed{r}$ is located at $[a,1]$,
whose residue is $1-a$ modulo $e$.
If $a=b+1$, there is no removable node strictly below $\boxed{r}$.
Thus we have
\[
d_A\bigl((2^{b+1},1^{a-b-1})\bigr)
=
\delta(1-b \equiv_e -a) - \delta(1-b \equiv_e 1-a).
\]
When $a=b+1$, the second term vanishes because
$1-b\not\equiv_e1-a$ for $e\ge2$.

Since the entries in the first column (resp.\ the second column) of $\ttT$ correspond to east steps (resp.\ north steps) in $\ttD$, 
it follows that for $r \in \{1,2,\dots,m+n\}$, if the shape of $\ttT_{\le r-1}$ is $(a,b)'=(2^b,1^{a-b})$, then the $r$th step of $\ttD$ starts at $(a,b)$.
Comparing the definition of $\wt_e(\ttD)$ with~\eqref{eq: degree} completes the proof.
\end{proof}

\begin{corollary}
  Let $\la= (m,n)' = (2^n,1^{m-n})$ be a partition with at most two columns.
  If $m+n>0$, then we have
\begin{align} \label{eq: branching in two column}
F_{(m,n)'}^{(e)}(q) \hspace{-.2ex} = \hspace{-.2ex} F_{(m-1,n)'}^{(e)}(q) \hspace{-.2ex} + \hspace{-.2ex} q^{\chi_e(m,n)} F_{(m,n-1)'}^{(e)}(q), 
\ \text{where} \
\chi_e(m,n) = \bc
1 & \text{if } m-n \equiv_e -2, \\
-1 & \text{if } m-n \equiv_e -1, \\
0 & \text{otherwise.}
\ec
\end{align}
Here, $F_{(0,0)'}^{(e)}(q)=F_{\emptyset}^{(e)}(q)=1$,
and we set $F_{(a,b)'}^{(e)}(q)=0$
if $a<b$, $a<0$, or $b<0$.
\end{corollary}

\begin{proof}
For each $\ttD\in\calD_{m,n}$, the last step is either
$\sfE=(m-1,n)\to(m,n)$ or $\sfN=(m,n-1)\to(m,n)$.
By Proposition~\ref{prop: two column graded model},
\[
F_{(m,n)'}^{(e)}(q)
=\wt_e(\sfE)F_{(m-1,n)'}^{(e)}(q)
+\wt_e(\sfN)F_{(m,n-1)'}^{(e)}(q).
\]
The assertion follows from
\[
\wt_e(\sfE)=1,
\qquad
\wt_e(\sfN)=q^{\chi_e(m,n)}.
\qedhere
\]
\end{proof}

We also call \eqref{eq: branching in two column} a branching rule,
as it expresses Theorem~\ref{thm: branching} in the path model of
Proposition~\ref{prop: two column graded model}.

\smallskip
Now we consider two-row shapes. For each step $\sfS$ in a Dyck path $\ttD\in\calD_{m,n}$, we assign an \emph{$e$-coweight} $\cowt^e(\sfS)$, which is a monomial in $\Z[q^{\pm1}]$ as follows:
\begin{eqnarray} &&
\parbox{85ex}{
\begin{enumerate}
\item[{\rm (R1)}] $\cowt^e((x-1,y) \to (x,y)) = 1$,
\item[{\rm (R2)}] $\cowt^e((x,y-1) \to (x,y)) = \bc
q^{-1} & \text{ if } x-y \equiv_e -2, \\
q & \text{ if } x-y \equiv_e -1, \\
1& \text{ otherwise.}
\ec$
\end{enumerate}
} \label{eq: two row model}
\end{eqnarray}
For a Dyck path $\ttD \in \calD_{m,n}$ with $m \ge n \ge 0$,
the $e$-coweight of $\ttD$ is given by the product of the $e$-coweights of each step in $\ttD$. 

Proposition~\ref{prop: two column graded model} and Lemma~\ref{lem: transpose} give the following result.

\begin{proposition} \label{prop: two row graded model}
Let $\la=(m,n)$  $(m \ge n \ge 0)$ be a partition with at most two rows. Then we have
$$
G_{(m,n)}^{(e)}(q) = \sum_{\ttD \in \calD_{m,n}} \cowt^e(\ttD). 
$$
Furthermore, if $m+n>0$, we have
\begin{align} \label{eq: branching in two row}
G_{(m,n)}^{(e)}(q) =  G_{(m-1,n)}^{(e)}(q) + q^{\chi^e(m,n)} G_{(m,n-1)}^{(e)}(q),
\   \text{where} \   
\chi^e(m,n) = \bc
-1 & \text{ if } m-n \equiv_e -2, \\
1 & \text{ if } m-n \equiv_e -1, \\
0 & \text{ otherwise.}
\ec
\end{align}
Here, $G_{(0,0)}^{(e)}(q)=G_{\emptyset}^{(e)}(q)=1$,
and we set $G_{(a,b)}^{(e)}(q)=0$
if $a<b$, $a<0$, or $b<0$.
\end{proposition}

\begin{example}
  Let \( e=3 \) and \( (m,n)=(3,2) \). Then there are five Dyck
  paths in $\calD_{3,2}$:
  
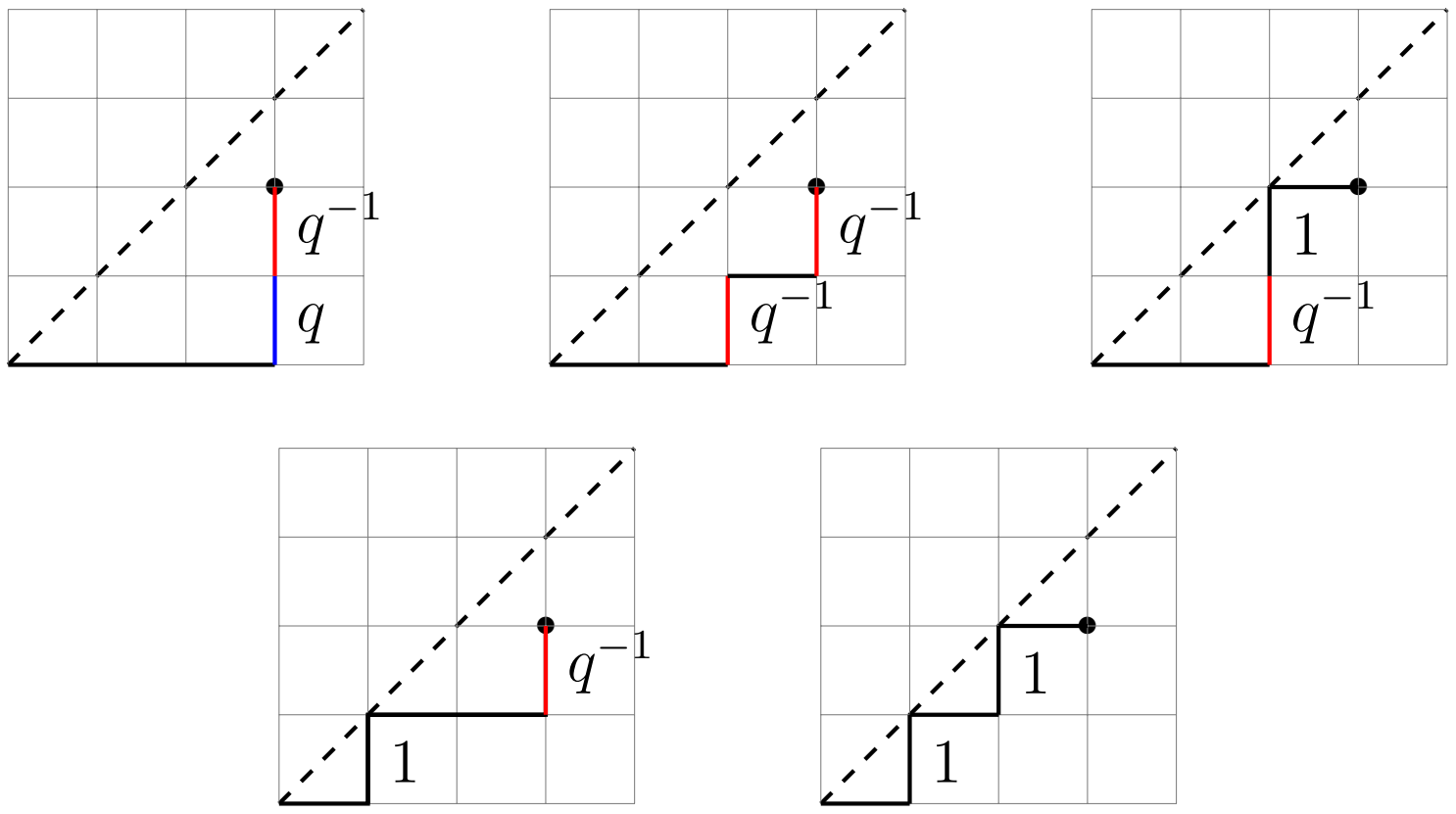
\begin{center}
    \begin{tikzpicture}[scale=0.6]
      \node[black,font=\tiny] at (3,2) {\( \bullet \)};
      \draw[dashed,black,thick](0,0)--(4,4);
      \draw[help lines] (0,0) grid (4,4);

      \draw[black,thick](0,0)--(3,0);
      \draw[blue,thick](3,0)--(3,1);
      \draw[red,thick](3,1)--(3,2);
      \node[above right] at (3,0) {\( q \)};
      \node[above right] at (3,1) {\( q^{-1} \)};
    \end{tikzpicture} \qquad
    \begin{tikzpicture}[scale=0.6]
      \node[black,font=\tiny] at (3,2) {\( \bullet \)};
      \draw[dashed,black,thick](0,0)--(4,4);
      \draw[help lines] (0,0) grid (4,4);

      \draw[black,thick](0,0)--(2,0);
      \draw[red,thick](2,0)--(2,1);
      \draw[black,thick](2,1)--(3,1);
      \draw[red,thick] (3,1)--(3,2);
      \node[above right] at (2,0) {\( q^{-1} \)};
      \node[above right] at (3,1) {\( q^{-1} \)};
    \end{tikzpicture} \qquad
    \begin{tikzpicture}[scale=0.6]
      \node[black,font=\tiny] at (3,2) {\( \bullet \)};
      \draw[dashed,black,thick](0,0)--(4,4);
      \draw[help lines] (0,0) grid (4,4);

      \draw[black,thick](0,0)--(2,0);
      \draw[red,thick](2,0)--(2,1);
      \draw[black,thick](2,1)--(2,2);
      \draw[black,thick] (2,2)--(3,2);
      \node[above right] at (2,0) {\( q^{-1} \)};
      \node[above right] at (2,1) {\( 1 \)};
    \end{tikzpicture}

    \vspace{.5cm}
    \begin{tikzpicture}[scale=0.6]
      \node[black,font=\tiny] at (3,2) {\( \bullet \)};
      \draw[dashed,black,thick](0,0)--(4,4);
      \draw[help lines] (0,0) grid (4,4);

      \draw[black,thick](0,0)--(1,0)--(1,1)--(3,1)--(3,2);
      \draw[black,thick](1,0)--(1,1);
      \draw[black,thick](1,1)--(3,1);
      \draw[red,thick](3,1)--(3,2);
      \node[above right] at (1,0) {\( 1 \)};
      \node[above right] at (3,1) {\( q^{-1} \)};
    \end{tikzpicture} \qquad
    \begin{tikzpicture}[scale=0.6]
      \node[black,font=\tiny] at (3,2) {\( \bullet \)};
      \draw[dashed,black,thick](0,0)--(4,4);
      \draw[help lines] (0,0) grid (4,4);

      \draw[black,thick](0,0)--(1,0);
      \draw[black,thick] (1,0)--(1,1);
      \draw[black,thick] (1,1)--(2,1);
      \draw[black,thick] (2,1)--(2,2);
      \draw[black,thick] (2,2)--(3,2);
      \node[above right] at (1,0) {\( 1 \)};
      \node[above right] at (2,1) {\( 1 \)};
    \end{tikzpicture}
  \end{center}
Each monomial attached to a north step represents the coweight of that step.
Consequently, we obtain
\[
G_{(3,2)}^{(3)}(q) = q^{-2} + 2q^{-1} + 2.
\]
\end{example}  

\subsection{$q$-lattice path model for hook shapes} 
In this subsection, we construct $q$-lattice path models
that realize \emph{shifted} (co)graded dimensions of Specht modules associated with hook partitions $(m|n)$. 
Throughout this subsection, we fix $\la=(m|n)$ with $m,n\ge0$.
Note that
\[
F_{(0|0)}^{(e)}(q)=G_{(0|0)}^{(e)}(q)=1,
\]
and we set $F_{(a|b)}^{(e)}(q)=G_{(a|b)}^{(e)}(q)=0$
if $a<0$ or $b<0$.

\begin{lemma} 
If $m+n>0$, we have
$$
F_{(m|n)}^{(e)}(q) = q^{\xi_e(m|n)} F_{(m-1|n)}^{(e)}(q) + F_{(m|n-1)}^{(e)}(q),
$$
where 
$$\xi_e(m|n)=  \delta(n>0)\delta(m \equiv_e 0) + \delta(m+n \equiv_e -1) -  \delta(n>0)\delta(m+n \equiv_e 0).  $$    
\end{lemma}

\begin{proof}  
Let $\ttT\in\bbT(\la)$.
If the node $A=\boxed{m+n+1}$ lies in the first column of $\ttT$, then it does not contribute to $\deg_e(\ttT)$ by definition.
Suppose instead that $A$ lies in the first row of $\ttT$, in which case $m\ge1$.
Then the shape of $\ttT_{\le m+n}$ is $(m-1|n)$, and $A$ is located at $[1,m+1]$. Hence its residue is $m$ modulo $e$.

The addable nodes of $\la=(m|n)$ strictly below $A$ are located at
\[
\begin{cases}
[2,2] \text{ and } [n+2,1], & \text{if } n>0, \\
[2,1], & \text{if } n=0,
\end{cases}
\ 
\text{ whose residues are given by }
\
\begin{cases}
0 \text{ and } -n-1, & \text{if } n>0, \\
-1, & \text{if } n=0.
\end{cases}
\]

On the other hand, if $n>0$, the unique removable node of $\la$
strictly below $A$ is located at $[n+1,1]$,
whose residue is $-n$ modulo $e$.
If $n=0$, there is no removable node of $\la$ strictly below $A$.

Therefore, we obtain
\[
d_A(m|n)
=
\delta(n>0)\delta(m \equiv_e 0)
+ \delta(m \equiv_e -n-1)
- \delta(n>0)\delta(m \equiv_e -n).
\qedhere
\]
\end{proof}

By Lemma~\ref{lem: transpose}, we also have the following lemma:
\begin{lemma} \label{lem: cograd branching for hook}
If $m+n>0$, we have
$$
G_{(m|n)}^{(e)}(q) =  G_{(m-1|n)}^{(e)}(q) + q^{\xi^e(m|n)} G_{(m|n-1)}^{(e)}(q),
$$
where 
$$\xi^e(m|n)= -\delta(m>0)\delta(n \equiv_e 0) - \delta(m+n \equiv_e -1) + \delta(m>0)\delta(m+n \equiv_e 0).  $$    
\end{lemma}

\begin{remark}
By Lemma~\ref{lem: transpose}, computing $G_{\la}^{(e)}(q)$ is equivalent to computing
$F_{\la'}^{(e)}(q)$. Note that the class of thin partitions is closed under transposition. Thus, in view of Proposition~\ref{prop: bar-inv},  
we will mainly focus on $G_{\la}^{(e)}(q)$ for the remainder of this paper. 
\end{remark}

Now let us consider the shifted cograded  dimension of $S_e(m|n)$ defined as follows:
\begin{equation}
\begin{aligned} \label{eq: scograd}
H_{m,n}^{(e)}(q) &\seteq q^{\floor{n/e}} \;  G_{(m|n)}^{(e)}(q).     
\end{aligned} 
\end{equation}
In particular, $H_{0,0}^{(e)}(q)=1$.
We set $H_{a,b}^{(e)}(q)=0$ if $a<0$ or $b<0$.

\begin{proposition} \label{prop:shifted branching in hook}
If $m+n>0$, we have
$$
H_{m,n}^{(e)}(q) = H_{m-1,n}^{(e)}(q) + q^{\txi^{e}(m|n)}H_{m,n-1}^{(e)}(q), 
$$
where 
\begin{align} \label{eq: txi upe}
\txi^{e}(m|n) = -\delta(m+n\equiv_e -1) + \delta(m+n\equiv_e 0) =  \bc
-1 & \text{ if } m+n \equiv_e -1, \\
1 & \text{ if } m+n \equiv_e 0, \\
0 & \text{ otherwise}. 
\ec
\end{align}
\end{proposition}

\begin{proof} 
The assertion follows from
Lemma~\ref{lem: cograd branching for hook},
the definition of $H_{m,n}^{(e)}(q)$, and the identity
\[
\floor{n/e} + \xi^e(m|n) = \floor{(n-1)/e} + \txi^e(m|n).     \qedhere
\]
\end{proof}

For each step $\sfS$ in a lattice path $\ttL\in\calL_{m,n}$, we assign a \emph{shifted $e$-coweight} $\scowt^e(\sfS)$, which is a monomial in $\Z[q^{\pm1}]$ as follows:
\begin{eqnarray} &&
\parbox{85ex}{
\begin{enumerate}
\item[{\rm (L1)}] $\scowt^e((x-1,y) \to (x,y)) = 1$,
\item[{\rm (L2)}] \label{it: L2} $\scowt^e((x,y-1) \to (x,y)) = \bc
q^{-1} & \text{ if } x+y \equiv_e -1, \\
q & \text{ if } x+y \equiv_e 0, \\
1& \text{ otherwise.}
\ec$
\end{enumerate}
}\label{eq: hook model}
\end{eqnarray}
For a lattice path $\ttL \in \calL_{m,n}$ with $m, n\ge 0$,
the shifted $e$-coweight of $\ttL$ is given by the product of the shifted $e$-coweights of each step in $\ttL$.

From Proposition~\ref{prop:shifted branching in hook} and~\eqref{eq: hook model}, an induction on $m+n$ yields the following.

\begin{proposition} \label{prop: hook graded model}
We have
$$
H_{m,n}^{(e)}(q) = \sum_{\ttL \in \calL_{m,n}} \scowt^e(\ttL). 
$$
\end{proposition}

\begin{example}
Let \( e=3 \) and \( (m,n)=(3,1) \). Then there are four lattice paths in $\calL_{3,1}$:
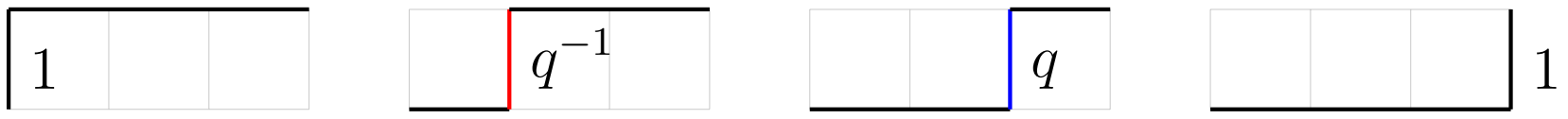
\begin{center}
\begin{tikzpicture}[scale=0.7]

\begin{scope}
\draw[step=1cm, gray!40, very thin] (0,0) grid (3,1);

\draw[black,thick]   (0,0)--(0,1);
\draw[black,thick] (0,1)--(1,1)--(2,1)--(3,1);
\node[above right] at (0,0) {\( 1 \)};
\end{scope}

\begin{scope}[xshift=4cm]
\draw[step=1cm, gray!40, very thin] (0,0) grid (3,1);

\draw[black,thick] (0,0)--(1,0);
\draw[red,thick]   (1,0)--(1,1);
\draw[black,thick] (1,1)--(2,1)--(3,1);
\node[above right] at (1,0) {\( q^{-1} \)};
\end{scope}

\begin{scope}[xshift=8cm]
\draw[step=1cm, gray!40, very thin] (0,0) grid (3,1);

\draw[black,thick] (0,0)--(1,0)--(2,0);
\draw[blue,thick]   (2,0)--(2,1);
\draw[black,thick] (2,1)--(3,1);
\node[above right] at (2,0) {\( q \)};
\end{scope}

\begin{scope}[xshift=12cm]
\draw[step=1cm, gray!40, very thin] (0,0) grid (3,1);

\draw[black,thick] (0,0)--(1,0)--(2,0)--(3,0);
\draw[black,thick] (3,0)--(3,1);
\node[above right] at (3,0) {\( 1 \)};
\end{scope}

\end{tikzpicture}
\end{center}
Each monomial attached to a north step represents the (shifted) coweight of that step.
Consequently, we obtain
\[
H_{3,1}^{(3)}(q) = q^{-1} + 2 + q.
\]
\end{example}

\begin{lemma}\label{lem: hook product}
Let $m,n\ge0$ and $M=m+n$. For $1\le s\le M$, put
\[
x_s=
\begin{cases}
q^{-1},&s\equiv_e-1,\\
q,&s\equiv_e0,\\
1,&\text{otherwise}.
\end{cases}
\]
Then
\[
H_{m,n}^{(e)}(q)=[z^n]\prod_{s=1}^{M}(1+zx_s).
\]
\end{lemma}

\begin{proof}
A path in $\calL_{m,n}$ is determined by the positions $s$ of its $n$
north steps. The north step in position $s$ ends on the line $x+y=s$,
so by~(L2) its shifted coweight is $x_s$. The claim follows from
Proposition~\ref{prop: hook graded model}.
\end{proof}

\section{Factorizations and symmetric decompositions}\label{sec: recursive}

Since \(e-1\) occurs frequently throughout the paper, we set
\[
e'\seteq e-1.
\]

In this section, we organize the recursive and decomposition results
around the basic two-row family
\begin{equation}\label{eq: basic two-row family}
B_n^{(e)}(q):=G_{(n+ e' ,n)}^{(e)}(q) \qquad(n\geq0).
\end{equation}

The difference between the two row lengths is \(e'\).
The factorization below expresses polynomials with larger
two-row differences in terms of this basic family.

\subsection{Recursions for two-row shapes} \label{subsec: recursive}

We first consider \(e=2\) as a simple example.
For nonnegative integers \(m\) and \(k\) satisfying
\(m-1-2k\ge0\) and \((m,k)\ne(1,0)\),
the branching relation~\eqref{eq: branching in two row} gives
\[
  G_{(m,m-1-2k)}^{(2)}(q)
  = G_{(m,m-3-2k)}^{(2)}(q) + G_{(m-2,m-1-2k)}^{(2)}(q) +(q+q^{-1}) G_{(m-1,m-2-2k)}^{(2)}(q).
\]
All coefficients are symmetric, and each index difference is odd.
Together with $G_{(m,0)}^{(2)}(q)=1$ and the convention
$G_{(a,b)}^{(2)}(q)=0$ for $a<b$ or $b<0$,
induction on $m+n$ proves that $G_{(m,n)}^{(2)}(q)$ is symmetric when $m-n$ is odd.

More generally, for arbitrary \( e \), we obtain the following
recursive formula.

\begin{proposition}\label{pro:recur_H_symmetry1}
Let $e\in\Z_{\ge2}$, and let $m,n,u$ be integers satisfying
\[ 
m\ge n\ge0, \quad m-n\equiv_e-1 \qtq 0\le u<e.
\]
If $(m,n,u)\ne(e-1,0,e-1)$, then we have
\begin{equation} \label{eq: recursive palin}
\begin{aligned}
&G_{(m,n)}^{(e)}(q)
= q^{\delta(u<e-1)} G_{(m,n-(u+1))}^{(e)}(q)
   + G_{(m-(u+1),n)}^{(e)}(q) \\
&\quad + \sum_{s=1}^{\floor{(u+1)/2}} (-1)^{s+1}
\left( \binom{u-s}{s-1}(q+\qi)+\binom{u-s}{s} \right)
G_{(m-s,n-s)}^{(e)}(q).
\end{aligned}
\end{equation}
\end{proposition}

\begin{proof}

In the excluded case $(m,n,u)=(e-1,0,e-1)$, the left-hand side
is $1$ and the right-hand side is $0$.

If $n=0$, both sides are $1$ in every nonexcluded case.
Hence assume $n\ge1$ and proceed by induction on $u$.

The case \(u=0\) is exactly~\eqref{eq: branching in two row}.
The case \(u=1\) follows by applying the same branching relation
to each of the two terms in the case \(u=0\).
Now let \( 1 \leq u < e-1 \), and
suppose that the assertion holds for all integers from \( 0 \) to
  \( u \). We prove it for \( u+1 \). By the induction hypothesis for
  \( u \), we have
  \begin{equation} \label{eq: induction setting1}
    \begin{aligned}
      G_{(m,n)}^{(e)}(q)
      &= q\,G_{(m,n-(u+1))}^{(e)}(q) + G_{(m-(u+1),n)}^{(e)}(q) \\
      &\quad + \sum_{s=1}^{\floor{(u+1)/2}} (-1)^{s+1}
        \left( \binom{u-s}{s-1}(q+q^{-1}) + \binom{u-s}{s} \right)
        G_{(m-s,n-s)}^{(e)}(q).
    \end{aligned}
  \end{equation}

  Since \( 1 \leq u < e-1 \), the recursion
  \eqref{eq: branching in two row} gives
  \[
    \begin{aligned}
      G_{(m,n-(u+1))}^{(e)}(q)
      &= q^{-\delta(u= e'-1 )}G_{(m,n-(u+2))}^{(e)}(q)
        + G_{(m-1,n-(u+1))}^{(e)}(q), \\
      G_{(m-(u+1),n)}^{(e)}(q)
      &= G_{(m-(u+2),n)}^{(e)}(q)
        + G_{(m-(u+1),n-1)}^{(e)}(q).
    \end{aligned}
  \]
  When these identities are substituted into~\eqref{eq: induction setting1},
  the first two terms on its right-hand side become
  \begin{equation} \label{eq: induction setting2}
    \begin{aligned}
      &q^{\delta( u+1<e-1  )}G_{(m,n-(u+2))}^{(e)}(q) + G_{(m-(u+2),n)}^{(e)}(q) + 
       \underline{ q\,G_{(m-1,n-(u+1))}^{(e)}(q) + G_{(m-(u+1),n-1)}^{(e)}(q)}.
    \end{aligned}
  \end{equation}

  To rewrite the  two underlined   terms, we apply the induction hypothesis for
  \( u-1 \) to \( (m-1, n-1) \). This gives
  \begin{equation} \label{eq: induction setting3}
    \begin{aligned}
      &q\,G_{(m-1,n-(u+1))}^{(e)}(q)
        + G_{(m-(u+1),n-1)}^{(e)}(q) \\
      &\qquad =
        \sum_{s=1}^{\floor{u/2}+1} (-1)^{s+1}
        \left( \binom{u-s}{s-2}(q+q^{-1}) + \binom{u-s}{s-1} \right)
        G_{(m-s,n-s)}^{(e)}(q).
    \end{aligned}
  \end{equation}

  Substituting \eqref{eq: induction setting2} and~\eqref{eq: induction setting3}
  into~\eqref{eq: induction setting1}, and then applying the
  recurrence relation~\eqref{eq: recurrence binomial} to the binomial coefficients in  these sums, we obtain the
  desired formula for \( u+1 \).
\end{proof}

Taking $u=e-1$ in Proposition~\ref{pro:recur_H_symmetry1} gives
a recurrence with symmetric coefficients, used in
Lemma~\ref{lem: symmetric two row}.  The recurrence below also holds
without the congruence assumption.

For \(e\geq2\) and \(1\leq s\leq\lfloor e/2\rfloor\), define
\begin{equation}\label{eq: w_ie}
I_s^{(e)}(q) \seteq \binom{e-1-s}{s-1}(q+q^{-1})+\binom{e-1-s}{s}
\qtq 
w_s^{(e)}(q)\seteq (-1)^{s+1}I_s^{(e)}(q).
\end{equation}
Thus \(I_s^{(e)}(q)\) is symmetric, while \(w_s^{(e)}(q)\) is the
coefficient that occurs in the recurrence below.

\begin{proposition}\label{pro:recur_palin_general}
Let \( e \geq 2 \). For all integers \( m,n \geq 0 \) satisfying
\( m-n \geq e-1 \), except for \( (m,n) = (e-1,0) \), we have
\begin{equation} \label{eq: recursive palin at e-1}
G_{(m,n)}^{(e)}(q)  =  G_{(m,n-e)}^{(e)}(q) + G_{(m-e,n)}^{(e)}(q)  + \sum_{s=1}^{\floor{e/2}} w_s^{(e)}(q)G_{(m-s,n-s)}^{(e)}(q).
\end{equation}
\end{proposition}

\begin{proof}
We induct on $m+n$.  If $n=0$, then $m\ge e$ and both sides of
\eqref{eq: recursive palin at e-1} equal $1$.
If $m-n=e-1$, apply Proposition~\ref{pro:recur_H_symmetry1}
with $u=e-1$.

For $n\ge1$ and $m-n>e-1$, the induction hypothesis applies to
$(m-1,n)$ and $(m,n-1)$.  Multiply the recurrence for $(m,n-1)$ by
$q^{\chi^e(m,n)}$ and add it to the recurrence for $(m-1,n)$.  The branching relation
\eqref{eq: branching in two row}, together with the $e$-periodicity
of $\chi^e$, gives
\[
\begin{aligned}
G_{(m-e,n)}^{(e)}(q)+G_{(m,n-e)}^{(e)}(q) &=G_{(m-1,n)}^{(e)}(q)+q^{\chi^e(m,n)}G_{(m,n-1)}^{(e)}(q)\\
&\quad-\sum_{s=1}^{\lfloor e/2\rfloor}w_s^{(e)}(q)
\left(G_{(m-1-s,n-s)}^{(e)}(q)
+q^{\chi^e(m,n)}G_{(m-s,n-1-s)}^{(e)}(q)\right)\\
&=G_{(m,n)}^{(e)}(q)
-\sum_{s=1}^{\lfloor e/2\rfloor}w_s^{(e)}(q)G_{(m-s,n-s)}^{(e)}(q).
\end{aligned}
\]
This proves the recurrence and completes the induction.
\end{proof}

For $k \ge 2$, we define a $q$-deformation of $k$, called the \emph{$q$-number $\langle k\rangle_q$ of $k$}, as follows:
\[
\langle k\rangle_q \seteq q + (k-2) + q^{-1}.
\]
Note that $\Ang{2}_q=q+q^{-1}$.

From the definition above, one easily checks that $I_{1}^{(e)}(q)=\Ang{e}_q$.

We record the cases $e=2,3,4$ of
Proposition~\ref{pro:recur_palin_general}, where $m-n\ge e-1$ and
$(m,n)\ne(e-1,0)$:
\begin{subequations} \label{eq: recu e le 6}
\begin{align}
G_{(m,n)}^{(2)}(q)
&= G_{(m,n-2)}^{(2)}(q) + G_{(m-2,n)}^{(2)}(q)
  + \Ang{2}_q\,G_{(m-1,n-1)}^{(2)}(q), 
  \label{eq: recursive palin at e-1 and e=2}\allowdisplaybreaks \\
G_{(m,n)}^{(3)}(q)
&= G_{(m,n-3)}^{(3)}(q) + G_{(m-3,n)}^{(3)}(q)
  + \Ang{3}_q\,G_{(m-1,n-1)}^{(3)}(q),
  \label{eq: recursive palin at e-1 and e=3}\allowdisplaybreaks \\
G_{(m,n)}^{(4)}(q)
&= G_{(m,n-4)}^{(4)}(q) + G_{(m-4,n)}^{(4)}(q)
  + \Ang{4}_q\,G_{(m-1,n-1)}^{(4)}(q)  - \Ang{2}_q\,G_{(m-2,n-2)}^{(4)}(q). \label{eq: recursive palin at e-1 and e=4}
\end{align}
\end{subequations}

\subsection{Factorization through the basic family} \label{subsec: factorization}

We shall show that the Laurent polynomials \(G_{(m,n)}^{(e)}(q)\) with \(m-n\ge e-1\) can be expressed as sums of products
of the basic polynomials \(B_k^{(e)}(q)=G_{(k+e',k)}^{(e)}(q)\), with one factor replaced by 
\(G_{(k+e'+\ell,k)}^{(e)}(q)\) for some \(0\le\ell\le e'\).

The following theorem makes this factorization precise.

\begin{theorem} \label{thm: building block with twisted part}
Let \(d\geq1\), \(n\geq0\), and \(0\leq\ell\leq  e'  \). Then
\begin{equation}\label{eq: factorization by basic family}
G_{(n+ed+\ell-1,n)}^{(e)}(q)
=\sum_{\substack{n_1+\cdots+n_d=n\\n_j\geq0}}
G_{(n_d+ e'+\ell  ,n_d)}^{(e)}(q)
\prod_{j=1}^{d-1}B_{n_j}^{(e)}(q).
\end{equation}

In particular, if $\ell=0$, we have
\begin{equation} \label{eq: Narayana recursion}
G_{(n+ed-1,n)}^{(e)}(q)
=
\sum_{\substack{n_1+\cdots+n_d=n\\n_j\geq0}}
\prod_{j=1}^{d}B_{n_j}^{(e)}(q).
\end{equation}

\end{theorem}

\begin{proof}
 We first prove~\eqref{eq: factorization by basic family}.
Set $m=n+ed+\ell-1$ and use the height convention
\eqref{eq: path heights}.

Let \(P\in\calD_{m,n}\). Its initial and final heights are
\[
\sfh(0,0)=0,
\qquad
\sfh(m,n)=ed+\ell-1.
\]
For \(1\le k\le d-1\), let \( \sfE_k  \) be the last east step
ending at height \(ek\). These steps exist and occur in the
order \(\sfE_1,\ldots,\sfE_{d-1}\): after \(\sfE_k\), the path cannot
fall below height \(ek\), since it would then have to cross
from height \(ek-1\) to height \(ek\) again before reaching
its endpoint.

We therefore obtain a unique decomposition
\[
P=P_1\sfE_1P_2\sfE_2\cdots P_{d-1}\sfE_{d-1}P_d.
\]
The heights at the endpoints of the pieces are
\[
\begin{array}{c|c|c}
\text{piece} & \text{initial height} & \text{final height}\\
\hline
P_k\ (1\le k<d) & e(k-1) & ek-1\\
P_d & e(d-1) & ed+\ell-1.
\end{array}
\]

The following example shows the cut when \(e=3\), \(d=2\),
and \(\ell=0\). The bold east step is \(\sfE_1\).

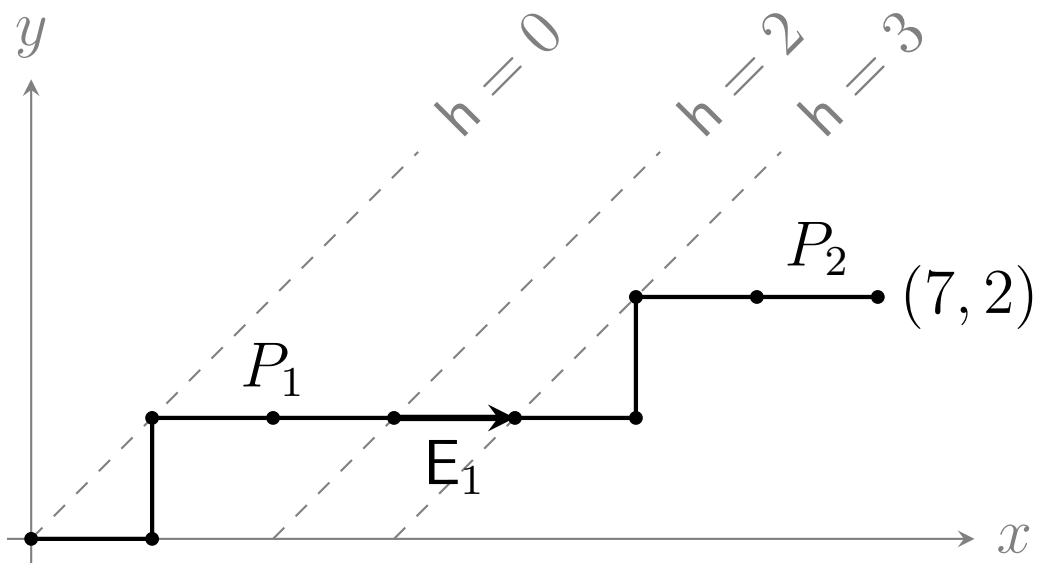
\begin{center}
\begin{tikzpicture}[x=0.8cm,y=0.8cm,>=stealth]
  \draw[->,gray] (-0.2,0)--(7.8,0)
    node[right] {\(x\)};
  \draw[->,gray] (0,-0.2)--(0,3.8)
    node[above] {\(y\)};

  \draw[dashed,gray] (0,0)--(3.2,3.2);
  \draw[dashed,gray] (2,0)--(5.2,3.2);
  \draw[dashed,gray] (3,0)--(6.2,3.2);

  \node[gray,rotate=45,anchor=west]
    at (3.3,3.3) {\(\sfh=0\)};
  \node[gray,rotate=45,anchor=west]
    at (5.3,3.3) {\(\sfh=2\)};
  \node[gray,rotate=45,anchor=west]
    at (6.3,3.3) {\(\sfh=3\)};

  \draw[thick]
    (0,0)--(1,0)--(1,1)--(2,1)--(3,1);
  \draw[very thick,->] (3,1)--(4,1);
  \draw[thick]
    (4,1)--(5,1)--(5,2)--(6,2)--(7,2);

  \foreach \x/\y in
    {0/0,1/0,1/1,2/1,3/1,4/1,5/1,5/2,6/2,7/2}
    \fill (\x,\y) circle (1.3pt);

  \node[above] at (2,1) {\(P_1\)};
  \node[below] at (3.5,1) {\(\sfE_1\)};
  \node[above] at (6.5,2) {\(P_2\)};
  \node[right] at (7,2) {\((7,2)\)};
\end{tikzpicture}
\end{center}

Let \(n_k\) be the number of north steps in \(P_k\), and
translate the initial vertex of \(P_k\) to the origin.
Denote the translated path by \(P_k'\). The endpoint-height
differences show that the number of east steps in \(P_k\) is
\(n_k+e'\) for \(k<d\), and \(n_d+e'+\ell\) for \(k=d\).
Thus
\[
P_k'\in
\begin{cases}
\calD_{n_k+e',n_k}, & 1\le k<d,\\[2pt]
\calD_{n_d+e'+\ell,n_d}, & k=d.
\end{cases}
\]
Indeed, \(P_1\) stays at nonnegative height by the Dyck-path
condition. For \(k>1\), the last-crossing property of
\(\sfE_{k-1}\) ensures that \(P_k\) stays at height at least
\(e(k-1)\). Thus every translated piece stays weakly below
\(y=x\).

Every north step of \(P\) belongs to exactly one piece, so
\[
n_1+\cdots+n_d=n.
\]
Consequently, cutting and translation define a map
\[
\calD_{m,n}
\longrightarrow
\bigsqcup_{\substack{
 n_1+\cdots+n_d=n\\ n_j\geq0}}
\left(
 \prod_{k=1}^{d-1}\calD_{n_k+e',n_k}
\right)
\times\calD_{n_d+e'+\ell,n_d}.
\]

To construct the inverse, concatenate the translated pieces
in their given order, inserting one east step between
successive pieces. The \(k\)th inserted step goes from
height \(ek-1\) to height \(ek\). Every subsequent piece
stays at height at least \(ek\), so this inserted step is
the last east step ending at height \(ek\). The path obtained has
\[
\begin{aligned}
\#\sfE
&=\sum_{k=1}^{d-1}(n_k+e')+(n_d+e'+\ell)+(d-1)
 =n+ed+\ell-1=m,\\
\#\sfN&=n_1+\cdots+n_d=n.
\end{aligned}
\]
It belongs to \(\calD_{m,n}\), and cutting it
recovers the original pieces. Hence the map is a bijection.

Finally, if a north step $\sfN\in P_k$ corresponds to
$\sfN'\in P_k'$ under translation, then
\[
\overset{\to}{\sfh}(\sfN)
=\overset{\to}{\sfh}(\sfN')+e(k-1)
\equiv_e\overset{\to}{\sfh}(\sfN').
\]
The north-step coweights are therefore unchanged, and each
separating east step has coweight \(1\). Thus
\[
\cowt^e(P)=\prod_{k=1}^d\cowt^e(P_k').
\]

The contributions of the translated pieces are
\[
B_{n_k}^{(e)}(q)=G_{(n_k+e',n_k)}^{(e)}(q)
\quad (1\leq k<d),
\qquad
G_{(n_d+e'+\ell,n_d)}^{(e)}(q),
\]
respectively. Summing over all \(n_1,\ldots,n_d\geq0\) with
\(n_1+\cdots+n_d=n\), we obtain
\eqref{eq: factorization by basic family}.

When \(\ell=0\), the last factor is also
\(B_{n_d}^{(e)}(q)\), which gives~\eqref{eq: Narayana recursion}.

When \(d=1\), there are no separating steps and the product over
\(k<d\) is empty. When \(n=0\), the only index tuple is
\(n_1=\cdots=n_d=0\), and all pieces consist entirely of east
steps. Thus the same argument includes both boundary cases.
\end{proof}

Define the basic generating function by
\begin{equation}\label{eq: basic two-row generating function}
\calB_e(t,q):=\sum_{n\geq0}B_n^{(e)}(q)t^n.
\end{equation}
 Now~\eqref{eq: Narayana recursion} gives the following.  
\begin{corollary}\label{cor: basic family power}
For \(d\geq1\) and \(n\geq0\),
\[
G_{(n+ed-1,n)}^{(e)}(q)=[t^n]\calB_e(t,q)^d
\qtq 
\sum_{n\ge0}G_{(n+ed-1,n)}^{(e)}(q)t^n
=\calB_e(t,q)^d.  
\]
\end{corollary}

\subsection{Symmetric decompositions for two-row shapes}

In this subsection, we obtain symmetric decompositions for two-row
polynomials.  The analogous hook decomposition is treated in the next
subsection.  These decompositions have the form
\begin{align}\label{eq: sym decom}
f(q) = s(q) + q^{-1} t(q),
\end{align}
where \( s(q) \) and \( t(q) \) are symmetric Laurent polynomials.
We call~\eqref{eq: sym decom} the \emph{symmetric decomposition}
in the sense of~\cite{BS21}.

We first show that \(G_{(m,n)}^{(e)}(q)\) is symmetric when \(m-n\equiv_e-1\)
and then obtain the decomposition for the remaining cases.

Consider two-row partitions $\la=(m,n)$.
For each $e\in\Z_{\ge 2}$ and $k\in\Z$, consider the diagonal line
\begin{align} \label{eq: e,k diagonal}
x-y = ek+e', \qquad\text{equivalently } y = x-(ek+e').    
\end{align}
We call this line the \emph{$(e,k)$-diagonal}, and refer to the line $y=x$ as the \emph{main diagonal}.
For brevity, we call the collection of all $(e,k)$-diagonals the \emph{$e$-diagonals}.

Then every lattice point lying on or below the main diagonal $y=x$
lies either on an $(e,k)$-diagonal or strictly between the $(e,k)$- and $(e,k+1)$-diagonals
for some $k\ge -1$.

\begin{example}  For $e=3$, the $(3,k)$-diagonals for $k=-1,0,1$ are depicted below:
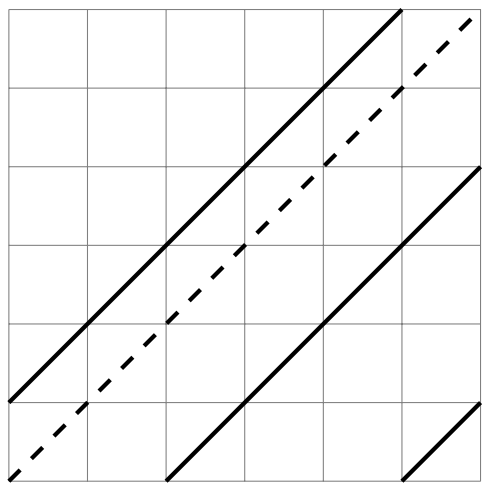
\begin{center}
\begin{tikzpicture}[scale=0.52]
  \draw[help lines] (0,0) grid (6,6);

  \draw[dashed, thick] (0,0) -- (6,6);
  \draw[thick] (0,1) -- (5,6);

  \draw[thick] (2,0) -- (6,4);

  \draw[thick] (5,0) -- (6,1);
\end{tikzpicture}    
\end{center}    
Here, the dashed line represents the main diagonal \(y=x\), and the solid lines depict the \((3,k)\)-diagonals for \(k=-1,0,1\), restricted to their visible parts in the first quadrant.
\end{example}

\begin{lemma}\label{lem: symmetric two row}
The Laurent polynomial $G_{(m,n)}^{(e)}(q)$ is symmetric whenever $(m,n)$ lies on an $(e,k)$-diagonal with $k \ge 0$; i.e.,
when $m -n \equiv_e -1$, we have 
$$\overline{G_{(m,n)}^{(e)}(q)}=G_{(m,n)}^{(e)}(q).$$
\end{lemma} 

\begin{proof}
We proceed by induction on \(m+n\).
If \(n=0\), then \(G_{(m,0)}^{(e)}(q)=1\), so the assertion holds.

Assume that \(n>0\) and that the assertion holds for all pairs
\((m',n')\) satisfying the assumptions with \(m'+n'<m+n\).

Since \(m\ge n\) and \(m-n\equiv_e-1\), we have \(m-n\ge e'\).
Thus Proposition~\ref{pro:recur_palin_general} gives
\[
G_{(m,n)}^{(e)}(q)
=
G_{(m,n-e)}^{(e)}(q)+G_{(m-e,n)}^{(e)}(q)
+\sum_{s=1}^{\lfloor e/2\rfloor}
w_s^{(e)}(q)G_{(m-s,n-s)}^{(e)}(q).
\]
 Every pair \((a,b)\) on the right-hand side satisfying \(a\ge b\ge0\)
also satisfies \(a-b\equiv_e-1\) and \(a+b<m+n\).
Hence the corresponding Laurent polynomial is symmetric
by the induction hypothesis. 

Since each \(w_s^{(e)}(q)\) is symmetric, the right-hand side
is symmetric as well.
\end{proof}

If $(m,n)$ lies on an $e$-diagonal, $G_{(m,n)}^{(e)}(q)$
is symmetric by Lemma~\ref{lem: symmetric two row}.
Otherwise, write $m-n=ek+r$ with $k\ge0$ and $0\le r<e'$.
The point $(m,n)$ lies between the upper neighboring $e$-diagonal
$x-y=ke-1$ and the lower neighboring $e$-diagonal
$x-y=(k+1)e-1$, namely the $(e,k-1)$- and $(e,k)$-diagonals.
Here upper and lower refer to vertical position in the $(x,y)$-plane,
so a smaller height gives a higher diagonal.
When $k=0$, the upper diagonal is $y=x+1$ and cannot meet
a path in $\calD_{m,n}$, since its vertices satisfy $y\le x$.

\begin{proposition}\label{prop: sym decomposition}

Let $(m,n)=(n+ek+r,n)$ with $k\ge0$ and $0\le r<e'$.
Then
\begin{equation}\label{eq: for unimodal step}
G_{(m,n)}^{(e)}(q)
=\scrS_{m,n}^{(e)}(q)+q^{-1}\scrT_{m,n}^{(e)}(q),
\end{equation}
where
\begin{equation}\label{eq: sym decomposition}
\begin{aligned}
\scrS_{m,n}^{(e)}(q)
&=c_{k,r,n}
+\sum_{s=0}^{n}\frakA_{k,r,n}(s)
G_{(s+(k-1)e+e',s)}^{(e)}(q),\\
\scrT_{m,n}^{(e)}(q)
&=\sum_{s=0}^{n-e'+r}\frakB_{k,r,n}(s)
G_{(s+ke+e',s)}^{(e)}(q)
\end{aligned}
\end{equation}
for nonnegative integers $c_{k,r,n}$,
$\frakA_{k,r,n}(s)$, and $\frakB_{k,r,n}(s)$.
Here $\frakA_{0,r,n}(s)=0$, $c_{k,r,n}=0$ for $k\ge1$,
and a sum with negative upper bound is empty.
Both $\scrS_{m,n}^{(e)}(q)$ and $\scrT_{m,n}^{(e)}(q)$
are symmetric about $0$ with nonnegative coefficients.

\end{proposition}

\begin{proof}

For a path meeting an $e$-diagonal, call the remaining path
after its last intersection the \emph{tail}.
If the last intersection is with the upper neighboring diagonal,
it has the form $(s+(k-1)e+e',s)$ with $0\le s\le n$,
and the tail has coweight $1$.
If it is with the lower neighboring diagonal, it has the form
$(s+ke+e',s)$ with $0\le s\le n-e'+r$.
The tail then begins with a north step of coweight $q^{-1}$,
and all subsequent steps have coweight $1$.
The numbers of tails give $\frakA_{k,r,n}(s)$ and
$\frakB_{k,r,n}(s)$, respectively.

Paths meeting no $e$-diagonal have coweight $1$ and are counted
by $c_{k,r,n}$.
For $k=0$, the upper diagonal $y=x+1$ cannot be reached,
so $\frakA_{0,r,n}(s)=0$.
For $k\ge1$, every path meets an $e$-diagonal,
so $c_{k,r,n}=0$.
This gives \eqref{eq: for unimodal step}--\eqref{eq: sym decomposition},
and symmetry follows from Lemma~\ref{lem: symmetric two row}.
\end{proof}

\begin{proposition} \label{prop: symmetric two row}
For a partition $\la=(m,n)$, let $0\le r\le e'$ be such that
$m-n\equiv_e r$. Then 
\[
\text{$G_{\la}^{(e)}(q)$ is symmetric }\iff \ n=0 \quad\text{or}\quad r=e' \quad\text{or}\quad n+r\le  e'-1 .
\]
\end{proposition}

\begin{proof}
If $n=0$, then $G_{(m,0)}^{(e)}(q)$ is constant.
If $r=e'$, symmetry follows from Lemma~\ref{lem: symmetric two row}.
Now suppose that $n>0$ and $r<e'$.
By the symmetric decomposition~\eqref{eq: sym decomposition},
$G_{(m,n)}^{(e)}(q)$ is symmetric if and only if
$\scrT^{(e)}_{m,n}(q)=0$.

Write $m-n=ek+r$ with $k\ge0$.
The polynomial $\scrT^{(e)}_{m,n}(q)$ counts paths whose last
intersection is with the lower neighboring $e$-diagonal
$x-y=ek+e'$, with the initial north-step factor $q^{-1}$ removed
from their tails.
Reaching $(m,n)$ from this diagonal requires at least $e'-r$
north steps, so such a path can exist only if $n\ge e'-r$.
Conversely, under this inequality, put $D=ek+e'$ and
$t=n-(e'-r)$.  The Dyck path
\[
\sfE^D(\sfN\sfE)^t\sfN^{e'-r}
\]
ends at $(m,n)$ and has its last intersection with $x-y=D$
after the last $\sfE$ in $(\sfN\sfE)^t$, or at $(D,0)$ if $t=0$.
Thus $\scrT^{(e)}_{m,n}(q)=0$ exactly when
$n<e'-r$, which is the remaining condition in the statement.
\end{proof}

\begin{corollary} \label{cor: def 0 two colum}
For a two-row partition $(m,n)$ satisfying~\eqref{eq: no intersect condition},
$G_{(m,n)}^{(e)}(q)$ is symmetric.
\end{corollary}

\begin{proof}
Put $r=m-n$, so that $0\le r\le e'$ by~\eqref{eq: no intersect condition}.
If $m-n=e'$, then $r=e'$.
Otherwise $m\le e'-1$, and hence
\[
n+r=n+(m-n)=m\le e'-1.
\]
Therefore the condition in
Proposition~\ref{prop: symmetric two row}
is satisfied in either case. The result follows.
\end{proof}

Since $\scrS^{(e)}_{m,n}(q)$ and $\scrT^{(e)}_{m,n}(q)$ are symmetric, we have
$$
G_{(m,n)}^{(e)}(q)=\scrS^{(e)}_{m,n}(q)+q^{-1}\scrT^{(e)}_{m,n}(q) \qtq 
G_{(m,n)}^{(e)}(q^{-1})=\scrS^{(e)}_{m,n}(q)+q\scrT^{(e)}_{m,n}(q),
$$
and hence
\begin{align*}
\scrS^{(e)}_{m,n}(q) = \dfrac{\qi G_{(m,n)}^{(e)}(q^{-1}) - q G_{(m,n)}^{(e)}(q)}{\qi-q} \qtq 
\scrT^{(e)}_{m,n}(q) = \dfrac{G_{(m,n)}^{(e)}(q) - G_{(m,n)}^{(e)}(q^{-1})}{\qi-q}.
\end{align*}

\subsection{Hook factorizations and decompositions}
We first establish hook factorizations at $e=2$ and then give
symmetric decompositions for arbitrary $e\ge2$.
The factorization formulas for $H_{a,b}^{(2)}(q)$ take different
forms according to the parity of $a-b$, as stated in the
following lemma.

\begin{lemma}\label{lemma: hook = prod two row * hook}
Let $d\ge0$.  If $a\ge2d$, then
\begin{subequations} \label{eq: H1 type B}

\begin{align}
H_{a,a-2d}^{(2)}(q)
&=
\sum_{\substack{n_1+\cdots+n_{d+1}=a-2d\\n_s\ge0}}
H_{n_1,n_1}^{(2)}(q)
\prod_{s=2}^{d+1}B_{n_s}^{(2)}(q).
\label{eq: B even}
\allowdisplaybreaks
\end{align}

If $a\ge2d+1$, then
\begin{align}
H_{a,a-(2d+1)}^{(2)}(q)
&=
\sum_{\substack{n_1+\cdots+n_{d+1}=a-2d-1\\n_s\ge0}}
H_{n_1+1,n_1}^{(2)}(q)
\prod_{s=2}^{d+1}B_{n_s}^{(2)}(q).
\label{eq: B odd}
\end{align}

\end{subequations}
The product is empty when $d=0$.
\end{lemma}

\begin{proof}

We use the hook path model of Proposition~\ref{prop: hook graded model}
and the last-intersection decomposition in the proof of
Theorem~\ref{thm: building block with twisted part}.
Using \eqref{eq: path heights}, for $\epsilon\in\{0,1\}$ and
$P\in\calL_{a,a-2d-\epsilon}$, let $v_j$ be the last vertex of $P$
at height $2j+\epsilon$, for $0\le j\le d$.
As in that proof, cutting at these vertices gives
\[
P=P_0\sfE_1Q_1\cdots\sfE_dQ_d,
\]
where $P_0$ ends at $v_0$, each $\sfE_j$ is a separating east step,
and $Q_j$ ends at $v_j$.
The picture shows the case $\epsilon=0$, $a=4$, and $d=1$.

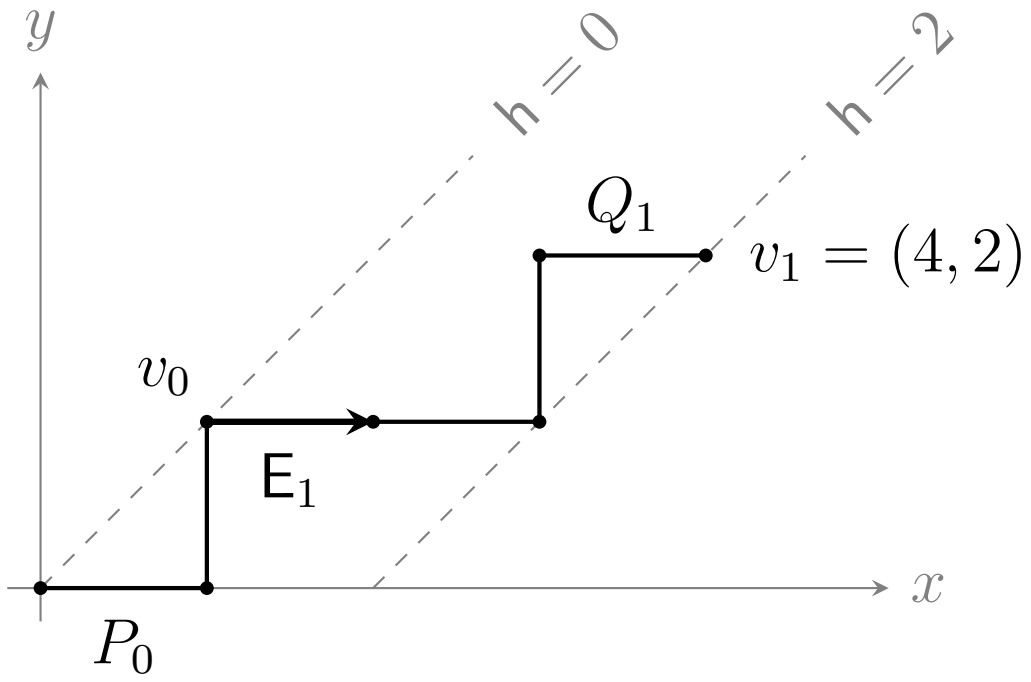
\begin{center}
\begin{tikzpicture}[x=1.1cm,y=1.1cm,>=stealth]
  \draw[->,gray] (-0.2,0)--(5.1,0)
    node[right] {\(x\)};
  \draw[->,gray] (0,-0.2)--(0,3.1)
    node[above] {\(y\)};

  \draw[dashed,gray] (0,0)--(2.6,2.6);
  \draw[dashed,gray] (2,0)--(4.6,2.6);

  \node[gray,rotate=45,anchor=west]
    at (2.7,2.7) {\(\sfh=0\)};
  \node[gray,rotate=45,anchor=west]
    at (4.7,2.7) {\(\sfh=2\)};

  \draw[thick] (0,0)--(1,0)--(1,1);
  \draw[very thick,->] (1,1)--(2,1);
  \draw[thick] (2,1)--(3,1)--(3,2)--(4,2);

  \foreach \x/\y in
    {0/0,1/0,1/1,2/1,3/1,3/2,4/2}
    \fill (\x,\y) circle (1.3pt);

  \node at (0.5,-0.35) {\(P_0\)};
  \node at (1.5,0.65) {\( \sfE_1  \)};
  \node at (3.5,2.3) {\(Q_1\)};

  \node[above left,fill=white,inner sep=1pt]
    at (0.95,1.12) {\(v_0\)};
  \node[right,xshift=4pt]
    at (4,2) {\(v_1=(4,2)\)};
\end{tikzpicture}
\end{center}

Let $n_1$ be the number of north steps in $P_0$, and let $n_{j+1}$
be the number of north steps in $Q_j$.  Write $Q_j'$ for the translation
of $Q_j$ to the origin.  Every vertex after $v_{j-1}$ has height
at least $2j-1+\epsilon$, since otherwise $P$ would return to height
$2j-2+\epsilon$.  Thus
\[
P_0\in\calL_{n_1+\epsilon,n_1},
\qquad Q_j'\in\calD_{n_{j+1}+1,n_{j+1}},
\qquad \sum_{s=1}^{d+1}n_s=a-2d-\epsilon.
\]
The first piece is an unrestricted hook path.
The inverse concatenates the pieces, inserting a separating east step
before each translated tail.  The same height inequality recovers the
last vertices $v_j$, so this is a bijection.

For the coweights, $Q_j$ starts at height $2j-1+\epsilon$.
Since $x+y\equiv_2 x-y$, rules~{\rm (L2)} and~{\rm (R2)} show that
its shifted coweight equals the coweight of $Q_j'$ when $\epsilon=0$,
and equals that coweight with $q$ and $q^{-1}$ interchanged when
$\epsilon=1$.
By Lemma~\ref{lem: symmetric two row}, $B_n^{(2)}(q)$ is symmetric,
since its row-length difference is $1\equiv_2-1$.
Hence each tail contributes $B_{n_{j+1}}^{(2)}(q)$ in either case.
The separating east steps have coweight $1$, and $P_0$ contributes
$H_{n_1+\epsilon,n_1}^{(2)}(q)$.
Summing these products gives \eqref{eq: B even} and \eqref{eq: B odd}.
For $d=0$, the product of tail contributions is empty.
\end{proof}

We now consider a hook partition $\la=(m|n)$.

\begin{proposition} \label{prop: symmetric hook}
The Laurent polynomial $H_{m,n}^{(e)}(q)$ is symmetric if and only if
\[
n=0
\qquad\text{or}\qquad
m+n \not\equiv_e -1.
\]
\end{proposition}

\begin{proof}
Put \(M=m+n\), and let \(x_1,\ldots,x_M\) be as in
Lemma~\ref{lem: hook product}.
If \(M\not\equiv_e-1\), then
\[
\left\lfloor\frac{M+1}{e}\right\rfloor
=
\left\lfloor\frac{M}{e}\right\rfloor.
\]
Thus the numbers of factors with \(x_s=q^{-1}\) and \(x_s=q\)
are equal, and the product is invariant under
\(q\leftrightarrow q^{-1}\).
Hence \(H_{m,n}^{(e)}(q)\) is symmetric.
If \(n=0\), then \(H_{m,0}^{(e)}(q)=1\), so it is also symmetric.

Finally, suppose that \(M\equiv_e-1\) and \(n>0\).
The hook branching rule gives
\[
H_{m,n}^{(e)}(q)
=
H_{m-1,n}^{(e)}(q)+q^{-1}H_{m,n-1}^{(e)}(q),
\]
where $H_{-1,n}^{(e)}(q)=0$.

The polynomials $H_{m-1,n}^{(e)}(q)$ and $H_{m,n-1}^{(e)}(q)$
are symmetric by the case $M\not\equiv_e-1$ above, since
$(m-1)+n=m+(n-1)=M-1\not\equiv_e-1$.
Thus the hook branching rule gives a symmetric decomposition
of the form~\eqref{eq: sym decom}.

Moreover, \(H_{m,n-1}^{(e)}(q)\ne0\).
Therefore,
\[
H_{m,n}^{(e)}(q)-H_{m,n}^{(e)}(q^{-1})
=
(q^{-1}-q)H_{m,n-1}^{(e)}(q)\ne0.
\]
This proves the assertion.
\end{proof}

\section{Generating functions and closed formulas} \label{Closed formulas}

In Section~\ref{sec: recursive}, we obtained recurrences and
factorizations for the graded dimensions.
We shall use them to derive generating functions and closed
formulas for two-row and hook shapes.
We begin with the basic two-row family and the distinguished shapes with
$m-n\equiv_e-1$, and then extend the formulas to all two-row shapes.
Alternative formulas at $e=2$ make the connection with
Narayana polynomials explicit.
For hook shapes, a product formula expresses the graded dimensions,
up to a degree shift, as specializations of elementary symmetric functions.

\subsection{The basic generating function}

Using the coefficients \(w_i^{(e)}(q)\) defined
in~\eqref{eq: w_ie}, put
\[
A_e(t,q):=1-\sum_{i=1}^{\lfloor e/2\rfloor}w_{i}^{(e)}(q)t^i.
\]
We work in the formal power-series ring
$\mathbb Z[q,q^{-1}][[t]]$.

\begin{proposition}\label{prop: basic functional equation}
The basic generating function in
\eqref{eq: basic two-row generating function} satisfies
\begin{equation}\label{eq: basic functional equation}
A_e(t,q)\calB_e(t,q)=1+t^e\calB_e(t,q)^2.
\end{equation}
It is the unique solution of this equation with constant term $1$.
\end{proposition}

\begin{proof}
For simplicity, write $B_n=B_n^{(e)}(q)$,
$\calB(t)=\calB_e(t,q)$, and $w_i=w_i^{(e)}(q)$.
Set $B_j=0$ for $j<0$.  We have $B_0=G_{(e',0)}^{(e)}(q)=1$.

For \(n\ge1\), applying~\eqref{eq: recursive palin at e-1}
to \((m,n)=(n+e',n)\) gives
\[
B_n
=
G_{(n+e',n-e)}^{(e)}(q)
+G_{(n-1,n)}^{(e)}(q)
+\sum_{i=1}^{\lfloor e/2\rfloor}
w_iG_{(n+e'-i,n-i)}^{(e)}(q).
\]
Here, \(G_{(n-1,n)}^{(e)}(q)=0\) and
$G_{(n+e'-i,n-i)}^{(e)}(q)=B_{n-i}$.

If $n\ge e$, then $(n+e',n-e)=((n-e)+2e-1,n-e)$,
so~\eqref{eq: Narayana recursion} with $d=2$ gives
\[
G_{(n+e',n-e)}^{(e)}(q)
=
\sum_{\substack{a+b=n-e\\a,b\ge0}}B_aB_b.
\]
If \(n<e\), this Laurent polynomial is zero,
and the sum is empty. Thus, for every \(n\ge1\),
\[
B_n
=
\sum_{i=1}^{\lfloor e/2\rfloor}w_iB_{n-i}
+\sum_{\substack{a+b=n-e\\a,b\ge0}}B_aB_b.
\]

Multiplying by \(t^n\) and summing over \(n\ge1\), we obtain
\[
\calB(t)-1
=
\left(\sum_{i=1}^{\lfloor e/2\rfloor}w_it^i\right)\calB(t)
+t^e\calB(t)^2.
\]
Indeed, \(B_0=1\), and
\[
\begin{aligned}
\sum_{n\ge1}B_{n-i}t^n
=t^i\calB(t)\quad(i\ge1), \quad
\sum_{n\ge1}
\left(\sum_{\substack{a+b=n-e\\a,b\ge0}}B_aB_b\right)t^n
=t^e\calB(t)^2.
\end{aligned}
\]
Since
$A_e(t,q)=1-\sum_{i=1}^{\lfloor e/2\rfloor}w_it^i$,
this proves~\eqref{eq: basic functional equation}.

Finally, let \(C(t)=\sum_{n\ge0}c_nt^n\) be any solution
with \(c_0=1\). Comparing the coefficients of \(t^n\) gives
\[
c_n
=
\sum_{i=1}^{\lfloor e/2\rfloor}w_ic_{n-i}
+\sum_{\substack{a+b=n-e\\a,b\ge0}}c_ac_b,
\]
where \(c_j=0\) for \(j<0\).
Every coefficient on the right-hand side has index smaller
than \(n\). Hence \(c_n\) is determined by
\(c_0,\ldots,c_{n-1}\), and induction gives \(c_n=B_n\)
for all \(n\ge0\). This proves uniqueness.   
\end{proof}

Let $C(u)=\sum_{s\ge0}\frac1{s+1}\binom{2s}{s}u^s$ be the Catalan
series, characterized by $C(u)=1+uC(u)^2$ and $C(0)=1$
(\cite[Proposition~1.3.1]{Stanley2015}).

The powers of \(C(u)\) are expressed in terms of
the Catalan triangular numbers (\cite[(5.70)]{GKP94}):
\begin{equation}\label{eq: Catalan powers and triangle numbers}
C(u)^k
=\sum_{s\ge0}\sfC_{k+s-1,s}u^s
\qquad(k\ge1).
\end{equation}
Indeed,
\[
[u^s]C(u)^k
=\frac{k}{k+2s}\binom{k+2s}{s}
=\frac{k}{k+s}\binom{k+2s-1}{s}
=\sfC_{k+s-1,s}.
\]

Set \(Y=A_e(t,q)\calB_e(t,q)\).
By Proposition~\ref{prop: basic functional equation}, we have
\[
Y=1+\frac{t^e}{A_e(t,q)^2}Y^2.
\]

Since $A_e(0,q)=1$, the series
$A_e(t,q)^{-1}C(t^e/A_e(t,q)^2)$ satisfies
\eqref{eq: basic functional equation} and has constant term $1$.
Thus uniqueness gives
\begin{equation}\label{eq: basic Catalan solution}
\calB_e(t,q)=\frac1{A_e(t,q)}
 C\!\left(\frac{t^e}{A_e(t,q)^2}\right).
\end{equation}

Thus the functional equation and its solution have been obtained from
the recurrence and path factorization, independently of the closed
formula below.

\subsection{Closed formulas for distinguished two-row shapes}

Combining Corollary~\ref{cor: basic family power} with
\eqref{eq: basic Catalan solution} gives a uniform closed formula.

We use the convention
\[
\binom{N}{k_0,k_1,\ldots,k_r}
:=\frac{N!}{k_0!k_1!\cdots k_r!}
\qquad (k_0+\cdots+k_r=N).
\]

Recall that the Catalan triangular numbers satisfy
\[
\sfC_{d+s,s}
=\frac{d+1}{d+s+1}\binom{d+2s}{s}
\qquad(d,s\geq0).
\]

\begin{theorem}\label{thm:formula_q-number}
Let $e\geq2$ and $d,n\geq0$. Put
$m_d^{(e)}=n+e(d+1)-1$ and
$r=\lfloor e/2\rfloor$.  Then
\begin{equation}\label{eq:q-num_general}
\begin{aligned}
G_{(m_d^{(e)},n)}^{(e)}(q)
= \sum_{s=0}^{\lfloor n/e\rfloor}
 \sfC_{d+s,s} \hspace{-1ex} \sum_{\substack{n_1,\ldots,n_r\geq0\\
                  \sum_{i=1}^r i n_i=n-es}} \hspace{-2ex}
 \binom{d+2s+n_1+\cdots+n_r}
       {d+2s,n_1,\ldots,n_r}
 \prod_{i=1}^r w_{i}^{(e)}(q)^{n_i}.
\end{aligned}
\end{equation}
\end{theorem}

\begin{proof} 
By Corollary~\ref{cor: basic family power}, we have
\[
G_{(n+e(d+1)-1,n)}^{(e)}(q)
=[t^n]\calB_e(t,q)^{d+1}.
\]
 Using~\eqref{eq: basic Catalan solution}
and~\eqref{eq: Catalan powers and triangle numbers}, we obtain
\[
\begin{aligned}
\calB_e(t,q)^{d+1}
&=A_e(t,q)^{-(d+1)}
 C\!\left(\frac{t^e}{A_e(t,q)^2}\right)^{d+1} =A_e(t,q)^{-(d+1)}
 \sum_{s\ge0}\sfC_{d+s,s}
 \left(\frac{t^e}{A_e(t,q)^2}\right)^s\\
&=\sum_{s\ge0}\sfC_{d+s,s}\,
 t^{es}A_e(t,q)^{-(d+1+2s)}.
\end{aligned}
\]
Taking the coefficient of \(t^n\) gives
\[
G_{(n+e(d+1)-1,n)}^{(e)}(q)
=\sum_{s=0}^{\lfloor n/e\rfloor}
 \sfC_{d+s,s}\,
 [t^{n-es}]A_e(t,q)^{-(d+1+2s)}.
\]

Set \(r=\lfloor e/2\rfloor\). By the definition of \(A_e(t,q)\),
for every positive integer \(a\), we have
\[
\begin{aligned}
A_e(t,q)^{-a}
=\left(1-\sum_{i=1}^r w_i^{(e)}(q)t^i\right)^{-a} 
=\sum_{M\ge0}\binom{a+M-1}{M}
 \left(\sum_{i=1}^r w_i^{(e)}(q)t^i\right)^M.
\end{aligned}
\]
The multinomial theorem gives
\[
\left(\sum_{i=1}^r w_i^{(e)}(q)t^i\right)^M
=
\sum_{\substack{n_1,\ldots,n_r\ge0\\n_1+\cdots+n_r=M}}
\binom{M}{n_1,\ldots,n_r}
\prod_{i=1}^r w_i^{(e)}(q)^{n_i}\,
t^{\sum_{i=1}^r i n_i}.
\]
Since \(M=n_1+\cdots+n_r\), we have
\[
\binom{a+M-1}{M}\binom{M}{n_1,\ldots,n_r}
=
\binom{a-1+n_1+\cdots+n_r}{a-1,n_1,\ldots,n_r}.
\]
Consequently,
\[
[t^N]A_e(t,q)^{-a}
=
\sum_{\substack{n_1,\ldots,n_r\ge0\\
                 \sum_{i=1}^r i n_i=N}}
\binom{a-1+n_1+\cdots+n_r}{a-1,n_1,\ldots,n_r}
\prod_{i=1}^r w_i^{(e)}(q)^{n_i}.
\]
Substituting \(a=d+1+2s\) and \(N=n-es\), we obtain
\[
\begin{aligned}
G_{(n+e(d+1)-1,n)}^{(e)}(q)
={}&\sum_{s=0}^{\lfloor n/e\rfloor}\sfC_{d+s,s}
\sum_{\substack{n_1,\ldots,n_r\ge0\\
                 es+\sum_{i=1}^r i n_i=n}}
\binom{d+2s+n_1+\cdots+n_r}{d+2s,n_1,\ldots,n_r}
\prod_{i=1}^r w_i^{(e)}(q)^{n_i}.
\end{aligned} \qedhere  
\] 
\end{proof}

The theorem gives an explicit expression for every \(e\ge2\).  For
\(2\le e\le 4\), it specializes as follows.
\begin{corollary} Let $d,n\ge0$ and $m_{d}^{(e)}=n+ed+e'$ for
$2\le e\le4$. Then we have
\begin{subequations}
\begin{align}
  G_{(m_d^{(2)},n)}^{(2)}(q) 
  &= \sum_{ s = 0 }^{ \lfloor n/2 \rfloor } \sfC_{d+s,s} \binom{d+n}{n-2s}\Ang{2}_q^{n-2s} , \label{eq: closed 2 sym} \allowdisplaybreaks\\
  G_{(m_d^{(3)},n)}^{(3)}(q)
  &  = \sum_{ s = 0 }^{ \lfloor n/3 \rfloor } \sfC_{d+s,s} \binom{d+n-s}{n-3s}\Ang{3}_q^{n-3s}, \label{eq: closed 3 sym} \allowdisplaybreaks\\
  G_{(m_d^{(4)},n)}^{(4)}(q)
  & = \sum_{ s = 0 }^{ \lfloor n/4 \rfloor } \sum_{ \ell = 0 }^{ \lfloor (n-4s)/2 \rfloor }  \sfC_{d+s,s} \binom{d+n-2s- \ell}{d+2s, n-4s-2 \ell, \ell}(-\Ang{2}_q)^\ell\Ang{4}_q^{n-4s-2\ell}.\label{eq: closed 4 sym}
\end{align}    
\end{subequations}
\end{corollary}
\begin{proof}
  The results follow immediately from Theorem~\ref{thm:formula_q-number} and
\[
w_{1}^{(2)} = \langle 2\rangle_q \quad \text{for \eqref{eq: closed 2 sym}}, \quad 
w_{1}^{(3)} = \langle 3\rangle_q \quad \text{for \eqref{eq: closed 3 sym}},\quad
w_{1}^{(4)} = \langle 4\rangle_q, \ \  w_{2}^{(4)} = - \langle 2\rangle_q  \quad \text{for \eqref{eq: closed 4 sym}}. \qedhere
\]
\end{proof}

\subsection{Closed formulas at $e=2$}
\label{subsec: e2 closed formulas}

Theorem~\ref{thm:formula_q-number} gives a closed formula for \(e=2\)
when the difference between the two row lengths is odd.
In this subsection, we obtain closed formulas in a different form
that explicitly describe the coefficient of each power of \(q\),
for both odd and even differences.

In particular, we identify $G_{(n,n)}^{(2)}(q)$ and $G_{(n,n-1)}^{(2)}(q)$
with Narayana polynomials after a change of variable and a degree shift.

\smallskip

Let us define 
\[
  \calF_d(x,q) = \sum_{ k \geq d } G_{(k,k-d)}^{(2)}(q)  x^k
\qtq 
  \calF(x,q) := \calF_0(x,q) = \sum_{ k \geq 0 } G_{(k,k)}^{(2)}(q) x^k.
\]

The Narayana polynomial $\frakN_{A_n}(q)$
\cite{Stanley2015}, defined by
\[
\frakN_{A_n}(q)
:=
\sum_{k=1}^{n}
  \frac1n\binom nk\binom n{k-1}q^k
\quad (n\in\Z_{\ge1}),
\]
is a $q$-deformation of the Catalan number
$\frac{1}{n+1}\binom{2n}{n}$, encoding refined statistics on Catalan objects.
We also set $\frakN_{A_0}(q)=1$.

\begin{proposition}\label{pro:closed_formula_(a,a)}
  For $n\ge1$, we have
  \begin{align*}
    G_{(n,n)}^{(2)}(q)
    = \sum_{k=1}^{n} \dfrac{1}{k}\binom{n-1}{k-1}\binom{n}{k-1}q^{-n-2+2k}
    = \sum_{k=0}^{n-1} \dfrac{1}{n}\binom{n}{k}\binom{n}{k+1}q^{-n+2k}.
  \end{align*}
  For $n=0$, we have $G_{(0,0)}^{(2)}(q)=1$.
\end{proposition}

\begin{proof}
By~\eqref{eq: branching in two row}, we have
$G_{(k,k-1)}^{(2)}(q)=qG_{(k,k)}^{(2)}(q)$ for $k\ge1$. Hence
\begin{equation}\label{eq:F1_to_F}
\calF_1(x,q)=q(\calF(x,q)-1).
\end{equation}
Since $\calF_1(x,q)=x\calB_2(x,q)$ and $w_1^{(2)}(q)=\Ang{2}_q=q+q^{-1}$,
Proposition~\ref{prop: basic functional equation} gives
\begin{equation}\label{eq: F1 functional}
\calF_1(x,q)=x(\calF_1(x,q)+q^{-1})(\calF_1(x,q)+q).
\end{equation}
Substituting~\eqref{eq:F1_to_F}, we obtain the functional equation
\begin{equation}\label{eq:F(x,q)}
 \calF(x,q) = 1 + xq(\calF(x,q) -1 + q^{-2})\calF(x,q).
\end{equation}

On the other hand, consider the generating function for the Narayana
polynomials
\[
\calN(x,q) := \sum_{ n \geq 0 } \frakN_{A_n}(q) x^n.
\]
Counting Dyck paths by peaks and decomposing them at the first return
to the diagonal shows that \( \calN(x,q) \) satisfies the functional equation
\[
 \calN(x,q) = 1 + x(\calN(x,q) - 1 + q)\calN(x,q).
\]
Each of these two equations has a unique solution with constant
term~$1$, so comparing them gives
\( \calF(x,q) = \calN(qx, q^{-2}) \). Therefore,
\[
G_{(n,n)}^{(2)}(q) = [x^n]\calF(x,q) = [x^n]\calN(qx,q^{-2}) = q^n \frakN_{A_n}(q^{-2}).
\]
  We obtain the desired expression
\begin{equation} \label{eq: q2 rescaling}
    q^n \frakN_{A_n}(q^{-2})
    = \sum_{ k = 0 }^{ n-1 } \frac{1}{n}\binom{n}{k}\binom{n}{k+1} q^{-n+2k}. \qedhere
\end{equation}
\end{proof}

\begin{remark} \label{rmk: h An} \hfill 
\bna 
\item From Proposition~\ref{pro:closed_formula_(a,a)}, we see that the Narayana polynomial can be identified 
(up to a change of variable and a degree shift) with the graded dimension of the Specht module associated with the partition $(n,n-1)$ or $(n,n)$.
To the best of our knowledge, this identification is new.  For explicit formulas for two-row graded dimensions at \(e=2\)
in a different form, see~\cite[Proposition~2.3]{Sutton}.  
\item For $n\ge1$, the polynomial $q^{-1}\frakN_{A_n}(q)$
is the $h$-polynomial of the $(n-1)$-dimensional
associahedron associated with a convex $(n+2)$-gon.
Here the index $n$ in $\frakN_{A_n}(q)$ is the Catalan index.
The corresponding associahedron has Coxeter type $A_{n-1}$.
The simplicial complex dual to this associahedron
is isomorphic to the cluster complex of type $A_{n-1}$.
See~\cite{FR05}. In Section~\ref{sec: hedron}, we construct a family of
polyhedral complexes built from faces of associahedra.
Their $h$-polynomials, as defined in that section,
recover $G_{(m,n)}^{(2)}(q)$ after a change of variable
and a degree shift.
\item The Narayana polynomial $\frakN_{A_n}(q)$ counts paths
in $\calD_{n,n}$ by their number of peaks \cite[Exercise~6.36(a)]{Stanley1999}.
However, the analogous polynomial
$\frakN_{m,n}(q):=\sum_{\ttD\in\calD_{m,n}}q^{\peak(\ttD)}$,
where a peak is an occurrence of $\sfE\sfN$, does not in general recover
$G_{(m,n)}^{(2)}(q)$ by a change of variable and a degree shift.
For example, $\frakN_{4,1}(q)=4q$, whereas
$G_{(4,1)}^{(2)}(q)=2q+2q^{-1}$.

We shall nevertheless recover the peak generating function
from the graded dimension of the Temperley--Lieb algebra in
Theorem~\ref{thm: TL Narayana formula}.

\ee
\end{remark}

For the remaining two-row shapes at \(e=2\), we use the Lagrange inversion formula.

\begin{theorem}[The Lagrange inversion formula, {\cite[Theorem~5.4.2]{Stanley1999}}]\label{thm:LIF}
Let $A$ be a commutative $\mathbb Q$-algebra, and let
$\phi(u)\in A[[u]]$ have an invertible constant term.
There is a unique $f(x)\in xA[[x]]$ satisfying
\[
f(x)=x\phi(f(x)).
\]
For integers $n\ge k\ge1$, we have
\[
n[x^n]f(x)^k=k[u^{n-k}]\phi(u)^n.
\]
\end{theorem}

\begin{theorem}\label{thm:close_n=1}
  Let \(d\ge1\). For $m\ge2d-1$, the first formula below holds.
For $m\ge2d$, the second formula holds:
\begin{subequations} \label{eq: closed2}  
\begin{align}
&G_{(m,m-(2d-1))}^{(2)}(q)  =  \sum_{ k = 0 }^{ m-(2d-1) } \hspace{-.5ex} \frac{d}{m-d+1}\binom{m-d+1}{d+k}\binom{m-d+1}{k}q^{-m+(2d-1)+2k}, \label{eq:closed_odd_1}\\
& G_{(m,m-2d)}^{(2)}(q)   = \sum_{ k = 0 }^{ m-2d } \binom{m-d}{k} \left( \frac{d+1}{m-d} \binom{m-d}{k+d+1} + \frac{d}{m-d} \binom{m-d}{k+d} \right)q^{-m+2d+2k}.
\label{eq:closed_even_1}
\end{align}
\end{subequations}
\end{theorem}
\begin{proof}
The first formula is considered for $m\ge2d-1$. In this range the
coefficient extraction below has nonnegative indices, including the
boundary case $m=2d-1$.
By~\eqref{eq: Narayana recursion}, we have
\[
  \calF_{2d-1}(x,q) = \sum_{ k \geq 2d-1 } G_{(k,k-(2d-1))}^{(2)}(q) x^k = x^{d-1} \calF_1(x,q)^d.
\]
Therefore,
\[
  G_{(m,m-(2d-1))}^{(2)}(q) = [x^m] \calF_{2d-1}(x,q) = [x^{m-d+1}] \calF_1(x,q)^d.
\]
Applying Theorem~\ref{thm:LIF} to~\eqref{eq: F1 functional} with \( f(x) = \calF_1(x,q) \), \( n = m-d+1 \), \( k = d \), and \( \phi(u) = (u+q^{-1})(u+q) \), we get
\[
[x^{m-d+1}] \calF_1(x,q)^d    = \frac{d}{m-d+1}[u^{m-2d+1}] \left\{ (u + q^{-1})(u + q) \right\}^{m-d+1}.
\]
Interpreting this as extracting the coefficient of
\( u^{m-2d+1-k} \) from \( (u+q^{-1})^{m-d+1} \) and that of \( u^k \) from \( (u+q)^{m-d+1} \), we can write the above expression as
\begin{align*}
\frac{d}{m-d+1} \sum_{ k = 0 }^{ m-2d+1 } &\binom{m-d+1}{m-2d+1-k}q^{-(d+k)} \binom{m-d+1}{k} q^{m-d+1-k} \allowdisplaybreaks\\
 & = \sum_{ k = 0 }^{ m-2d+1 } \frac{d}{m-d+1} \binom{m-d+1}{d+k}\binom{m-d+1}{k}q^{m-2d+1-2k}.
\end{align*}
\eqref{eq:closed_odd_1} follows directly by changing the
index of summation from \( k \) to \( m-(2d-1)-k \).

Finally, for $m\ge2d$, \eqref{eq:closed_even_1} follows from~\eqref{eq:closed_odd_1} and the recursive formula in~\eqref{eq: branching in two row}
\[
    G_{(m,m-2d)}^{(2)}(q)  = G_{(m-1,m-2d)}^{(2)}(q)  + q^{-1} G_{(m,m-2d-1)}^{(2)}(q). \qedhere
\] 
\end{proof}

\subsection{Closed formulas for all two-row shapes}
We now extend the formulas for distinguished two-row shapes
to all two-row shapes. We first obtain their generating
functions. Together with
Theorem~\ref{thm:formula_q-number}, these yield closed formulas
for every \(e\ge2\).

\smallskip

For \(j\geq0\), define
\begin{equation}\label{eq: P polynomial recurrence}
P_j(t):=\sum_{a=0}^{\lfloor j/2\rfloor}
(-1)^a\binom{j-a}{a}t^a.
\end{equation}
Thus \(P_0(t)=P_1(t)=1\), and
\begin{equation}\label{eq: P recurrence}
P_j(t)=P_{j-1}(t)-tP_{j-2}(t)\qquad(j\geq2).
\end{equation}

Write \(B(t):=\calB_e(t,q)\), and, for \(k\geq0\) and
\(0\leq r\leq  e'-1 \), set
\[
U_{k,r}(t):=\sum_{n\geq0}G_{(n+ek+r,n)}^{(e)}(q)t^n.
\]
We also use the same notation at the boundary $r=e'$.
The distinguished-class factorization in
Corollary~\ref{cor: basic family power} says that
\(U_{k,e'}(t)=B(t)^{k+1}\).

\begin{theorem}\label{thm: all two-row generating functions}
Let \(e\geq2\), \(k\geq0\), and \(0\leq r\leq  e'-1 \). Then
\begin{equation}\label{eq: all two-row generating function}
U_{k,r}(t)
=
\frac{
P_{ e'-1-r }(t)B(t)^k
+q^{-1}t^{e'-r}P_r(t)B(t)^{k+1}}
{P_{e'}(t)}.
\end{equation}
The quotient is well defined in
\(\mathbb Z[q,q^{-1}][[t]]\), since \(P_{e'}(0)=1\).
\end{theorem}

\begin{proof}
Suppose first that \(e\geq3\). Applying the two-row branching
relation~\eqref{eq: branching in two row} coefficientwise gives
\begin{subequations}
\begin{align}
U_{k,0}(t)&=B(t)^k+tU_{k,1}(t),\label{eq: U first recurrence}\\
U_{k,r}(t)&=U_{k,r-1}(t)+tU_{k,r+1}(t)
\quad(1\leq r\leq e-3),\label{eq: U middle recurrence}\\
U_{k, e'-1 }(t)&=U_{k,e-3}(t)+q^{-1}tB(t)^{k+1}.
\label{eq: U last recurrence}
\end{align}
\end{subequations}
For the first identity and \(k\geq1\), the first branching term lies
in the distinguished class on the upper neighboring diagonal
\(x-y=ke-1\) and has generating function
\(B(t)^k\). When \(k=0\), that term is zero for \(n\geq1\), whereas
\(G_{(0,0)}^{(e)}(q)=1\). Its total contribution is therefore
\(1=B(t)^0\). Thus no nonexistent distinguished class at height $-1$ is used.
The other terms follow by separating the \(n=0\) coefficient and
shifting \(n\) by one. The last identity uses
\(U_{k,e'}(t)=B(t)^{k+1}\) and the factor \(q^{-1}\) in the branching
rule.

Let \(V_{k,r}(t)\) denote the right-hand side of
\eqref{eq: all two-row generating function}. The recurrence
\eqref{eq: P recurrence} gives
\[
V_{k,0}(t)-tV_{k,1}(t)=B(t)^k
\]
and, for \(1\leq r\leq e-3\),
\[
V_{k,r}(t)=V_{k,r-1}(t)+tV_{k,r+1}(t).
\]
At the other boundary it gives
\[
V_{k, e'-1 }(t)-V_{k,e-3}(t)=q^{-1}tB(t)^{k+1}.
\]
Hence the proposed series satisfy
\eqref{eq: U first recurrence}--\eqref{eq: U last recurrence}.
The coefficient matrix of this finite system specializes at \(t=0\)
to an invertible triangular matrix. Equivalently, comparison of the
coefficient of \(t^n\), starting with \(n=0\), determines all the
series uniquely. This proves the formula for \(e\geq3\).

For \(e=2\), there is only \(r=0\). The branching relation, with the
same separate treatment of the constant term when \(k=0\), gives
\[
U_{k,0}(t)=B(t)^k+q^{-1}tB(t)^{k+1}.
\]
This is \eqref{eq: all two-row generating function}, since
\(P_0(t)=P_1(t)=1\).
\end{proof}

Factoring out $B(t)^k$ in
\eqref{eq: all two-row generating function} gives
\begin{equation}\label{eq: U factorization}
U_{k,r}(t)=B(t)^kU_{0,r}(t)
\qquad(k\ge0,\ 0\le r\le e'-1).
\end{equation}

For the first small values of \(e\), these generating functions take the following explicit form.
In each group below, we write \(B\) for \(B(t)=\calB_e(t,q)\) at the
displayed value of \(e\).

\begin{corollary}\label{cor: small-e two-row generating functions}
For \(k\geq0\), the following identities hold:
\begin{align*}
e=3:\ 
U_{k,0}&=\frac{B^k+q^{-1}t^2B^{k+1}}{1-t},
\ \ 
U_{k,1}=\frac{B^k+q^{-1}tB^{k+1}}{1-t};
\allowdisplaybreaks\\[2pt]
e=4:\ 
U_{k,0}&=\frac{(1-t)B^k+q^{-1}t^3B^{k+1}}{1-2t},
\ \ 
U_{k,1}=\frac{B^k+q^{-1}t^2B^{k+1}}{1-2t},
\ \  
U_{k,2}=\frac{B^k+q^{-1}t(1-t)B^{k+1}}{1-2t}.%
\end{align*}
\end{corollary}

\begin{proof}
Substitute \(P_1=1\), \(P_2=1-t\),
and \(P_3=1-2t\) into
Theorem~\ref{thm: all two-row generating functions}.
\end{proof}

Combining Theorems~\ref{thm:formula_q-number}
and~\ref{thm: all two-row generating functions},
we can express each coefficient of \(U_{k,r}(t)\) as a finite sum. We spell out
 these coefficient formulas  only for \(e=3,4\).

For completeness, when \(e=3\), expanding \((1-t)^{-1}\) in
Corollary~\ref{cor: small-e two-row generating functions} recovers,
for \(n,k\geq0\),
\[
\begin{aligned}
G_{(n+3(k+1),n)}^{(3)}(q)
&=\sum_{s=0}^nG_{(s+3k+2,s)}^{(3)}(q)
 +q^{-1}\sum_{s=0}^nG_{(s+3(k+1),s-2)}^{(3)}(q), \allowdisplaybreaks\\
G_{(n+3(k+1)+1,n)}^{(3)}(q)
&=\sum_{s=0}^nG_{(s+3k+2,s)}^{(3)}(q)
 +q^{-1}\sum_{s=0}^{n+1}G_{(s+3(k+1),s-2)}^{(3)}(q),
\end{aligned}
\]
where invalid partitions contribute zero. 

Every nonzero term on the right-hand sides has row-length difference \(m-n\equiv_3-1\).
Thus substituting~\eqref{eq: closed 3 sym} gives closed formulas
for both expressions.

Taking \(k=0\) in the generating functions gives, for
\(n\ge0\) and \(\varepsilon\in\{0,1\}\),
\[
\begin{aligned}
G_{(n+\varepsilon,n)}^{(3)}(q)
=1+q^{-1}\sum_{s=0}^{n-2+\varepsilon}
G_{(s+2,s)}^{(3)}(q) =1+q^{-1}
\sum_{s=0}^{n-2+\varepsilon}
\sum_{j=0}^{\lfloor s/3\rfloor}
\frac{1}{j+1}\binom{2j}{j}
\binom{s-j}{s-3j}
\Ang{3}_q^{\,s-3j}.
\end{aligned}
\]
Here \(\Ang{3}_q=q+1+q^{-1}\), and a sum with a negative
upper bound is interpreted as empty. The second equality
follows from~\eqref{eq: closed 3 sym} with \(d=0\).

For $e=4$, set
\[
\eta_0:=1,
\qquad
\eta_j:=2^{j-1}\quad(j\geq1).
\]
Thus
\[
\frac{1-t}{1-2t}=\sum_{j\geq0}\eta_jt^j,
\qquad
\frac1{1-2t}=\sum_{j\geq0}2^jt^j.
\]
Expanding the $e=4$ identities in
Corollary~\ref{cor: small-e two-row generating functions} and comparing
coefficients gives, for $n,k\geq0$,
\[
\begin{aligned}
G_{(n+4(k+1),n)}^{(4)}(q)
&=\sum_{s=0}^{n}\eta_{n-s}G_{(s+4k+3,s)}^{(4)}(q)+q^{-1}\sum_{s=0}^{n-3}2^{n-3-s}
G_{(s+4k+7,s)}^{(4)}(q),\allowdisplaybreaks\\
G_{(n+4(k+1)+1,n)}^{(4)}(q)
&=\sum_{s=0}^{n}2^{n-s}G_{(s+4k+3,s)}^{(4)}(q)+q^{-1}\sum_{s=0}^{n-2}2^{n-2-s}
G_{(s+4k+7,s)}^{(4)}(q),\allowdisplaybreaks\\
G_{(n+4(k+1)+2,n)}^{(4)}(q)
&=\sum_{s=0}^{n}2^{n-s}G_{(s+4k+3,s)}^{(4)}(q)+q^{-1}\sum_{s=0}^{n-1}\eta_{n-1-s}
G_{(s+4k+7,s)}^{(4)}(q).
\end{aligned}
\]
As in the case \(e=3\), substituting~\eqref{eq: closed 4 sym}
gives closed formulas for all three expressions.   These three formulas cover
the differences $4(k+1)$, $4(k+1)+1$, and $4(k+1)+2$.
The boundary differences $0,1,2$ instead follow directly from
Theorem~\ref{thm: all two-row generating functions} by taking $k=0$
and using $B(t)^0=1$.

Similar finite-sum formulas can be obtained for $e=5,6$ by expanding
$P_{e'}(t)^{-1}$, but we omit them here.

\subsection{Closed formulas for hooks}

Put $M=m+n$, and let $x_1,\ldots,x_M$ be as in
Lemma~\ref{lem: hook product}. By that lemma,
\begin{equation}\label{eq: hook elementary product}
H_{m,n}^{(e)}(q)
=[z^n]\prod_{s=1}^{M}(1+zx_s)
=\sfe_n(x_1,\ldots,x_M),
\end{equation}
where
\[
\sfe_n(x_1,\ldots,x_M)
:=\sum_{1\le i_1<\cdots<i_n\le M}
x_{i_1}\cdots x_{i_n}
\]
is the elementary symmetric function, with $\sfe_0=1$.
Thus $H_{m,n}^{(e)}(q)$ is its specialization at
$x_s\in\{1,q,q^{-1}\}$.

The product also gives the following complement relation, including the
boundary cases:
\begin{equation}\label{eq: hook complement}
H_{m,n}^{(e)}(q)
=q^{-\delta(m+n\equiv_e-1)}H_{n,m}^{(e)}(q^{-1}).
\end{equation}
Indeed, $\sfe_n(x_1,\ldots,x_M)
=(\prod_sx_s)\sfe_m(x_1^{-1},\ldots,x_M^{-1})$, while
$\prod_sx_s=q^{-\delta(M\equiv_e-1)}$ and replacing $q$ by $q^{-1}$
replaces every $x_s$ by $x_s^{-1}$.

\begin{theorem}\label{thm:formula hook shape for general n}
  Let $e\ge2$ and $m,n\ge0$. Then
\[
H_{m,n}^{(e)}(q) = \sum_{i+j+k = n} \binom{m+n-\floor{\frac{m+n+1}{e}}-
\floor{\frac{m+n}{e}}}{i}\binom{\floor{\frac{m+n+1}{e}}}{j}
\binom{\floor{\frac{m+n}{e}}}{k}q^{-j+k}.
\]
\end{theorem}

\begin{proof}
Among $x_1,\ldots,x_M$, the numbers of entries equal to $q^{-1}$ and
$q$ are respectively
\[
B=\left\lfloor\frac{M+1}{e}\right\rfloor,
\qquad
C=\left\lfloor\frac{M}{e}\right\rfloor,
\]
and the remaining
$A=M-B-C$ entries are equal to $1$.  Expanding the product in
\eqref{eq: hook elementary product} and choosing $i$, $j$, and $k$
entries of weights $1$, $q^{-1}$, and $q$, respectively, gives
\[
[z^n](1+z)^A(1+zq^{-1})^B(1+zq)^C
=
\sum_{\substack{i,j,k\ge0\\i+j+k=n}}\binom Ai\binom Bj\binom Ck q^{-j+k}. \qedhere 
\]
\end{proof}

\begin{corollary}\label{cor: hook convolution}
Let $e\ge2$ and $n\ge0$ with $e\mid n$. Then
\[
H_{n,n}^{(e)}(q)
=\sum_{k=0}^{n}H_{n-k,k}^{(e)}(q)H_{k,n-k}^{(e)}(q).
\]
\end{corollary}

\begin{proof}
Since $e\mid n$, we have $x_{s+n}=x_s$ for
$1\le s\le n$. Thus, by
\eqref{eq: hook elementary product},
\begin{align*}
H_{n,n}^{(e)}(q)
&=[z^n]\prod_{s=1}^{2n}(1+zx_s)
=[z^n]\left(\prod_{s=1}^{n}(1+zx_s)\right)^2\\
&=\sum_{k=0}^{n}
  \sfe_k(x_1,\ldots,x_n)
  \sfe_{n-k}(x_1,\ldots,x_n)
=\sum_{k=0}^{n}
  H_{n-k,k}^{(e)}(q)H_{k,n-k}^{(e)}(q). \qedhere
\end{align*}
\end{proof}

This can be viewed as an $e$-dependent $q$-analogue of the classical binomial identity
\[
\binom{2n}{n} = \sum_{k=0}^n \binom{n}{k}\binom{n}{n-k}.
\]

\begin{corollary} \label{cor:2}
For $e=2$ and $m,n\ge0$, the closed formula simplifies as follows:
\begin{align} \label{eq: closed hook at e=2}
H_{m,n}^{(2)}(q)  = \sum_{k=0}^{n} \binom{\floor{\frac{m+n+1}{2}}}{n-k}
    \binom{\floor{\frac{m+n}{2}}}{k}q^{-n + 2k}.    
\end{align}
\end{corollary}
\begin{proof}
By Theorem~\ref{thm:formula hook shape for general n} with $e=2$, we have
\[
H_{m,n}^{(2)}(q) = \sum_{j+k = n} \binom{\floor{\frac{m+n+1}{2}}}{j} \binom{\floor{\frac{m+n}{2}}}{k}q^{-j+k}
= \sum_{k = 0}^n \binom{\floor{\frac{m+n+1}{2}}}{n-k}  \binom{\floor{\frac{m+n}{2}}}{k}q^{-n+2k},
\]
since
\[
m+n - \left\lfloor \frac{m+n+1}{2} \right\rfloor - \left\lfloor \frac{m+n}{2} \right\rfloor = 0. \qedhere
\]
\end{proof}

\begin{remark} \label{rmk: h Bn} Let
\begin{equation}\label{eq: calN B}
\frakN_{B_n}(x)\seteq\sum_{k=0}^{n}\binom{n}{k}^2x^k.
\end{equation}
The case $m=n$ of \eqref{eq: closed hook at e=2} gives
$H_{n,n}^{(2)}(q)=q^{-n}\frakN_{B_n}(q^2)$.
The polynomial $\frakN_{B_n}(x)$ is the $h$-polynomial of the
$n$-dimensional cyclohedron associated with a regular
$(2n+2)$-gon.
The cyclohedron and $\frakN_{B_n}(x)$ are the type-$B$ counterparts of the associahedron and
its $h$-polynomial $x^{-1}\frakN_{A_n}(x)$ for $n\ge1$.
See Remark~\ref{rmk: h An} and~\cite{FR05}.
In Section~\ref{sec: hedron}, we construct polyhedral complexes
built from faces of cyclohedra whose $h$-polynomials recover
$H_{m,n}^{(2)}(q)$ after a change of variable and a degree shift.
\end{remark}

\section{Real-rootedness and log-concavity at $e=2$} \label{sec: log-concavity}

At \(e=2\), each graded dimension is supported on a single
parity of degrees.
After removing a monomial factor and setting \(x=q^2\),
we prove that  the polynomials obtained  for thin partitions
are real-rooted and have log-concave coefficient sequences.
The proof uses the closed formulas from
Section~\ref{Closed formulas}, rescaled Jacobi polynomials,
and their interlacing properties.

\subsection{Rescaled Jacobi polynomials and interlacing}

A polynomial $f(x)\in\R[x]$ is \emph{real-rooted} if all its zeros lie in $\R$.
It is called \emph{negatively real-rooted} if all its zeros are real and negative.

The following well-known lemma states that real-rootedness with nonnegative
coefficients implies log-concavity.

\begin{lemma} \cite{stanley1989logconcave} \label{lem: real-rooted to log-concave} 
Let 
$f(x)=a_0+a_1x+\cdots+a_nx^n \in \mathbb{R}_{\ge 0}[x]$
be a nonzero polynomial of degree $n$ with nonnegative coefficients. If $f(x)$ is real-rooted, then the coefficient sequence $(a_0,a_1,\dots,a_n)$ is log-concave, i.e.
\[
a_k^2 \ge a_{k-1}a_{k+1}\qquad (1\le k\le n-1).
\]
\end{lemma}
If moreover $a_0>0$, then all zeros of $f(x)$ are negative, so
$a_k>0$ for $0\le k\le n$.

By \eqref{eq: closed2} and \eqref{eq: closed hook at e=2}, define
the following polynomials:
\begin{align*}
  X_{a+2d,a}(x)
  &:= \sum_{ k = 0 }^{ a } \binom{a+d}{k} \left( \frac{d+1}{a+d} \binom{a+d}{k+d+1} + \frac{d}{a+d} \binom{a+d}{k+d} \right)x^k, \text{ if $d>0$} \allowdisplaybreaks\\
  X_{a+2d+1,a}(x)
  &:= \sum_{ k = 0 }^{ a } \frac{d+1}{a+d+1}\binom{a+d+1}{d+k+1}\binom{a+d+1}{k}x^k, \allowdisplaybreaks\\
  Y_{a+2d,a}(x)
  &:= \sum_{k=0}^{a} \binom{a+d}{d+k}
    \binom{a+d}{k}x^k, \allowdisplaybreaks\\
  Y_{a+2d+1,a}(x)
  &:= \sum_{k=0}^{a} \binom{a+d+1}{d+k+1}
    \binom{a+d}{k}x^k.
\end{align*}
For the equal-index boundary we set $X_{0,0}(x):=1$ and, for $a\ge1$,
$X_{a,a}(x):=X_{a,a-1}(x)$.
For $m>n\ge0$ in the two-row case and $m\ge n\ge0$ in the hook case,
the degree shifts are
\[
G_{(m,n)}^{(2)}(q)=q^{-n}X_{m,n}(q^2),
\qquad H_{m,n}^{(2)}(q)=q^{-n}Y_{m,n}(q^2).
\]
The first identity also holds for $m=n$ by the boundary convention
and the branching relation.

\begin{remark} \label{rmk: real-rooted}
In this paper, we say that a Laurent polynomial $f(q) \in \mathbb{Z}[q^{\pm1}]$ is \emph{real-rooted}
if, after multiplying by a suitable power of $q$ and, if necessary, also applying the change of variable $x = q^2$, we obtain a polynomial in $\mathbb{Z}[x]$ whose zeros are all real.
\end{remark}

We shall prove that $X_{m,n}(x)$ and $Y_{m,n}(x)$ are negatively real-rooted and that,
for each fixed $d\ge0$, the sequences
\[
\{X_{a+2d+1,a}(x)\}_{a\ge0},\qquad
\{Y_{a+2d,a}(x)\}_{a\ge0},\qquad
\{Y_{a+2d+1,a}(x)\}_{a\ge0}
\]
are interlacing sequences.

\begin{definition}\label{def:interlace}
Let \( f \) and \( g \) be real-rooted polynomials with \( \deg(f) = n-1 \) and
\( \deg(g) = n \), where the roots of \( f \) are
\( a_1, \dots, a_{n-1} \) and the roots of \( g \) are
\( b_1, \dots, b_n \).
We say that \( f \) \emph{strictly interlaces} \( g \) if their roots satisfy
\[
b_1 < a_1 < b_2 < a_2 < \cdots < b_{n-1} < a_{n-1} < b_n.
\]
We say that \( f \) \emph{interlaces} \( g \) if
\[
b_1 \le a_1 \le b_2 \le a_2 \le \cdots \le b_{n-1} \le a_{n-1} \le b_n.
\]
A sequence $(f_n)_{n\ge0}$ is \emph{interlacing} if $f_{n-1}$ interlaces $f_n$ for every $n\ge1$.
\end{definition}

To achieve the goal, we will use the \emph{Jacobi polynomials}, a classical family of
orthogonal polynomials.

The \emph{Pochhammer symbol} is defined by
\[
  (a)_k := \prod_{ i = 1 }^{ k } (a+i-1),
\]
for \( k \geq 1 \) and \( (a)_0 := 1 \).
The \emph{hypergeometric function} is
defined by
\[
  \Hyper{r}{s}{a_1, \dots, a_r}{b_1, \dots, b_s}{z} := \sum_{ k = 0 }^{ \infty } \frac{(a_1)_k \dots (a_r)_k}{(b_1)_k \dots (b_s)_k} \frac{z^k}{k!}.
\]

\begin{definition}\label{def:Jacobi}
  The \emph{Jacobi polynomials} \( P_n^{(\alpha,\beta)}(x) \) are
  defined for \( \alpha > -1 \) and \( \beta > -1 \) by
  \[
    P_n^{(\alpha,\beta)}(x) = \frac{(\alpha +1)_n}{n!} \Hyper{2}{1}{-n, n+\alpha + \beta + 1}{\alpha + 1}{\frac{1-x}{2}}.
  \]
\end{definition}

For \(\alpha,\beta>-1\), the Jacobi polynomials form an orthogonal
sequence on \([-1,1]\) with respect to the weight
\((1-x)^\alpha(1+x)^\beta\), which is positive on \((-1,1)\).
Consequently, all their zeros are real and simple and lie in
\((-1,1)\). See \cite[Theorems~2.2.3 and~2.2.5]{Ismail2009}.

For \(n\ge1\), the Jacobi polynomials satisfy the three-term
recurrence relation \cite[(9.8.4)]{KLS2010}:
\begin{multline*}
  \frac{2(n+1)(n+\alpha+\beta+1)}{(2n+\alpha+\beta+1)(2n+\alpha+\beta+2)}P_{n+1}^{(\alpha, \beta)}(x) =\\
  \left(x - \frac{\beta^2 - \alpha^2}{(2n+\alpha+\beta)(2n+\alpha+\beta+2)}\right) P_n^{(\alpha,\beta)}(x)
  - \frac{2(n+\alpha)(n+\beta)}{(2n+\alpha+\beta)(2n+\alpha+\beta+1)} P_{n-1}^{(\alpha,\beta)}(x),
\end{multline*}
with initial polynomials
\[
P_0^{(\alpha,\beta)}(x)=1,\qquad
P_1^{(\alpha,\beta)}(x)=\frac{(\alpha-\beta)+(\alpha+\beta+2)x}{2}.
\]
Thus the case \(n=0\) is specified separately and no singular quotient
is used when \(\alpha=\beta=0\).

\begin{theorem}[{\cite[Theorem~2.2.3]{Ismail2009}}]\label{the:interlacing_ortho}
Let \(p_{-1}(x)=0\) and \(p_0(x)=1\), and suppose that
\[
p_{n+1}(x)=(x-b_n)p_n(x)-\lambda_n p_{n-1}(x)
\qquad(n\ge0),
\]
where \(b_n\in\mathbb R\) for \(n\ge0\) and \(\lambda_n>0\) for
\(n\ge1\). Then every \(p_n\) has only real and simple zeros, and
the zeros of \(p_{n-1}\) strictly interlace those of \(p_n\) for
every \(n\ge1\).
\end{theorem}

By Theorem~\ref{the:interlacing_ortho}, the Jacobi polynomial
\( P_{n-1}^{(\alpha,\beta)}(x) \) strictly interlaces \( P_{n}^{(\alpha,\beta)}(x) \).

We now consider the rescaled Jacobi polynomials defined by
\begin{equation}\label{eq: Q rescale}
Q_n^{(\alpha,\beta)}(x)
:=(1-x)^n\,P_n^{(\alpha,\beta)}\!\left(\frac{1+x}{1-x}\right).
\end{equation}

\begin{lemma}\label{lem:interlacing_Q}
Let $n\ge1$ and $\alpha,\beta>-1$.
The rescaled Jacobi polynomial $Q_{n-1}^{(\alpha,\beta)}(x)$ interlaces $Q_n^{(\alpha,\beta)}(x)$.
\end{lemma}

\begin{proof}
Since the compositional inverse of \( \frac{1+x}{1-x} \) is
\( \frac{x-1}{x+1} \), we have
\[
  Q_n^{(\alpha,\beta)}\!\left(\frac{x-1}{x+1}\right)
  = \left(1-\frac{x-1}{x+1}\right)^n P_n^{(\alpha,\beta)}(x).
\]
Hence a number \( \gamma \) is a root of \(P_n^{(\alpha,\beta)}(x)\) if and only if
\( \frac{\gamma-1}{\gamma+1} \) is a root of \(Q_n^{(\alpha,\beta)}(x)\).

Let the roots of \(P_{n-1}^{(\alpha,\beta)}(x)\) be
\(a_1,\dots,a_{n-1}\), and the roots of \(P_n^{(\alpha,\beta)}(x)\) be
\(b_1,\dots,b_n\).  
All roots of \(P_n^{(\alpha,\beta)}(x)\) lie in \( (-1,1) \), and \(P_{n-1}^{(\alpha,\beta)}(x)\) strictly interlaces
\(P_n^{(\alpha,\beta)}(x)\); that is,
\[
-1 < b_1 < a_1 < b_2 < a_2 < \cdots < a_{n-1} < b_n < 1 .
\]

The roots of \(Q_{n-1}^{(\alpha,\beta)}(x)\) are
\(\frac{a_1-1}{a_1+1},\dots,\frac{a_{n-1}-1}{a_{n-1}+1}\), and the roots of
\(Q_n^{(\alpha,\beta)}(x)\) are
\(\frac{b_1-1}{b_1+1},\dots,\frac{b_n-1}{b_n+1}\).
Since the map \(x\mapsto \frac{x-1}{x+1}\) is defined and strictly increasing on
$(-1,1]$, and all the Jacobi zeros above lie in $(-1,1)$, the interlacing order is preserved, and we obtain
\[
\frac{b_1-1}{b_1+1}
< \frac{a_1-1}{a_1+1}
< \frac{b_2-1}{b_2+1}
< \frac{a_2-1}{a_2+1}
< \cdots
< \frac{a_{n-1}-1}{a_{n-1}+1}
< \frac{b_n-1}{b_n+1}.
\]
This shows that \(Q_{n-1}^{(\alpha,\beta)}(x)\) interlaces
\(Q_n^{(\alpha,\beta)}(x)\), completing the proof.
\end{proof}

Since $x\mapsto(1+x)/(1-x)$ maps $(-\infty,0)$ onto $(-1,1)$, the
zeros of \(Q_n^{(\alpha,\beta)}(x)\) are real, negative, and simple for
$\alpha,\beta>-1$.

It is known \cite[(9.8.7)]{KLS2010} that
$$
\dfrac{d}{dx} \left(P_{n}^{(\al,\be)}(x) \right) = \dfrac{n+\al+\be+1}{2} \, P_{n-1}^{(\al+1,\be+1)}(x).
$$
Moreover, in general, if a polynomial \( f(x) \) has only simple real
zeros, then \( f'(x) \) strictly interlaces \( f(x) \). Hence,
$P_{n-1}^{(\al +1,\be +1)}(x)$ strictly interlaces $P_n^{(\al,\be)}(x)$.

\begin{lemma}\label{lem: derivative}
Let $n\ge1$ and $\alpha,\beta>-1$.
The polynomial $Q_{n-1}^{(\alpha+1,\beta+1)}(x)$ strictly interlaces
$Q_n^{(\alpha,\beta)}(x)$.
\end{lemma}

\begin{proof}
  The proof is the same as that of Lemma~\ref{lem:interlacing_Q}.
  Indeed, replacing the strict interlacing of
  \( P_{n-1}^{(\alpha, \beta)}(x) \) and \( P_n^{(\alpha,\beta)}(x) \)
  used there by the strict interlacing of
  \( P_{n-1}^{(\alpha+1,\beta+1)}(x) \) and
  \( P_n^{(\alpha, \beta)}(x) \), the same argument applies.
\end{proof}

\subsection{Jacobi polynomial expressions for odd-difference two-row and hook shapes}

We express \(X_{n+2d+1,n}(x)\) and \(Y_{m,n}(x)\)
in terms of rescaled Jacobi polynomials and deduce that the corresponding graded dimensions are real-rooted and log-concave.

\begin{lemma} \label{lem:X_odd and Y}
For integers $n,d\ge0$, we have the following identities:
\bnum
\item $X_{n+2d+1,n}(x) =  \frac{d+1}{n+d+1}\, Q_n^{(d+1,d+1)}(x)$. 
\item $Y_{n+2d,n}(x)= Q_{n}^{(d,d)}(x)$.
\item $Y_{n+2d+1,n}(x)= Q_{n}^{(d+1,d)}(x)$.
\ee
\end{lemma}

\begin{proof}
Since the proofs for the $Y$-polynomials are analogous, we give the proof
for $X_{n+2d+1,n}(x)$.

By definition,
\begin{align*}
X_{n+2d+1,n}(x)
&= \sum_{k=0}^{n} \frac{d+1}{n+d+1}
 \binom{n+d+1}{d+k+1}\binom{n+d+1}{k}\,x^k \allowdisplaybreaks\\
&= (d+1)\sum_{k=0}^{n}
\frac{(n+d+1)!(n+d)!}{(d+k+1)!(n-k)!k!(n+d-k+1)!}\,x^k \allowdisplaybreaks\\
&= \frac{(n+d)!}{n!\,d!}
\sum_{k=0}^{n}
\frac{n!}{(n-k)!}\,
\frac{(n+d+1)!}{(n+d-k+1)!}\,
\frac{(d+1)!}{(d+k+1)!}\,
\frac{x^k}{k!}.
\end{align*}
Using Pochhammer symbols, this becomes
\[
X_{n+2d+1,n}(x)
=\frac{(n+d)!}{n!\,d!}
\sum_{k=0}^{n}\frac{(-n)_k\,(-n-d-1)_k}{(d+2)_k}\frac{x^k}{k!}
=\frac{(n+d)!}{n!\,d!}\,
{}_2F_1(-n,-n-d-1;d+2;x).
\]
Applying the transformation \cite[(1.7.2)]{KLS2010}
\[
{}_2F_1(a,b;c;x)=(1-x)^{-a}\,{}_2F_1\!\left(a,c-b;c;\frac{x}{x-1}\right),
\]
we obtain
\[
X_{n+2d+1,n}(x)
=\frac{(n+d)!}{n!\,d!}\,(1-x)^n\,
{}_2F_1\!\left(-n,n+2d+3;d+2;\frac{x}{x-1}\right).
\]

On the other hand, by Definition~\ref{def:Jacobi},
\[
P_n^{(d+1,d+1)}\!\left(\frac{1+x}{1-x}\right)
=\frac{(d+2)_n}{n!}\,
{}_2F_1\!\left(-n,n+2d+3;d+2;\frac{x}{x-1}\right).
\]
Since $(d+2)_n=(n+d+1)!/(d+1)!$, this gives
\begin{align*}
Q_n^{(d+1,d+1)}(x)
&=(1-x)^n P_n^{(d+1,d+1)}\!\left(\frac{1+x}{1-x}\right) \allowdisplaybreaks\\
& =\frac{(n+d+1)!}{(d+1)!\,n!}(1-x)^n\, 
{}_2F_1\!\left(-n,n+2d+3;d+2;\frac{x}{x-1}\right).    
\end{align*}

Comparing with the expression for $X_{n+2d+1,n}(x)$ yields
\[
X_{n+2d+1,n}(x)=\frac{d+1}{n+d+1}\,Q_n^{(d+1,d+1)}(x),
\]
as claimed. The other identities follow similarly.
\end{proof}

\begin{corollary} \label{cor: X even}
Let $d>0$. For $n\ge0$, we have
\[
\dfrac{n+d}{d}X_{n+2d-1,n}(x) = Y_{n+2d,n}(x).
\]
For $n\ge1$, we have
\[
X_{n+2d,n}(x) = \frac{d+1}{n+d}Q_{n-1}^{(d+1,d+1)}(x) + \frac{d}{n+d}Q_{n}^{(d,d)}(x).
\]
For $n=0$, we have $X_{2d,0}(x)=1$.
\end{corollary}

\begin{proof}
The first assertion is obvious. For $n\ge1$, the second assertion follows
from the recurrence
$$
X_{a,b}(x) = \bc
X_{a-1,b}(x) + X_{a,b-1}(x) & \text{ if } a-b \equiv_2 0, \\
X_{a-1,b}(x) + x X_{a,b-1}(x) & \text{ if } a-b \equiv_2 1,
\ec
$$
for $a>b\ge1$, which can be understood as a polynomial version of~\eqref{eq: branching in two row}.
The last assertion follows directly from the definition.
\end{proof}

\begin{corollary}
For fixed \( d \ge 0 \), the sequences of polynomials
\[
\{ X_{n+2d+1,n}(x) \}_{n \ge 0}, \qquad
\{ Y_{n+2d,n}(x) \}_{n \ge 0}, \qtq
\{ Y_{n+2d+1,n}(x) \}_{n \ge 0}
\]
are interlacing sequences.
\end{corollary}

\begin{proof}
By Lemma~\ref{lem:interlacing_Q} and Lemma~\ref{lem:X_odd and Y}, the claim follows directly.
\end{proof}

\begin{proposition}
\label{prop: e2 log-concavity for basic thin shapes}
Let $n,d\ge0$. The Laurent polynomials $G_{(n,n)}^{(2)}(q)$ and
$G_{(n+2d+1,n)}^{(2)}(q)$ are real-rooted and log-concave. The same
holds for $H_{m,n}^{(2)}(q)$ for all $m,n\ge0$.
\end{proposition}

\begin{proof} 
By Lemma~\ref{lem:X_odd and Y}, the normalized polynomials
for $G_{(n+2d+1,n)}^{(2)}(q)$ and, when $m\ge n$,
$H_{m,n}^{(2)}(q)$ are positive multiples of rescaled
Jacobi polynomials, and hence are real-rooted.
The identities
\[
G_{(n,n)}^{(2)}(q)=q^{-1}G_{(n,n-1)}^{(2)}(q)
\qquad(n\ge1)
\]
and~\eqref{eq: hook complement} cover the equal-row case
and hooks with $m<n$, respectively.
The empty shape gives $1$.
The assertion follows from
Lemma~\ref{lem: real-rooted to log-concave}.
\end{proof}

\subsection{Even differences by interlacing}

We now prove that $G_{(n+2d,n)}^{(2)}(q)$ is also real-rooted and log-concave.  
For this, we need some preparation.

\begin{definition}
Let $f(x), g(x) \in \R[x]$ be polynomials with positive leading coefficients and with real roots
$\{a_i\}$ and $\{b_i\}$, respectively.
We say that $f$ \emph{strictly alternates to the left of $g$} if $\deg(f)=\deg(g)=d$ and
\[
a_1 < b_1 < a_2 < b_2 < \cdots < a_d < b_d .
\]
If we replace $<$ by $\le$, then we say that $f$ \emph{alternates to the left of $g$}.

We say that $f$ \emph{interleaves} $g$, written $f\interleave g$,
if either $f$ interlaces $g$ or $f$ alternates to the left of $g$.
We say that $f$ \emph{strictly interleaves} $g$, written $f\sinterleave g$,
if either $f$ strictly interlaces $g$ or $f$ strictly alternates
to the left of $g$.
Note that $\interleave$ and $\sinterleave$ are neither symmetric nor transitive.
\end{definition}

\begin{lemma}\label{lem: Wagner} \cite{Wag92}
Let $f(x), g(x), h(x) \in \R[x]$ be polynomials with only real, nonpositive roots and with positive leading coefficients. Then
\bna
\item if $f \interleave h$ and $g \interleave h$, then $f+g \interleave h$;
\item if $h \interleave f$ and $h \interleave g$, then $h \interleave f+g$;
\item\label{it: Wagner3} $g \interleave f$ if and only if $f \interleave xg$.
\ee
\end{lemma}

Lemma~\ref{lem: Wagner} implies that if $f(x)$ and $g(x)$ satisfy
its assumptions and $f\interleave g$, then for any $\lambda,\mu\ge0$
that are not both zero we have
\begin{equation}\label{eq: convexity}
f \interleave \lambda f+\mu g \interleave g,
\end{equation}
and hence $\lambda f+\mu g$ is also a polynomial with only real, nonpositive roots.

\begin{proposition}
\label{prop: e2 log-concavity for even-difference two-row}
Let $d>0$ and $n\ge0$. The Laurent polynomial $G_{(n+2d,n)}^{(2)}(q)$
is real-rooted and log-concave.
\end{proposition}

\begin{proof}
For $n=0$, $G_{(2d,0)}^{(2)}(q)=1$.
For $n\ge1$, Corollary~\ref{cor: X even} gives
\[
X_{n+2d,n}(x)
=\frac{d+1}{n+d}Q_{n-1}^{(d+1,d+1)}(x)
+\frac{d}{n+d}Q_n^{(d,d)}(x).
\]
Lemma~\ref{lem: derivative} gives strict interlacing of the two
Jacobi polynomials in this expression.  Hence \eqref{eq: convexity} gives
\begin{equation}\label{eq: interleave}
Q_{n-1}^{(d+1,d+1)}(x)\interleave X_{n+2d,n}(x)
\interleave Q_n^{(d,d)}(x).
\end{equation}
In particular, $X_{n+2d,n}(x)$ is real-rooted.
Since $G_{(n+2d,n)}^{(2)}(q)=q^{-n}X_{n+2d,n}(q^2)$,
Lemma~\ref{lem: real-rooted to log-concave} proves log-concavity
in the occupied parity.
\end{proof}

By~\eqref{eq: scograd}, Lemma~\ref{lem: transpose}, and
Propositions~\ref{prop: e2 log-concavity for basic thin shapes}
and~\ref{prop: e2 log-concavity for even-difference two-row},
we obtain the following.

\begin{corollary}\label{cor: e2 thin real-rooted}
For every thin partition $\lambda$, the Laurent polynomials
$F_\lambda^{(2)}(q)$ and $G_\lambda^{(2)}(q)$ are real-rooted and
log-concave.
\end{corollary}

\subsection{Log-concavity without real-rootedness}
\label{subsec: log-concavity without real-rootedness}
The real-rootedness results above concern thin partitions at $e=2$.
Log-concavity alone does not imply real-rootedness, as the following
computed graded dimensions show.  We use the Laurent-polynomial
convention of Remark~\ref{rmk: real-rooted}.
For $e=2$ and $d=5$, the graded dimension of $R_2^\Lambda(5)$ is
\[
\grad_q(R_2^\Lambda(5))
= q^{-4} + 11 q^{-2} + 33 + 42q^{2} + 25q^{4} + 7q^{6} + q^{8}.
\]

Individual Specht modules exhibit the same distinction.
For $e=2$ and $\la=(4,2,1)$, we have
\[
\grad_q(S_2(\la)) = 4q^{-1} + 13q + 12q^{3} + 5q^{5} + q^{7}.
\]
For the hook $\la=(1|2)=(2,1,1)$ at $e=3$, we have
\[
\grad_q(S_3(\lambda)) = q^{-1}+1+q.
\]

This phenomenon also occurs for two-row shapes.
For $e=7$ and $\la=(11,5)$, we have
\[
\begin{aligned}
G_{(11,5)}^{(7)}(q)
=q^{-5}+9q^{-4}+48q^{-3}+179q^{-2}+503q^{-1}+1068+503q+179q^2+48q^3+9q^4+q^5.
\end{aligned}
\]
All four Laurent polynomials are log-concave but not real-rooted.

\section{Unimodality and negative-heaviness} \label{sec: unimodal}

Section~\ref{sec: log-concavity} proves log-concavity, and hence unimodality, for thin partitions
when $e=2$.
Here we prove ordinary unimodality for $e\ge3$ and negative-heaviness
for every $e\ge2$.

\subsection{Proofs of unimodality and negative-heaviness}

We begin with two lemmas and then treat two-row shapes and hooks.

\begin{lemma}\label{lem: shifted symmetric sums}
Let $A(q)=\sum_ja_jq^j$ and $B(q)=\sum_jb_jq^j$ be Laurent polynomials
with nonnegative coefficients that are symmetric about $0$.
\bna
\item If $A$ and $B$ are unimodal about $0$, then $A(q)+q^{-1}B(q)$ is
unimodal with a peak at $0$ or $-1$, and $A(q)+qB(q)$ is unimodal with
a peak at $0$ or $1$.
\item If $a_j\ge a_{j+2}$ for all $j\ge0$, then $q^{-r}A(q)$ is
negative-heavy for every $r\ge0$.
\ee
\end{lemma}

\begin{proof}
The coefficient of $q^j$ in $A(q)+q^{-1}B(q)$ is $a_j+b_{j+1}$, which
increases weakly for $j\le-1$ and decreases weakly for $j\ge0$.
Replacing $q$ by $q^{-1}$ gives the second claim of~(a).
For~(b), let $k\ge1$. Then $[q^{-k}]q^{-r}A(q)=a_{|r-k|}$ and
$[q^k]q^{-r}A(q)=a_{r+k}$, and $a_{|r-k|}\ge a_{r+k}$ because the two
indices have the same parity and $|r-k|\le r+k$.
\end{proof}

\begin{lemma}\label{lem: series positivity}
Let $e\ge3$, and put $a_e(t)=P_{e'}(t)+tP_{e'-1}(t)$ with $P_j(t)$ as
in~\eqref{eq: P recurrence}. Then $P_r(t)/a_e(t)$ has nonnegative
integral coefficients for $0\le r\le e-2$.
\end{lemma}

\begin{proof}
Put $Q_j=P_j/P_{j+1}$. Then $Q_0=1$ and $Q_j=(1-tQ_{j-1})^{-1}$ for
$j\ge1$, so each $Q_j$ has nonnegative integral coefficients and
constant term $1$. The claim follows from
\[
\frac{P_{e'-1}}{a_e}=\frac{1}{1-t(Q_{e'-2}-1)}
\qtq
\frac{P_r}{a_e}=\Bigl(\prod_{j=r}^{e'-2}Q_j\Bigr)\frac{P_{e'-1}}{a_e}. \qedhere
\]
\end{proof}

\subsubsection{Two-row shapes}
Let us first focus on two-row shapes $\lambda=(m,n)$.  

\begin{theorem}\label{thm: m-n equiv -1 enough}
Let $e\geq3$. Suppose that every polynomial
$G_{(u,v)}^{(e)}(q)$ with $u-v\equiv_e-1$ is symmetric
and unimodal about $0$.  Then $G_{(m,n)}^{(e)}(q)$ is unimodal for every two-row
partition $(m,n)$.
\end{theorem}

\begin{proof}
If $m-n\equiv_e-1$, this is the hypothesis.  Otherwise, apply
Proposition~\ref{prop: sym decomposition}.  By
\eqref{eq: for unimodal step}, write
\[
G_{(m,n)}^{(e)}(q)=\scrS^{(e)}_{m,n}(q)
 +q^{-1}\scrT^{(e)}_{m,n}(q).
\]

The explicit decomposition \eqref{eq: sym decomposition} shows that
$\scrS^{(e)}_{m,n}$ and $\scrT^{(e)}_{m,n}$ are nonnegative integral
linear combinations of $G_{(u,v)}^{(e)}(q)$ with $u-v\equiv_e-1$.
The polynomial $\scrS^{(e)}_{m,n}$ may also contain a constant summand.
Hence both $\scrS^{(e)}_{m,n}$ and $\scrT^{(e)}_{m,n}$ are symmetric
and unimodal about $0$.

Lemma~\ref{lem: shifted symmetric sums}(a) shows that
$G_{(m,n)}^{(e)}(q)$ is unimodal with a peak at $0$ or at $-1$.
\end{proof}

We prove the next result by deriving a generating function for the
distinguished congruence class and then using Lemma~\ref{lem: series positivity}.

\begin{theorem}
\label{thm: two row unimodality}
For every $e\ge3$ and every two-row partition $(m,n)$, the Laurent
polynomial $G_{(m,n)}^{(e)}(q)$ is unimodal.
\end{theorem}

\begin{proof}
We use the basic family and its generating function from
\eqref{eq: basic two-row family} and
\eqref{eq: basic two-row generating function}, and write
$B(t)=\calB_e(t,q)$ as in Section~\ref{Closed formulas}.
Let $C(u)$ be the Catalan series of Section~\ref{Closed formulas},
with $C_s=[u^s]C(u)$, and write
\[
A_e(t):=A_e(t,q)=1-\sum_{i=1}^{\lfloor e/2\rfloor}w_{i}^{(e)}(q)t^i.
\]
The independently derived Catalan expression
\eqref{eq: basic Catalan solution} now reads
\begin{equation}\label{eq: generating function for distinguished two row}
B(t)=\frac{1}{A_e(t)}
C\!\left(\frac{t^e}{A_e(t)^2}\right).
\end{equation}
The inverse and the composition are well defined because $A_e(0)=1$.

Set $z=q+1+q^{-1}$.  Comparing the coefficients in
\eqref{eq: w_ie} and \eqref{eq: P polynomial recurrence} gives
\[
A_e(t)=P_{e'}(t)+(1-z)tP_{e'-1}(t)=a_e(t)-zb_e(t),
\]
where $a_e(t)$ is as in Lemma~\ref{lem: series positivity} and
$b_e(t)=tP_{e'-1}(t)$.
By Lemma~\ref{lem: series positivity} with $r=0$ and $r=e'-1$, the series
\[
U_e(t):=\frac{1}{a_e(t)}
\qquad\text{and}\qquad
V_e(t):=\frac{b_e(t)}{a_e(t)}
\]
have nonnegative integral coefficients, and $V_e(t)=t+O(t^2)$.

Expanding the Catalan series in
\eqref{eq: generating function for distinguished two row}, we obtain
\[
B(t)
=\sum_{s\ge0}C_st^{es}A_e(t)^{-(2s+1)}.
\]
Since
$A_e(t)=a_e(t)\bigl(1-zV_e(t)\bigr)$ and $U_e(t)=a_e(t)^{-1}$,
the negative binomial expansion gives
\[
\begin{aligned}
A_e(t)^{-(2s+1)}
=U_e(t)^{2s+1}\bigl(1-zV_e(t)\bigr)^{-(2s+1)} =U_e(t)^{2s+1}
\sum_{j\ge0}\binom{2s+j}{j}z^jV_e(t)^j.
\end{aligned}
\]
Consequently,
\[
B(t)
=\sum_{s,j\ge0}C_s\binom{2s+j}{j}
t^{es}z^jV_e(t)^jU_e(t)^{2s+1}.
\]
Taking the coefficient of \(t^n\), we obtain
\[
B_n^{(e)}(q)
=\sum_{j=0}^{n}\gamma_{n,j}^{(e)}(q+1+q^{-1})^j,
\]
where
\begin{align}\label{eq: gamma nje}
\gamma_{n,j}^{(e)}\seteq
\sum_{s=0}^{\lfloor n/e\rfloor}
C_s\binom{2s+j}{j}
[t^{n-es}]\bigl(V_e(t)^jU_e(t)^{2s+1}\bigr).
\end{align}
Since \(C_s\), \(U_e(t)\), and \(V_e(t)\) have nonnegative integral
coefficients, we have \(\gamma_{n,j}^{(e)}\in\Z_{\ge0}\).
Here the sum over \(j\) ends at \(n\) because \(V_e(t)=t+O(t^2)\).
Every power of $q+1+q^{-1}$ is symmetric and unimodal about $0$.
Therefore every $B_n^{(e)}(q)$ has the same property.

Finally, let $k\ge0$. Applying Corollary~\ref{cor: basic family power} with $d=k+1$ gives
\[
G_{(n+(k+1)e-1,n)}^{(e)}(q)
=\sum_{\substack{n_1,\ldots,n_{k+1}\ge0\\
n_1+\cdots+n_{k+1}=n}}
\prod_{j=1}^{k+1}B_{n_j}^{(e)}(q).
\]
Since $B_0^{(e)}=1$, this includes $n=0$.  Hence every polynomial in the congruence class
$m-n\equiv_e-1$ is symmetric and unimodal about $0$.
The result follows from
Theorem~\ref{thm: m-n equiv -1 enough}.
\end{proof}

We next record the  corresponding  negative-heaviness statement for two-line
partitions.

\begin{corollary}
\label{cor: bottom heaviness for two-line}
Let $e\ge2$.  Then $G_{\lambda}^{(e)}(q)$ is negative-heavy whenever
$\lambda$ has at most two rows or at most two columns.
\end{corollary}

\begin{proof}
We first consider $\lambda=(m,n)$ with at most two rows. If
$m-n\equiv_e-1$, then the polynomial is symmetric by
Lemma~\ref{lem: symmetric two row}, and hence it is negative-heavy. We
therefore assume $m-n\not\equiv_e-1$ and write the symmetric
decomposition of Proposition~\ref{prop: sym decomposition} as
\[
G_{(m,n)}^{(e)}(q)=S(q)+q^{-1}T(q),
\qquad
S(q):=\scrS^{(e)}_{m,n}(q),
\quad
T(q):=\scrT^{(e)}_{m,n}(q).
\]
By the explicit last-intersection decomposition in
Proposition~\ref{prop: sym decomposition}, both $S(q)$ and $T(q)$ are
nonnegative integral linear combinations of polynomials
\[
G_{(u,v)}^{(e)}(q),
\qquad u-v\equiv_e-1.
\]
Here $S(q)$ may also contain a constant summand.
By Lemma~\ref{lem: symmetric two row}, each summand is symmetric.
Unimodality follows from
Proposition~\ref{prop: e2 log-concavity for basic thin shapes} for $e=2$
and Theorem~\ref{thm: two row unimodality} for $e\ge3$.
Hence $S(q)$ and $T(q)$ satisfy the hypothesis of
Lemma~\ref{lem: shifted symmetric sums}(b), which shows that $S(q)$ and
$q^{-1}T(q)$, and hence the two-row polynomial, are negative-heavy.

We next consider $\lambda=(m,n)'$ with at most two columns.  If the defect of
$\lambda$ is zero, the polynomial is symmetric by
Lemma~\ref{lem: def 0 cond}, Lemma~\ref{lem: transpose}, and
Corollary~\ref{cor: def 0 two colum}.  Suppose that
\[
r:=\df(\La,\cont(\lambda))>0.
\]
For the distinguished congruence class we set $S(q)=G_{(m,n)}^{(e)}(q)$
and $T(q)=0$. Otherwise we use
\eqref{eq: for unimodal step}.  Lemma~\ref{lem: transpose} then gives
\[
G_{(m,n)'}^{(e)}(q)=q^{-r}S(q)+q^{-r+1}T(q).
\]
Since $r\ge1$, Lemma~\ref{lem: shifted symmetric sums}(b) shows that
both terms are negative-heavy. Thus the two-column polynomial is also
negative-heavy.
\end{proof}

We call the region $0\le x-y<e'$ in the first quadrant
the \emph{first band}.
The other bands are the regions
$ke-1<x-y<(k+1)e-1$, $k\ge1$, in the first quadrant.
The boundary $e$-diagonals are excluded, while the first band
includes $y=x$.

\subsubsection{Hook shapes}
Now let us consider hook shapes $\la=(m|n)$. 

\begin{lemma}
Let $e\ge2$ and $0\le s\le e$. The following closed formula holds:
\begin{align} \label{eq: basic closed}
H_{s,e-s}^{(e)}(q)=\binom{e-2}{s-1}q + \left( \binom{e-2}{s} + \binom{e-2}{s-2} \right)  + \binom{e-2}{s-1}\qi.   
\end{align}
\end{lemma}
\begin{proof}
For nonnegative integers \( m \) and \( n \) with \( m+n < e'\), the shifted $e$-coweight of each north step \( (m,n-1) \to (m,n)\) is equal to \(1\).
Consequently, we have \( H_{m,n}^{(e)}(q) = \binom{m+n}{m} \) for \( m+n < e' \).
By Proposition~\ref{prop:shifted branching in hook}, we have
\[
    H_{s,e-s}^{(e)}(q) = H_{s-2,e-s}^{(e)}(q) + (q+q^{-1})H_{s-1,e'-s}^{(e)}(q) + H_{s,e-2-s}^{(e)}(q),
\]
and each pair of indices on the right-hand side sums to $e-2<e'$.
Substituting the binomial expressions yields \eqref{eq: basic closed}.
\end{proof}

\begin{proposition} Let $(m,n) \in \Z_{\ge 0}^2$ satisfy $m+n >e$. 
\begin{subequations} \label{eq: ind bi}
\bna
\item For even $e=2r$, we have an inductive formula for $H_{m,n}^{(e)}(q)$ as follows:
\begin{equation} \label{eq: odd ind bi}
\begin{aligned}
H_{m,n}^{(e)}(q) & = H_{r,r}^{(e)}(q) H_{m-r,n-r}^{(e)}(q)  +\sum_{s=1}^{r} H_{r-s,r+s}^{(e)}(q) \hspace{-.5ex}  \left( H_{m-r+s,n-r-s}^{(e)}(q)\hspace{-.2ex}+\hspace{-.2ex}H_{m-r-s,n-r+s}^{(e)}(q) \right). 
\end{aligned}
\end{equation}

\item For odd $e=2r+1$, we have an inductive formula for $H_{m,n}^{(e)}(q)$ as follows:
\begin{align} \label{eq: even ind bi}
H_{m,n}^{(e)}(q) = \sum_{s=0}^{r} H_{e-s,s}^{(e)}(q) \left(H_{m-e+s,n-s}^{(e)}(q)+H_{m-s,n-e+s}^{(e)}(q) \right).    
\end{align}
\ee    
\end{subequations}
\end{proposition}

\begin{proof}
Every path in $\calL_{m,n}$ has a unique vertex after its first $e$
steps, say $(a,e-a)$. Cutting the path at this vertex gives a path in
$\calL_{a,e-a}$ and, after translation to the origin, a path in
$\calL_{m-a,n-e+a}$. Since the shifted $e$-coweight of a north step depends
only on $x+y$ modulo $e$, translation by a vector whose coordinate sum
is $e$ preserves all step coweights. Hence
\[
H_{m,n}^{(e)}(q)=
\sum_{a=0}^{e}H_{a,e-a}^{(e)}(q)
H_{m-a,n-e+a}^{(e)}(q).
\]
By~\eqref{eq: basic closed}, we have
\[
H_{a,e-a}^{(e)}(q)=H_{e-a,a}^{(e)}(q)
\qquad(0\le a\le e).
\]
For odd $e=2r+1$, pairing the terms indexed by $a=s$ and $a=e-s$
gives~\eqref{eq: even ind bi}. For even $e=2r$, the term $a=r$ is
unpaired and the remaining terms occur in the pairs $a=r-s,r+s$.
This gives~\eqref{eq: odd ind bi}.
\end{proof}

\begin{theorem}\label{thm: unimodal hook}
For every $e\ge3$, the Laurent polynomial $H_{m,n}^{(e)}(q)$
is unimodal. If $m+n\not\equiv_e-1$, it is symmetric about $0$.
\end{theorem}

\begin{proof}
Symmetry follows from Proposition~\ref{prop: symmetric hook}.
We prove unimodality by induction on $m+n$.

For $m+n<e'$, the polynomial is constant.
For $m+n=e'$, we have
\[
H_{m,n}^{(e)}(q)
=\binom{e-2}{n}+q^{-1}\binom{e-2}{n-1},
\]
and the case $m+n=e$ follows from \eqref{eq: basic closed}.
Indeed, since $e\ge3$, for $0\le s\le e$ we have
\[
\binom{e-2}{s}+\binom{e-2}{s-2}-\binom{e-2}{s-1}
=\binom{e-3}{s}+\binom{e-3}{s-3}\ge0.
\]
If $m+n>e$ and $m+n\not\equiv_e-1$,
\eqref{eq: odd ind bi} and~\eqref{eq: even ind bi}
express $H_{m,n}^{(e)}(q)$ as a sum of products of
symmetric unimodal polynomials about $0$, by induction.

Finally, if $m+n\equiv_e-1$, then
\[
H_{m,n}^{(e)}(q)
=H_{m-1,n}^{(e)}(q)+q^{-1}H_{m,n-1}^{(e)}(q).
\]
By induction, both $H_{m-1,n}^{(e)}(q)$ and $H_{m,n-1}^{(e)}(q)$
are symmetric and unimodal about $0$. Hence
Lemma~\ref{lem: shifted symmetric sums}(a) gives unimodality.
\end{proof}

\begin{proposition}\label{prop: bottom heavy hook}
For every $e\ge2$, the Laurent polynomial $G_{(m|n)}^{(e)}(q)$ is negative-heavy.
\end{proposition}

\begin{proof}
Put $t=\lfloor n/e\rfloor$.
If $m+n\not\equiv_e-1$, then
\[
G_{(m|n)}^{(e)}(q)=q^{-t}H_{m,n}^{(e)}(q).
\]
If $m+n\equiv_e-1$, the hook branching rule gives
\[
G_{(m|n)}^{(e)}(q)
=q^{-t}H_{m-1,n}^{(e)}(q)
 +q^{-t-1}H_{m,n-1}^{(e)}(q),
\]
where a term with a negative index is zero.

By Proposition~\ref{prop: symmetric hook}, each nonzero
$H_{a,b}^{(e)}(q)$ occurring in these expressions is symmetric about $0$.
Its unimodality follows from
Proposition~\ref{prop: e2 log-concavity for basic thin shapes} for $e=2$
and Theorem~\ref{thm: unimodal hook} for $e\ge3$.
Hence Lemma~\ref{lem: shifted symmetric sums}(b), applied with $r=t$
and $r=t+1$, shows that each shifted summand is negative-heavy, and so
is their sum.
\end{proof}

\begin{corollary}
\label{cor: summary of unimodality and bottom heaviness}
For every thin partition $\lambda$ and every $e\ge2$,
$G_\lambda^{(e)}(q)$ is negative-heavy and unimodal,
with unimodality understood in the parity convention
stated after Definition~\ref{def: bottom-heavy} when $e=2$.
\end{corollary}

\begin{proof}
For two-row partitions, unimodality follows from
Corollary~\ref{cor: e2 thin real-rooted} for $e=2$ and
Theorem~\ref{thm: two row unimodality} for $e\ge3$.
Lemma~\ref{lem: transpose} gives
\[
G_{(m,n)'}^{(e)}(q)
=q^{-D}\overline{G_{(m,n)}^{(e)}(q)},
\qquad D=\df(\Lambda,\cont((m,n))).
\]

Inversion of $q$ and a degree shift preserve unimodality,
so the two-column assertion follows.

Negative-heaviness for both shapes is
Corollary~\ref{cor: bottom heaviness for two-line}.

For hooks, unimodality follows from
Proposition~\ref{prop: e2 log-concavity for basic thin shapes} in
Section~\ref{sec: log-concavity} for $e=2$ and
Theorem~\ref{thm: unimodal hook} for $e\ge3$, using the degree shift
$G_{(m|n)}^{(e)}(q)=q^{-\lfloor n/e\rfloor}H_{m,n}^{(e)}(q)$
in \eqref{eq: scograd}.
Negative-heaviness is Proposition~\ref{prop: bottom heavy hook}.
\end{proof}

\section{Graded dimensions of Temperley--Lieb algebras}
\label{sec: TL graded dimensions}

We now apply the two-row path models to the graded dimension
\eqref{eq: TL graded dimension} from
Proposition~\ref{prop: TL graded quotient all e}.  By
Lemma~\ref{lem: transpose}, we may write it as
\begin{equation}\label{eq: TL two-row square sum}
\mathrm{TL}_d^{(e)}(q):=\grad_q\mathrm{TL}_e(d)
=\sum_{n=0}^{\lfloor d/2\rfloor}
\bigl(G_{(d-n,n)}^{(e)}(q^{-1})\bigr)^2,
\qquad \mathrm{TL}_0^{(e)}(q)=1.
\end{equation}
We study this graded dimension for every $e\ge2$.

\subsection{Unimodality and positive-heaviness}

For $e\ge3$, we use the last-intersection decomposition to write
$\mathrm{TL}_d^{(e)}(q)$ as a sum of two symmetric unimodal Laurent
polynomials with neighboring centers.  We first prove the lemma needed
for the products in this sum.

\begin{lemma}\label{lem: TL two-row symmetrization}
Let $e\ge3$ and let $\lambda$ be a two-row partition.
Then
\[
W_\lambda(q):=G_\lambda^{(e)}(q)+G_\lambda^{(e)}(q^{-1})
\]
is symmetric and unimodal about $0$.
\end{lemma}

\begin{proof}

Use the series $B(t)=\calB_e(t,q)$ and $U_{k,r}(t)$ of
Theorem~\ref{thm: all two-row generating functions}.
The coefficients of $B(t)$ are symmetric and unimodal about $0$
by the proof of Theorem~\ref{thm: two row unimodality}.

By \eqref{eq: U factorization}, it suffices to consider
$\lambda=(n+r,n)$ in the first band, $0\le r<e'$.
Indeed, every coefficient of $B(t)^k$ is symmetric and unimodal about $0$,
and sums and products of Laurent polynomials with nonnegative
coefficients that are symmetric and unimodal about $0$ have the same property.
The distinguished class is already symmetric and unimodal.

Put $L=e'-r$.  The first-band generating function is
\begin{equation}\label{eq: TL first-band series}
U_{0,r}(t)=D(t)+q^{-1}E(t)B(t),
\qquad
D(t)=\frac{P_{L-1}(t)}{P_{e'}(t)},
\quad
E(t)=\frac{t^LP_r(t)}{P_{e'}(t)}.
\end{equation}
Here $[t^n]D$ counts paths meeting no $e$-diagonal, and $E$
counts tails from the lower diagonal $x-y=e'$ to height $r$, with $t$
counting north steps.  The first north step is included in this
count, but its forced coweight $q^{-1}$ is written separately.
The first-band recurrences in the proof of
Theorem~\ref{thm: all two-row generating functions}, with the
upper and lower boundary contributions separated, identify
these counting series with $D$ and $E$, respectively.
Thus this is the last-intersection decomposition of
Proposition~\ref{prop: sym decomposition}, and $D,E$ have
nonnegative integral coefficients.
Figure~\ref{fig: TL first-band paths} illustrates the two
contributions for $e=4$ and $r=1$, marking the last intersection
with the first $e$-diagonal in panel~{\rm (b)}.

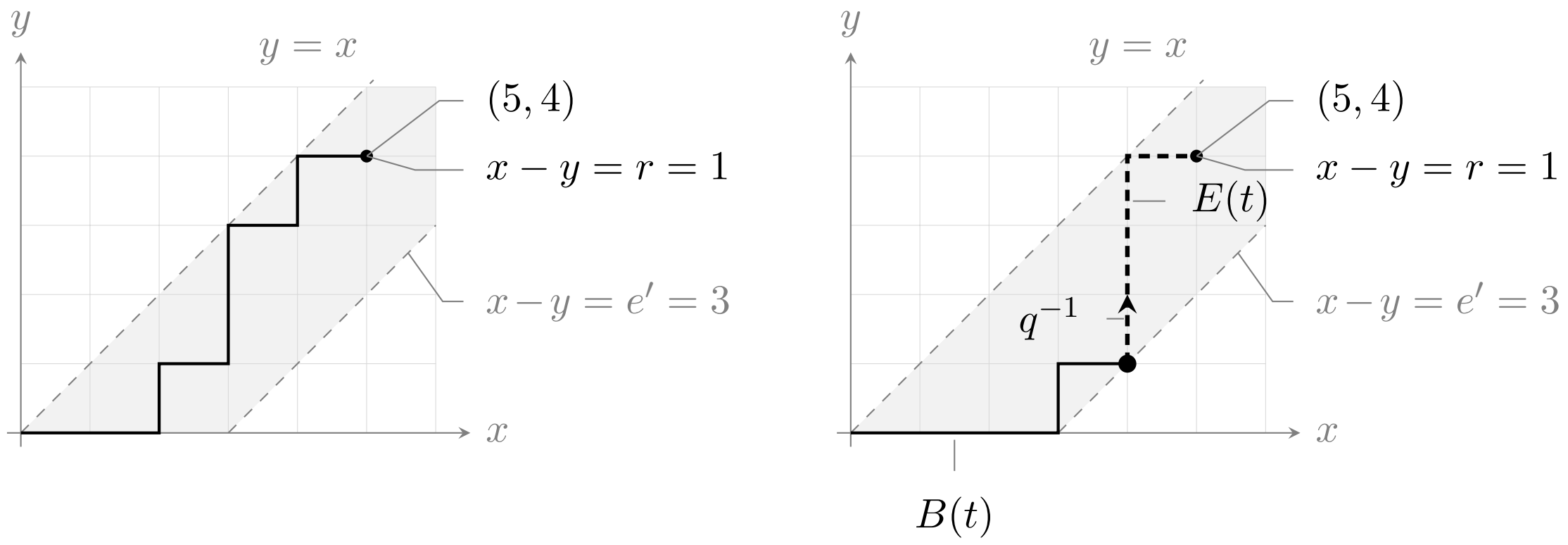
\begin{figure}[ht]
\centering
\begin{tikzpicture}[x=0.65cm,y=0.65cm,>=stealth,font=\small,text=black]
  \foreach \offset in {0,12} {
    \begin{scope}[shift={(\offset,0)}]
      \fill[gray!10]
        (0,0)--(3,0)--(6,3)--(6,5)--(5,5)--cycle;
      \draw[step=0.65cm,gray!30,very thin] (0,0) grid (6,5);
      \draw[->,gray] (-0.2,0)--(6.5,0) node[right] {$x$};
      \draw[->,gray] (0,-0.2)--(0,5.5) node[above] {$y$};
      \draw[dashed,gray] (0,0)--(5.1,5.1)
        node[above left] {$y=x$};
      \draw[dashed,gray] (3,0)--(6,3);
      \filldraw[black] (5,4) circle (1.5pt);
      \draw[thin,gray] (5,4)--(6.05,4.8)--(6.4,4.8);
      \node[anchor=west,text width=2.3cm,align=left]
        at (6.5,4.8) {$(5,4)$};
      \draw[thin,gray] (5,4)--(5.7,3.8)--(6.4,3.8);
      \node[anchor=west,text width=2.3cm,align=left]
        at (6.5,3.8) {$x-y=r=1$};
      \draw[thin,gray] (5.6,2.6)--(6.1,1.9)--(6.4,1.9);
      \node[gray,anchor=west,text width=2.3cm,align=left]
        at (6.5,1.9) {$x-y=e'=3$};
    \end{scope}
  }
  \draw[thick,black]
    (0,0)--(1,0)--(2,0)--(2,1)--(3,1)--(3,2)
    --(3,3)--(4,3)--(4,4)--(5,4);
  \node at (3,-2.35) {{\rm (a)} $D(t)$};

  \begin{scope}[shift={(12,0)}]
    \draw[thick,black]
      (0,0)--(1,0)--(2,0)--(3,0)--(3,1)--(4,1);
    \draw[thin,gray] (1.5,-0.1)--(1.5,-0.55);
    \node[anchor=north] at (1.5,-0.7) {$B(t)$};
    \draw[->,very thick,densely dashed,black]
      (4,1)--(4,2);
    \node[anchor=east] at (3.55,1.65) {$q^{-1}$};
    \draw[thin,gray] (3.7,1.65)--(3.95,1.65);
    \draw[very thick,densely dashed,black]
      (4,2)--(4,3)--(4,4)--(5,4);
    \draw[thin,gray] (4.08,3.35)--(4.55,3.35);
    \node[anchor=west] at (4.7,3.35) {$E(t)$};
    \filldraw[black] (4,1) circle (2.2pt);
    \node at (3,-2.35) {{\rm (b)} $q^{-1}E(t)B(t)$};
  \end{scope}
\end{tikzpicture}

\caption{First-band paths for $e=4$ and $r=1$.
The band is shaded, and the tail in {\rm (b)} is dashed.}
\label{fig: TL first-band paths}
\end{figure}

We shall compare the constant and linear coefficients in the
variable $z=q+1+q^{-1}$.

Recall $a_e,b_e,U_e=1/a_e$ and $V_e=b_e/a_e$ from the proof of
Theorem~\ref{thm: two row unimodality}.
The series $U_e$ and $V_e$ differ from $U_{k,r}$ and have
nonnegative coefficients for $e\ge3$.
We need two further coefficientwise inequalities.

Extend $P_j$ by $P_{-1}=0$ and set $a_j=P_{j-1}+tP_{j-2}$ for $j\ge1$.
For $1\le j\le e'$ and $0\le i\le e-2$,
Lemma~\ref{lem: series positivity} shows that
\[
\frac{a_j}{a_e}=\frac{P_{j-1}}{a_e}+t\frac{P_{j-2}}{a_e}
\qtq
\frac{P_i}{a_e}
\]
have nonnegative coefficients.

We next use the recurrence~\eqref{eq: P recurrence} to compare $D$ and $E$ with the
series occurring in the Catalan expansion.
The determinant identity
\[
P_iP_{i+j}-P_{i-1}P_{i+j+1}=t^iP_j
\qquad(i,j\ge0)
\]
follows by induction on $i$: its value at $i=0$ is $P_j$,
and each subsequent value is $t$ times the preceding one.
Since $e=L+r+1$, it gives
\begin{align*}
P_{L-1}a_e-P_{e'}a_L
&=t\bigl(P_{L-1}P_{L+r-1}-P_{L-2}P_{L+r}\bigr)
 =t^LP_r,\\
b_ea_e-tP_{e'}a_{e-1}
&=t^2\bigl(P_{e'-1}^2-P_{e'-2}P_{e'}\bigr)
 =t^e.
\end{align*}
Dividing by the denominators in
\eqref{eq: TL first-band series} gives
\begin{equation}\label{eq: TL series comparisons}
\begin{aligned}
D-EU_e=\frac{a_L}{a_e}\ge0 \qtq{}
E\bigl(V_e-t^eU_e^2\bigr) =t^{L+1}\frac{P_r}{a_e}\frac{a_{e-1}}{a_e}\ge0.
\end{aligned}
\end{equation}
Both inequalities are coefficientwise in $t$; their right-hand
sides are nonnegative by Lemma~\ref{lem: series positivity}.

Write $B(t,z)$ for the Catalan expansion before substituting
$z=q+1+q^{-1}$.  From the proof of
Theorem~\ref{thm: two row unimodality},
\[
B(t,z)=\sum_{s\ge0}C_st^{es}U_e^{2s+1}
 (1-zV_e)^{-(2s+1)}.
\]
For $A_j(t):=[z^j](E(t)B(t,z))$, the first two coefficients are
\[
\begin{aligned}
A_0=E\sum_{s\ge0}C_st^{es}U_e^{2s+1} \qtq 
A_1=EV_e\sum_{s\ge0}(2s+1)C_st^{es}U_e^{2s+1}.
\end{aligned}
\]
For $s\ge1$, the Catalan ratio
$C_s/C_{s-1}=(4s-2)/(s+1)$ gives
$C_s\le(2s-1)C_{s-1}$.
Together with \eqref{eq: TL series comparisons}, this bounds
the $s$th term of $A_0$ by the $(s-1)$st term of $A_1$:
\[
C_st^{es}EU_e^{2s+1}
\le (2s-1)C_{s-1}t^{e(s-1)}EV_eU_e^{2s-1}.
\]
The term $s=0$ of $A_0$ is $EU_e$.  Summing therefore gives
\begin{equation}\label{eq: TL central bound}
A_0\le EU_e+A_1\le D+A_1.
\end{equation}
Each coefficient involves only finitely many terms.

Fix $n$ and write $c=[t^n]D$ and
$[t^n]EB(t,z)=\sum_j\alpha_jz^j$.
The coefficients $\alpha_j$ are nonnegative, and
\eqref{eq: TL central bound} says $\alpha_0\le c+\alpha_1$.
Since $B(t)$ is symmetric, we obtain
\[
W_{(n+r,n)}(q)
=2c+(q+q^{-1})\sum_j\alpha_j(q+1+q^{-1})^j.
\]

For $j\ge1$, the Laurent polynomial
$K_j=(q+q^{-1})(q+1+q^{-1})^j$ is symmetric and unimodal
about $0$: indeed,
$K_1=q^2+q+2+q^{-1}+q^{-2}$, and $K_j=K_1z^{j-1}$.
Thus the coefficients of $W$ weakly decrease from degree $1$
onward; the term $\alpha_0(q+q^{-1})$ preserves these
inequalities.  The comparison at the center requires a
separate bound.  Since
$[q^0]K_j-[q^1]K_j\ge0$ for $j\ge1$, with value $1$ at $j=1$,
\[
[q^0]W-[q^1]W
\ge2c-\alpha_0+\alpha_1\ge c\ge0.
\]
The inequalities in negative degrees follow by symmetry.
This proves the first-band assertion and hence the lemma.
\end{proof}

We now fix $e\ge3$ and the total size $d\ge0$, and consider all
endpoint heights $0\le h\le d$ with $h\equiv_2d$.  Put
\[
\lambda_h=\left(\frac{d+h}{2},\frac{d-h}{2}\right),
\qquad G_h=G_{\lambda_h}^{(e)}.
\]
The canonical last-intersection decomposition of
Proposition~\ref{prop: sym decomposition} gives
$G_h=S_h+q^{-1}T_h$.
Here $S_h$ collects paths whose last intersection is with the
upper neighboring $e$-diagonal, together with paths meeting no
$e$-diagonal.  The paths whose last intersection is with the lower
neighboring $e$-diagonal contribute to $T_h$ after removing their forced factor
$q^{-1}$.

At a height $h\equiv_e-1$, we use the convention
$S_h=G_h$ and $T_h=0$.

We use the height convention \eqref{eq: path heights}.
For $h=ke+r$ with $0\le r\le e'-1$, we put $H=(k+1)e-1$ and
$h^*=2H-h$, the reflection of $h$ in the $e$-diagonal of height $H$.
The following example illustrates how tail reflection connects
$T_h$ with $S_{h^*}$ at a reflected endpoint in the neighboring band.

\begin{example}\label{ex: TL tail reflection}

Take $e=3$ and $d=6$ in the notation above.
Then $\lambda_0=(3,3)$ and $\lambda_4=(5,1)$.
For $h=0$, the lower neighboring diagonal is $x-y=e'=2$, and
$h^*=2e'-h=4$.  Thus reflection changes the endpoint
$(3,3)$ to $(5,1)$.
The path $P=\sfE\sfE\sfN\sfN\sfE\sfN$ below has its last intersection with
$x-y=e'$ at $(2,0)$.  Its prefix $\sfE\sfE$ stays fixed, while
the tail $\sfN\sfN\sfE\sfN$ becomes $\sfE\sfE\sfN\sfE$
by interchanging $\sfE$ and $\sfN$.
The same line is the upper neighboring $e$-diagonal for the reflected
endpoint of height $h^*=4$.

\begin{center}
\begin{tikzpicture}[x=0.65cm,y=0.65cm,>=stealth,font=\small,text=black]
  \foreach \offset in {0,10} {
    \begin{scope}[shift={(\offset,0)}]
      \draw[step=0.65cm,gray!30,very thin] (0,0) grid (5,3);
      \draw[->,gray] (-0.2,0)--(5.6,0) node[right] {$x$};
      \draw[->,gray] (0,-0.2)--(0,3.8) node[above] {$y$};
      \draw[dashed,gray] (0,0)--(3.35,3.35)
        node[above left] {$y=x$};
      \draw[dashed,gray!75,semithick] (2,0)--(5,3);
      \node[gray,anchor=west] at (5.3,2.8) {$x-y=e'=2$};
      \draw[thin,gray] (4.7,2.7)--(5.15,2.8);
      \draw[thick,black] (0,0)--(1,0)--(2,0);
      \draw[thin,gray] (1,-0.1)--(1,-0.35);
      \node at (1,-0.65) {
prefix $\sfE\sfE$
};
      \filldraw[black] (2,0) circle (2.2pt);
      \node[anchor=north west] at (2.55,-0.25) {$(2,0)$};
    \end{scope}
  }
  \draw[->,very thick,densely dashed,black] (2,0)--(2,1);
  \node[anchor=east] at (1.65,0.65) {$q^{-1}$};
  \draw[thin,gray] (1.72,0.65)--(1.95,0.65);
  \draw[very thick,densely dashed,black]
    (2,1)--(2,2)--(3,2)--(3,3);
  \filldraw[black] (3,3) circle (1.5pt);
  \draw[thin,gray] (3,3)--(3.8,3.55);
  \node[anchor=west] at (3.95,3.55) {$(3,3)$};
  \node at (2.7,-1.45) {{\rm (a)} 
$\sfE\sfE\sfN\sfN\sfE\sfN$
};
  \begin{scope}[shift={(10,0)}]
    \draw[very thick,densely dashed,black]
      (2,0)--(3,0)--(4,0)--(4,1)--(5,1);
    \filldraw[black] (5,1) circle (1.5pt);
    \draw[thin,gray] (5,1)--(5.5,1.45);
    \node[anchor=west] at (5.65,1.45) {$(5,1)$};
    \node at (2.7,-1.45) {{\rm (b)} 
$\sfE\sfE\sfE\sfE\sfN\sfE$
};
  \end{scope}
\end{tikzpicture}
\end{center}
The dashed parts are the tails after the marked intersection;
only these parts are reflected in the line $x-y=2$.
The first north step in {\rm (a)} has coweight $q^{-1}$, so the raw
coweights are $\cowt^3(P)=q^{-1}$ and $\cowt^3(P^*)=1$ for
$P^*=\sfE\sfE\sfE\sfE\sfN\sfE$.  After removing the forced factor $q^{-1}$,
the contribution to $T_0$ is $1$, matching that to $S_4$.

Summing the contributions of all paths counted by $T_0$ and $S_4$,
using \eqref{eq: codegree}, gives
\[
T_0(q)=S_4(q)=q^{-1}+2+q.
\]

\end{example}

\begin{theorem}\label{thm: TL unimodality top heaviness}
For every $e\ge3$ and $d\ge0$, the Laurent polynomial
$\mathrm{TL}_d^{(e)}(q)$ is unimodal in the ordinary sense, with a peak
at $0$ or $1$.  Moreover, it is positive-heavy:
\[
[q^k]\mathrm{TL}_d^{(e)}(q)\ge[q^{-k}]\mathrm{TL}_d^{(e)}(q)
\qquad(k\ge1).
\]
\end{theorem}

\begin{proof}

Recall from the proofs of Theorems~\ref{thm: m-n equiv -1 enough}
and~\ref{thm: two row unimodality} that $S_h,T_h$ are symmetric and unimodal about $0$
with nonnegative coefficients.  With
$W_{\lambda_h}(q)=G_h(q)+G_h(q^{-1})$, the symmetry of $S_h,T_h$
and direct expansion give
\[
\begin{aligned}
G_h(q^{-1})^2=(S_h+qT_h)^2=(S_h^2-T_h^2)+qT_hW_{\lambda_h}(q).
\end{aligned}
\]
Put
\[
\begin{aligned}
\calU_{e,d}(q)
\seteq \sum_{\substack{0\le h\le d\\h\equiv_2d}}
       (S_h(q)^2-T_h(q)^2) \qtq 
\calV_{e,d}(q)
\seteq \sum_{\substack{0\le h\le d\\h\equiv_2d}}
       T_h(q)W_{\lambda_h}(q).
\end{aligned}
\]
Summing the identity over all endpoint heights $0\le h\le d$
with $h\equiv_2d$ yields
\begin{equation}\label{eq: TL neighboring centers}
\mathrm{TL}_d^{(e)}(q)=\calU_{e,d}(q)+q\calV_{e,d}(q).
\end{equation}
Lemma~\ref{lem: TL two-row symmetrization} shows that
$\calV_{e,d}$ is symmetric and unimodal about $0$ with nonnegative
coefficients, since each summand is a product of two such polynomials.

We prove the same properties for $\calU_{e,d}$ by pairing its squares
using the tail reflection in Example~\ref{ex: TL tail reflection}.
The boundary terms left after cancellation give the required expression.

Suppose $h=ke+r$, where $0\le r\le e'-1$, and put
\[
H=(k+1)e-1,
\qquad h^*=2H-h=(k+1)e+(e-2-r).
\]
Reflect only the tail after the last intersection with the lower
neighboring diagonal $x-y=H$, keeping the prefix fixed and interchanging
east and north steps in the tail.  This is reflection in $x-y=H$ in
the original plane, sending each height $a$ to $2H-a$.
After the intersection vertex, the original tail has heights strictly
between $H-e$ and $H$, and the reflected tail strictly between $H$ and
$H+e$.  Neither open interval contains an $e$-diagonal, so the marked
vertex remains the last intersection with any $e$-diagonal.
The inverse uses the same reflection from the upper neighboring
diagonal $x-y=H$ of the reflected endpoint, with the same open-interval
argument.  Both paths satisfy the Dyck condition: reflected tail heights
are positive, and inverse tail heights are nonnegative integers since
$H-e\ge-1$.
The prefix coweights agree; the original tail has coweight $q^{-1}$,
whereas its reflection has coweight $1$.  Removing this forced factor
in $T_h$ therefore gives a coweight-preserving bijection with the paths
counted by $S_{h^*}$ when $h^*\le d$.
There are no such paths when $h^*>d$.  Thus
\begin{equation}\label{eq: TL reflected tails}
T_h=S_{h^*}\quad(h^*\le d),
\qquad T_h=0\quad(h^*>d).
\end{equation}
The number of steps remains $d$, and $h^*-h=2(e'-r)$ preserves
parity.  In particular, the reflected endpoint has integral
coordinates whenever it exists.

Every endpoint height $j\ge e$ with $j\not\equiv_e-1$ occurs exactly
once on the right of \eqref{eq: TL reflected tails}.
Indeed, if $j=be+s$ with $b\ge1$ and $0\le s\le e'-1$,
its unique partner is $h=(b-1)e+(e-2-s)$.
We have $0\le h<j\le d$ and $j-h=2(s+1)$, so this partner
belongs to the same endpoint set.
In the first band, $S_h=c_h$ counts paths meeting no $e$-diagonal.
Thus the paired squares cancel, leaving only the constant squares $c_h^2$
and the squares at heights $h\equiv_e-1$:
\begin{equation}\label{eq: TL telescoping square sum}
\calU_{e,d}(q)
=\sum_{\substack{0\le h\le\min(d,e'-1)\\h\equiv_2d}}c_h^2
 +\sum_{\substack{0\le h\le d\\h\equiv_2d,\ h\equiv_e e'}}G_h(q)^2.
\end{equation}

For $h\equiv_e-1$, Lemma~\ref{lem: symmetric two row} and
Theorem~\ref{thm: two row unimodality} give symmetry and unimodality
of $G_h$ about $0$, so $\calU_{e,d}$ also has nonnegative coefficients
and is symmetric and unimodal about $0$.

By~\eqref{eq: TL neighboring centers} and
Lemma~\ref{lem: shifted symmetric sums}(a), $\mathrm{TL}_d^{(e)}(q)$ is
unimodal with a peak at $0$ or $1$.

Moreover,
\[
[q^k]\mathrm{TL}_d^{(e)}(q)-[q^{-k}]\mathrm{TL}_d^{(e)}(q)
=[q^{k-1}]\calV_{e,d}-[q^{k+1}]\calV_{e,d}\ge0
\qquad(k\ge1),
\]
where the inequality follows from symmetry and unimodality of $\calV_{e,d}$
about $0$.
For $d=0$, $\calU_{e,0}=1$ and $\calV_{e,0}=0$.
\end{proof}

\subsection{The Narayana formula at $e=2$}

Remark~\ref{rmk: h An} shows that the peak generating polynomial does
not in general recover the individual Laurent polynomial
$G_{(m,n)}^{(2)}(q)$.
For the Temperley--Lieb square-sum, we join each pair of paths with a
common endpoint into a single Dyck path $D$.
The number $\nu(D)$ of north steps ending at even height determines
the weight of the pair.  A first-return decomposition gives generating
functions for this statistic, and Lagrange inversion identifies its
distribution with the Narayana distribution.
We use $\frakN_{A_d}(x)$ with the normalization fixed in
Subsection~\ref{subsec: e2 closed formulas}: its lowest power is $x$,
rather than $1$.

\begin{theorem}\label{thm: TL Narayana formula}
For every $d\ge1$,
\begin{equation}\label{eq: TL Narayana formula}
\mathrm{TL}_d^{(2)}(q)
=q^{-2\lceil d/2\rceil}\frakN_{A_d}(q^2).
\end{equation}
\end{theorem}

\begin{proof}
For $P,Q\in\calD_{d-n,n}$, append to $P$ the reversed step word
of $Q$ with $\sfE,\sfN$ interchanged.  The heights of $Q$ are retraced
backwards, giving $D\in\calD_{d,d}$; cutting at the midpoint
recovers the pair.
The coweights in \eqref{eq: two row model}, with $q$ inverted, give
pair exponent $\eta(P)+\eta(Q)$ in \eqref{eq: TL two-row square sum}, where
\[
\eta(P)=\sum_{\sfN\in P}(-1)^{\overset{\to}{\sfh}(\sfN)},
\qquad
\nu(D)=\#\{\sfN\in D:\overset{\to}{\sfh}(\sfN)\equiv_2 0\}.
\]
Here the starting and ending heights are as in \eqref{eq: path heights}.
Choose $\varepsilon\in\{0,1\}$ with $d\equiv_2\varepsilon$.
Telescoping the indicator of odd height along $P$ gives
\[
\sum_{\sfE\in P}(-1)^{\overset{\gets}{\sfh}(\sfE)}
-\sum_{\sfN\in P}(-1)^{\overset{\to}{\sfh}(\sfN)}
=\varepsilon.
\]
A north step $\sfN\in Q$ becomes an east step $\sfE\in D$
with $\overset{\gets}{\sfh}(\sfE)=\overset{\to}{\sfh}(\sfN)$.
The alternating east and north sums on $D$ agree and equal
$2\nu(D)-d$, so
\[
\eta(P)+\eta(Q)=2\nu(D)-d-\varepsilon.
\]

Let $C_0(t,x),C_1(t,x)$ count paths returning to an even or odd base
height, respectively, without going below it; $t$ counts semilength and
$x$ counts north steps ending at even height.
In $D=\sfE D_1\sfN D_2$, the base height of $D_1$ has the opposite parity,
and the returning $\sfN$ contributes $x$ exactly at an even base.  Thus
\[
C_0=1+txC_1C_0,
\qquad C_1=1+tC_0C_1.
\]
Putting $Y=C_0-1$ and eliminating $C_1$ gives $Y=t(1+Y)(x+Y)$.
Lagrange inversion (Theorem~\ref{thm:LIF}) over $\mathbb Q(x)$ yields
\[
[t^dx^k]C_0
=\frac1d[u^{d-1}x^k](1+u)^d(x+u)^d
=\frac1d\binom dk\binom d{k-1}
\qquad(1\le k\le d).
\]
Thus $[t^d]C_0(t,x)=\frakN_{A_d}(x)$, and substituting $x=q^2$ gives
\[
\mathrm{TL}_d^{(2)}(q)=q^{-d-\varepsilon}\frakN_{A_d}(q^2).
\]
Since $d+\varepsilon=2\lceil d/2\rceil$, this proves
\eqref{eq: TL Narayana formula}.
\end{proof}

By Remark~\ref{rmk: h An}, the Narayana polynomial also counts
Dyck paths by their number of peaks. Thus
\[
\mathrm{TL}_d^{(2)}(q)
=q^{-2\lceil d/2\rceil}
\sum_{D\in\calD_{d,d}}q^{2\peak(D)}.
\]
The statistics $\nu$ and $\peak$ have the same distribution,
although the weight of the joined path is determined by $\nu$.

\begin{corollary}\label{cor: TL coefficient properties}
For every $e\ge2$ and $d\ge0$, $\mathrm{TL}_d^{(e)}(q)$ is unimodal
and positive-heavy.
For $d\ge1$, $\mathrm{TL}_d^{(2)}(q)$ is also log-concave
and symmetric about $0$ for odd $d$ and $1$ for even $d$.
Here unimodality and log-concavity follow the parity convention
stated after Definition~\ref{def: bottom-heavy}.
After a degree shift and the substitution $x=q^2$,
$\mathrm{TL}_d^{(2)}(q)$ has only negative real zeros.
\end{corollary}

\begin{proof}
For $e=2$, the assertions follow from
\eqref{eq: TL Narayana formula}, the symmetry of the Narayana
numbers, and the real-rootedness of
$x^{-1}\frakN_{A_d}(x)$. By \eqref{eq: q2 rescaling} and this symmetry,
$x^{-1}\frakN_{A_d}(x)=X_{d,d-1}(x)$, which is real-rooted by
Proposition~\ref{prop: e2 log-concavity for basic thin shapes}.
For $e\ge3$, apply
Theorem~\ref{thm: TL unimodality top heaviness}.
Finally, $\mathrm{TL}_0^{(e)}(q)=1$.
\end{proof}

We finish by relating this two-column square-sum to codegrees of fully
commutative permutations.  We retain the Robinson--Schensted--Knuth
correspondence $w\mapsto(P(w),Q(w))$ used in the Introduction.

\begin{definition}\label{def: deg stat}
For $w\in\frakS_d$, its \emph{$e$-degree} and \emph{$e$-codegree} are
\[
\begin{aligned}
\deg_e(w)\seteq \deg_e(P(w))+\deg_e(Q(w)) \qtq 
\codeg^e(w) \seteq \codeg^e(P(w))+\codeg^e(Q(w)).
\end{aligned}
\]
\end{definition}

Tableau transposition exchanges degree and codegree
(Lemma~\ref{lem: transpose}).  Applying it to both tableaux gives,
by RSK and reindexing the partitions,
\begin{equation}\label{eq: permutation degree-codegree distribution}
\begin{aligned}
\sum_{w\in\frakS_d}q^{\codeg^e(w)}
=\sum_{\lambda\vdash d}
  \left(\sum_{\ttT\in\bbT(\lambda)}q^{\codeg^e(\ttT)}\right)^2
=\sum_{\lambda\vdash d}F_{\lambda'}^{(e)}(q)^2
 =\sum_{\lambda\vdash d}F_\lambda^{(e)}(q)^2
 =\grad_q(R_e^\Lambda(d)).
\end{aligned}
\end{equation}
By Theorem~\ref{thm: q_N}, this is also the $e$-degree generating
polynomial.  This proves equality of the two distributions, without
asserting equality of the statistics on each permutation.

An element of a Weyl group is \emph{fully commutative} if all its
reduced expressions belong to a single commutation class.
Let $\mathrm{FC}_d$ be the set of fully commutative elements
of $\frakS_d$.
These are precisely the $321$-avoiding permutations
\cite[Theorem~2.1]{BJS93}, whose RSK shapes have at most two rows.
The RSK correspondence and \eqref{eq: TL graded dimension}
then give the following.

\begin{proposition}\label{prop: FC codegree TL}
For every $e\ge2$ and $d\ge0$,
\begin{equation}\label{eq: FC two-row square sum}
\mathrm{TL}_d^{(e)}(q)
=\sum_{w\in\mathrm{FC}_d}q^{\codeg^e(w)}.
\end{equation}
For $e\ge3$ and $d\ge0$, this distribution is unimodal in the ordinary
sense, with a peak at $0$ or $1$, and is positive-heavy.
For $e=2$ and $d\ge1$,
\[
\sum_{w\in\mathrm{FC}_d}q^{\codeg^2(w)}
=q^{-2\lceil d/2\rceil}\frakN_{A_d}(q^2).
\]
\end{proposition}

\begin{proof}
By the preceding RSK and tableau-transposition discussion, the codegree
sum over $\mathrm{FC}_d$ equals the two-column degree sum in
\eqref{eq: TL graded dimension}, proving
\eqref{eq: FC two-row square sum}.
The remaining assertions follow from
Theorems~\ref{thm: TL unimodality top heaviness}
and~\ref{thm: TL Narayana formula}, and
Corollary~\ref{cor: TL coefficient properties}.
\end{proof}

Fully commutative elements also index homogeneous representations
of simply laced quiver Hecke algebras~\cite{KR10};
their type-$A$ combinatorics is studied in~\cite{FL16}.

\section{Associahedra and cyclohedra at \( e = 2 \)} \label{sec: hedron}
The $h$-vector is a central invariant in algebraic combinatorics. For simplicial polytopes (or, more generally, simplicial spheres), the $h$-vector is symmetric, satisfying the Dehn--Sommerville equations $h_i = h_{d-i}$ \cite{Som27}. Algebraically, these entries appear as the coefficients in the numerator of the Hilbert series of the associated \emph{Stanley--Reisner ring}. Furthermore, for a rational simple polytope $P$, the $h$-numbers
of the boundary complex of its dual simplicial polytope are
the even-degree rational Betti numbers of the projective toric
variety associated with the normal fan of $P$.
The Hard Lefschetz theorem then implies the unimodality of
this $h$-vector \cite{Sta80}.
The complexes constructed below are in general not simple polytopes. For
example, $h(\mathcal{A}_{4,2})=(3,5,1)$ is not symmetric, so these
results do not apply to them, and unimodality at $e=2$ follows
instead from Section~\ref{sec: log-concavity}.

Recall from Proposition~\ref{pro:closed_formula_(a,a)} (see also Remark~\ref{rmk: h An}) that the cograded dimension $G_{(a,a-1)}^{(2)}(q)$ can be identified with the Narayana polynomials, which coincide with the $h$-vector of the associahedron $\mathcal{A}_a$. Similarly, as discussed in Remark~\ref{rmk: h Bn}, the shifted cograded dimension $H_{a,a}^{(2)}(q)$ corresponds to the $h$-vector of the cyclohedron $\mathcal{B}_a$.

In this section, we construct polyhedral complexes
$\mathcal{A}_{a,b}$ and $\mathcal{B}_{a|b}$ for integers $a\ge b\ge0$.
Their $h$-polynomials recover $G_{(a,b)}^{(2)}(q)$ and
$H_{a,b}^{(2)}(q)$, respectively, after a change of variable
and a degree shift.
The graded dimensions for hooks with $a<b$ follow from the
complement relation~\eqref{eq: hook complement}.
Those for two-column shapes follow from
Lemma~\ref{lem: transpose} and the definition of $G$,
with the corresponding inversion of $q$ and degree shift.

To provide the necessary background, we first recall several core concepts regarding convex polytopes and polyhedral complexes. A \emph{polyhedral complex} $\mathcal{K}$ is a finite collection of convex polytopes such that:
\begin{enumerate}
    \item Every face of a polytope in $\mathcal{K}$ is also an element of $\mathcal{K}$.
    \item The intersection of any two polytopes in $\mathcal{K}$ is a face of each.
\end{enumerate}
A single convex polytope $P$ is naturally regarded as a complex consisting of $P$ and all of its faces. For a $d$-dimensional complex $\mathcal{K}$, the \emph{$f$-vector} is the tuple $f(\mathcal{K}) = (f_0, f_1, \dots, f_{d})$, where $f_i$ denotes the number of $i$-dimensional faces in $\mathcal{K}$. These face numbers are often more effectively encoded by the
\emph{$h$-vector} $h(\mathcal{K})=(h_0,h_1,\dots,h_d)$,
defined via the following polynomial relation:
\begin{equation}\label{eq: our h-vector}
\begin{aligned}
F_{\mathcal{K}}(t)
\seteq  \sum_{j=0}^{d} f_j t^j \qtq{}
h_{\mathcal{K}}(x)
\seteq  \sum_{i=0}^{d} h_i x^i
= x^d F_{\mathcal{K}}(x^{-1}-1).
\end{aligned}
\end{equation}
We call $F_{\mathcal{K}}(t)$ and $h_{\mathcal{K}}(x)$ the
\emph{$f$-polynomial} and \emph{$h$-polynomial}, respectively.
When $f(\mathcal{K})$ and $h(\mathcal{K})$ occur in polynomial
identities below, they denote $F_{\mathcal{K}}(q)$ and
$h_{\mathcal{K}}(q)$, respectively.

\begin{remark}
Note that we adopt a slightly different convention than usual: for a $(d-1)$-dimensional simplicial complex, the $f$-vector is commonly given by $(f_{-1}, f_0, \dots, f_{d-1})$, where $f_{-1}=1$. The associated $h$-vector is then defined by the relation
\begin{equation}\label{eq: original h-vector}
    \sum_{i=0}^d h_i q^{d-i}=\sum_{i=0}^d f_{i-1} (q-1)^{d-i} .
\end{equation}

Recall that a simple polytope $P$ is dual to a simplicial polytope $P^*$. If we consider $P$ as a full $d$-dimensional body ($P$ itself is included as a face, yielding $f_d=1$), its $f$-vector is given by $(f_0, \dots, f_d)$. Under this convention, the $h$-vector of $P$ computed via \eqref{eq: our h-vector} coincides with  the $h$-vector of the boundary complex of $P^*$ computed via \eqref{eq: original h-vector}. Because our primary focus is on subcomplexes of simple polytopes, we adopt \eqref{eq: our h-vector} as our working definition.
\end{remark}

We will use the following two consequences of
\eqref{eq: our h-vector}. If $K_1,\ldots,K_s$ are pairwise disjoint
complexes of the same dimension $D$, then
\[
F_{\bigsqcup_{r=1}^sK_r}(t)=\sum_{r=1}^sF_{K_r}(t),
\qquad
h_{\bigsqcup_{r=1}^sK_r}(x)=\sum_{r=1}^sh_{K_r}(x).
\]
Indeed, the first identity counts nonempty faces, and the second
follows by multiplying it by $x^D$ and substituting $t=x^{-1}-1$.
For any two complexes $X$ and $Y$, every nonempty face of their
product is a product of nonempty faces, with dimensions adding.
Consequently,
\[
F_{X\times Y}(t)=F_X(t)F_Y(t),
\qquad
h_{X\times Y}(x)=h_X(x)h_Y(x).
\]

In the following subsections, we focus on complexes formed by specific subcollections of faces of the associahedron and cyclohedron. For these complexes, the $h$-vector provides a refined enumeration of the underlying
objects, such as dissections, triangulations, or lattice paths.
\subsection{Type-$A$ associahedra and at most two-row cases}

The \emph{type-$A$ associahedron}, denoted $\mathcal{A}_n$, is an $(n-1)$-dimensional convex polytope whose
structure encodes type-$A$ Catalan combinatorics. Geometrically, $\mathcal{A}_n$ can be realized such that its faces correspond to the partial triangulations of a convex $(n+2)$-gon. Specifically, a $k$-dimensional face is indexed by a partial triangulation consisting of exactly $n-k-1$ noncrossing diagonals.

Under this correspondence, the face lattice is ordered by reverse inclusion: a face $F$ is contained in a face $G$ if and only if the set of diagonals defining $F$ contains the set of diagonals defining $G$. The face counts of the associahedron are well-characterized (see, e.g., \cite{Lee89}); the $f$-vector of $\calA_n$ is given by \cite[A033282]{OEIS}, sometimes referred to as the Kirkman numbers, 
\[
\dfrac{1}{n+1}\binom{2n-k}{n}\binom{n-1}{k}
\quad \text{ for } 0 \le k <n,
\]
while the $h$-vector of $\calA_n$ is given by the Narayana numbers:
\[
\dfrac{1}{n}\binom{n}{k}\binom{n}{k+1}
\quad \text{ for } 0 \le k <n.
\]
In this setting, the 0-faces correspond to \emph{complete triangulations} (maximal sets of $n-1$ diagonals), and two vertices are connected by a 1-face if and only if their respective triangulations differ by a single \emph{diagonal flip}.

The $3$-dimensional associahedron $\mathcal{A}_{4}$, arising from the triangulations of a convex hexagon, has $f$-vector $(14, 21, 9, 1)$ and $h$-vector $(1, 6, 6, 1)$. We generalize this construction by defining the polyhedral complex $\mathcal{A}_{a,b}$ as follows.

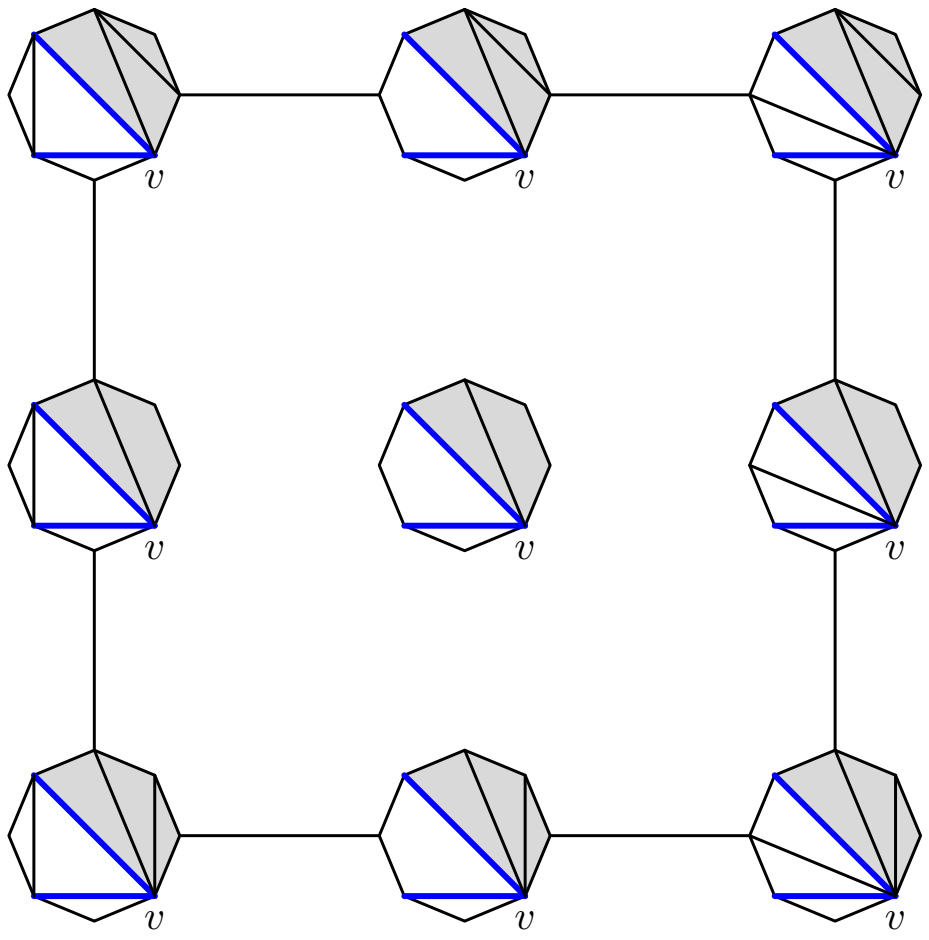
\begin{figure}
    \centering
\scalebox{0.7}{%
\begin{minipage}{\linewidth}
\centering
\begin{tikzpicture}[line join=round, line cap=round]

    \newcommand{\drawOctagon}[2]{
        \begin{scope}[shift={(#1)}]
            \node[regular polygon, regular polygon sides=8, minimum size=1.6cm, rotate=67.5] (oct) {};

            \fill[white] (oct.corner 1) -- (oct.corner 2) -- (oct.corner 3) -- (oct.corner 4) -- 
                         (oct.corner 5) -- (oct.corner 6) -- (oct.corner 7) -- (oct.corner 8) -- cycle;

            \fill[gray!30] (oct.corner 5) -- (oct.corner 6) -- (oct.corner 7) -- (oct.corner 8) -- (oct.corner 1) -- cycle;

            \draw[thick] (oct.corner 1) -- (oct.corner 2) -- (oct.corner 3) -- (oct.corner 4) -- 
                         (oct.corner 5) -- (oct.corner 6) -- (oct.corner 7) -- (oct.corner 8) -- cycle;

            \draw[blue, ultra thick] (oct.corner 5) -- (oct.corner 3);
            \draw[blue, ultra thick] (oct.corner 5) -- (oct.corner 1);

            \foreach \start/\target in {#2} {
                \draw[thick] (oct.corner \start) -- (oct.corner \target);
            }

            \node[below] at (oct.corner 5) {\small $v$};
        \end{scope}
    }

        \draw[thick] (-3.5,3.5) rectangle (3.5,-3.5);

    \drawOctagon{-3.5, 3.5}{1/3, 5/8, 6/8}
    \drawOctagon{0, 3.5}{5/8, 6/8}
    \drawOctagon{3.5, 3.5}{2/5, 5/8, 6/8}

    \drawOctagon{-3.5, 0}{1/3, 5/8}
    \drawOctagon{0, 0}{5/8}
    \drawOctagon{3.5, 0}{2/5, 5/8}

    \drawOctagon{-3.5, -3.5}{1/3, 5/7, 5/8}
    \drawOctagon{0, -3.5}{5/7, 5/8}
    \drawOctagon{3.5, -3.5}{2/5,5/7,5/8}

\end{tikzpicture}
\end{minipage}%
}

\caption{This represents a face of the polyhedral complex $\mathcal{A}_{8,2} = \mathcal{A}_{8,8-2\cdot3}$. According to the definition, its faces correspond to partial triangulations of an $8$-gon ($a-d+3 = 8-3+3$) with a fixed vertex $v$ and $d-1=2$ marked diagonals incident to $v$. In each face, the rightmost region is shaded; note that within this rightmost region, there is an additional unmarked diagonal incident to $v$. }  
    \label{figure: rightmost}
\end{figure}

\begin{definition}\label{def: associahedra A_a,k}
We set
\[
\mathcal{A}_{a,a}:=\mathcal{A}_a \quad (a\ge1),
\qquad
\mathcal{A}_{0,0}:=\text{a point}.
\]
Thus $\mathcal{A}_{a,a}$ has dimension $a-1$ for $a\ge1$.

For integers $a$ and $k$ with $1\le k\le a$, write
$k=2d-1$ or $k=2d$, where $d\ge1$ is an integer.
Let $v$ be a distinguished vertex of a convex $(a-d+3)$-gon. We define the polyhedral complex $\mathcal{A}_{a,a-k}$ based on the parity of the difference $k$:

\begin{itemize}
    \item \textbf{Case 1: Odd difference ($k=2d-1$).} The faces of the complex $\mathcal{A}_{a,a-(2d-1)}$ correspond to partial triangulations of an $(a-d+3)$-gon that contain exactly $d-1$ \emph{marked diagonals} incident to the vertex $v$. A $j$-dimensional face corresponds to a partial triangulation with exactly $(a-2d+1-j)$ additional \emph{unmarked diagonals}.

    \item \textbf{Case 2: Even difference ($k=2d$).} Similarly, the faces of the complex $\mathcal{A}_{a,a-2d}$ correspond to partial triangulations of an $(a-d+3)$-gon containing $d-1$ \emph{marked diagonals} incident to $v$. However, this case introduces a restriction on the \emph{rightmost region}, defined as the region to the right of the rightmost marked diagonal when viewed from the vertex $v$ (see Figure~\ref{figure: rightmost}). Specifically, the partial triangulation must include at least one unmarked diagonal incident to $v$ within the rightmost region. If $d=1$, the interior of the $(a-d+3)$-gon constitutes this rightmost region. As in Case 1, a $j$-dimensional face corresponds to a partial triangulation with exactly $(a-2d+1-j)$ additional \emph{unmarked diagonals}.
\end{itemize}

For each fixed marking, take a separate geometric copy of the
corresponding subcomplex. The full complex is their disjoint union;
faces belonging to different markings are not identified. For a fixed marking, taking faces corresponds to adding compatible
unmarked diagonals. This preserves the conditions in both cases,
and intersections are inherited from the ambient associahedron.
Thus each fixed-marking collection is a subcomplex; their disjoint
geometric union is again a polyhedral complex.

\end{definition}

\begin{example}
As concrete examples of the two cases in Definition~\ref{def: associahedra A_a,k}, consider the complexes $\mathcal{A}_{5,2}$ and $\mathcal{A}_{4,2}$.

In what follows, we fix a vertex $v$ of the hexagon as shown below.
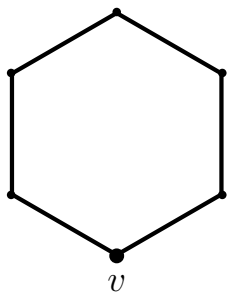
\begin{center}
\begin{tikzpicture}[scale=0.4, transform shape]
    \node[
        regular polygon,
        regular polygon sides=6,
        minimum size=4cm, 
        draw,
        thick,
        shape border rotate=90, 
        line join=round
    ] (H) at (0,0) {};

    \filldraw (H.corner 3) circle (3pt) node[below=5pt] {\Large $v$};

    \foreach \i in {1,2,4,5,6} {
        \filldraw (H.corner \i) circle (1.5pt);
    }
\end{tikzpicture}
\end{center}
Consider the complex $\mathcal{A}_{5,2}$, where $a=5$. Since $a-(2d-1)=2$, it follows that $d=2$. By Case 1 of Definition~\ref{def: associahedra A_a,k}, its faces are partial triangulations of a $6$-gon containing one marked diagonal incident to $v$. Distinct faces may have the same underlying triangulation and are then distinguished by their marked diagonals. Its $f$-vector is $(14,14,3)$ and its $h$-vector is $(3,8,3)$.

Now, consider $\mathcal{A}_{4,2}$. Here $a=4$ and $a-2d=2$, which implies $d=1$. The faces correspond to partial triangulations of a $6$-gon ($a-d+3=6$) with no marked diagonals ($d-1=0$). However, the restriction in Case 2 of Definition~\ref{def: associahedra A_a,k} requires every triangulation in the complex to include at least one unmarked diagonal incident to the distinguished vertex $v$ in the rightmost region. In our example, the `rightmost region' is the hexagon itself, because there is no marked diagonal. This complex is depicted in Figure~\ref{Fig: associahedra A_42}. The $f$-vector is $(9,11,3)$ and the $h$-vector is $(3,5,1)$. Note that the bottom 0-face 
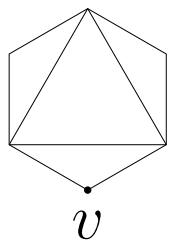
\begin{center}
\begin{tikzpicture}[line width=0.1pt, rotate=-30, scale=0.3]
    \foreach \a in {0, 60, ..., 300} {
        \coordinate (v-\a) at (\a:2cm);
    }

    \draw (v-0) -- (v-60) -- (v-120) -- (v-180) -- (v-240) -- (v-300) -- cycle;

    \draw (v-0) -- (v-120);
    \draw (v-120) -- (v-240);
\draw (v-240) -- (v-0);
    \filldraw (v-300) circle (2pt) node[below] {$v$};

\end{tikzpicture}
\end{center}
is not in the complex $\mathcal{A}_{4,2}$ because it violates the condition that the rightmost region must contain a diagonal incident to $v$.

\begin{figure}
\begin{tikzpicture}[
    scale=0.6,
    thick,
    line cap=round,
    line join=round,
    hexnode/.style={
        regular polygon,
        regular polygon sides=6,
        minimum size=0.48cm,
        draw,
        thick,
        fill=white,
        shape border rotate=90,
        inner sep=0pt,
        outer sep=0pt
    },
    fg_edge/.style={very thick, black},
    bg_edge/.style={thick, gray!30},
    high_edge/.style={very thick, red}
]

    \coordinate (Top) at (0, 3.4);
    \coordinate (Bot) at (0, -3.4);
    \coordinate (CenterHigh) at (0, 1.3);
    \coordinate (CenterLow) at (0, -1.3);

    \coordinate (LeftHigh) at (-3.2, 1.9);
    \coordinate (RightHigh) at (3.2, 1.9);
    \coordinate (LeftLow) at (-3.2, -1.9);
    \coordinate (RightLow) at (3.2, -1.9);

    \coordinate (FarLeft) at (-4.2, 0);
    \coordinate (FarRight) at (4.2, 0);

    \coordinate (FrontLeft) at (-1.4, 0);
    \coordinate (FrontRight) at (1.4, 0);

    \coordinate (BackLeft) at (-2.2, 0.4);
    \coordinate (BackRight) at (2.2, 0.4);

    \fill[red!15] (Top) -- (LeftHigh) -- (FarLeft) -- (FrontLeft) -- (CenterHigh) -- cycle; 
    \fill[red!15] (Top) -- (RightHigh) -- (FarRight) -- (FrontRight) -- (CenterHigh) -- cycle;
    \fill[red!15] (CenterHigh) -- (FrontLeft) -- (CenterLow) -- (FrontRight) -- cycle;

    \draw[bg_edge] (LeftHigh) -- (BackLeft);
    \draw[bg_edge] (LeftLow) -- (BackLeft);
    \draw[bg_edge] (BackLeft) -- (BackRight); 
    \draw[bg_edge] (RightHigh) -- (BackRight);
    \draw[bg_edge] (RightLow) -- (BackRight);

    \draw[fg_edge] (Bot) -- (CenterLow);
    \draw[fg_edge] (Bot) -- (LeftLow);
    \draw[fg_edge] (Bot) -- (RightLow);
    \draw[fg_edge] (LeftLow) -- (FarLeft);
    \draw[fg_edge] (RightLow) -- (FarRight);

\newcommand{\drawhex}[4][black]{
        \node[hexnode, draw=#1] (#2) at (#3) {};
        \fill[#1] (#2.corner 3) circle (1.2pt);
        \foreach \u/\v in {#4} {
            \draw[semithick, #1] (#2.corner \u) -- (#2.corner \v);
        }
    }

    \drawhex{N_Bot}{Bot}{2/4, 4/6, 6/2}
    \drawhex{N_LL}{LeftLow}{2/4, 2/5, 2/6}
    \drawhex{N_RL}{RightLow}{1/4, 2/4, 4/6}

    \drawhex[gray!60]{N_BML}{BackLeft}{1/5, 5/2, 2/4}
    \drawhex[gray!60]{N_BMR}{BackRight}{1/5, 1/4, 2/4}

    \draw[high_edge] (Top) -- (CenterHigh);
    \draw[high_edge] (Top) -- (LeftHigh);
    \draw[high_edge] (Top) -- (RightHigh);
    \draw[high_edge] (CenterHigh) -- (FrontLeft);
    \draw[high_edge] (CenterHigh) -- (FrontRight);
    \draw[high_edge] (CenterLow) -- (FrontLeft);
    \draw[high_edge] (CenterLow) -- (FrontRight);
    \draw[high_edge] (LeftHigh) -- (FarLeft);
    \draw[high_edge] (RightHigh) -- (FarRight);
    \draw[high_edge] (FarLeft) -- (FrontLeft);
    \draw[high_edge] (FarRight) -- (FrontRight);

    \drawhex[red]{N_CL}{CenterLow}{6/2, 6/3, 6/4}
    \drawhex[red]{N_Top}{Top}{1/3, 3/5, 5/1}
    \drawhex[red]{N_CH}{CenterHigh}{1/3, 5/3, 6/3}
    \drawhex[red]{N_LH}{LeftHigh}{1/5, 2/5, 3/5}
    \drawhex[red]{N_RH}{RightHigh}{1/4, 1/5, 1/3}
    \drawhex[red]{N_FL}{FarLeft}{6/2, 2/5, 5/3}
    \drawhex[red]{N_FR}{FarRight}{6/4, 1/4, 1/3}
    \drawhex[red]{N_FML}{FrontLeft}{2/6, 3/6, 3/5}
    \drawhex[red]{N_FMR}{FrontRight}{1/3, 3/6, 6/4}

\end{tikzpicture}
\caption{The red subcomplex is $\mathcal{A}_{4,2}$; the other
    faces of the ambient associahedron are shown only for context.
    In each hexagon, a dot marks the distinguished vertex $v$.}
    \label{Fig: associahedra A_42}
\end{figure}
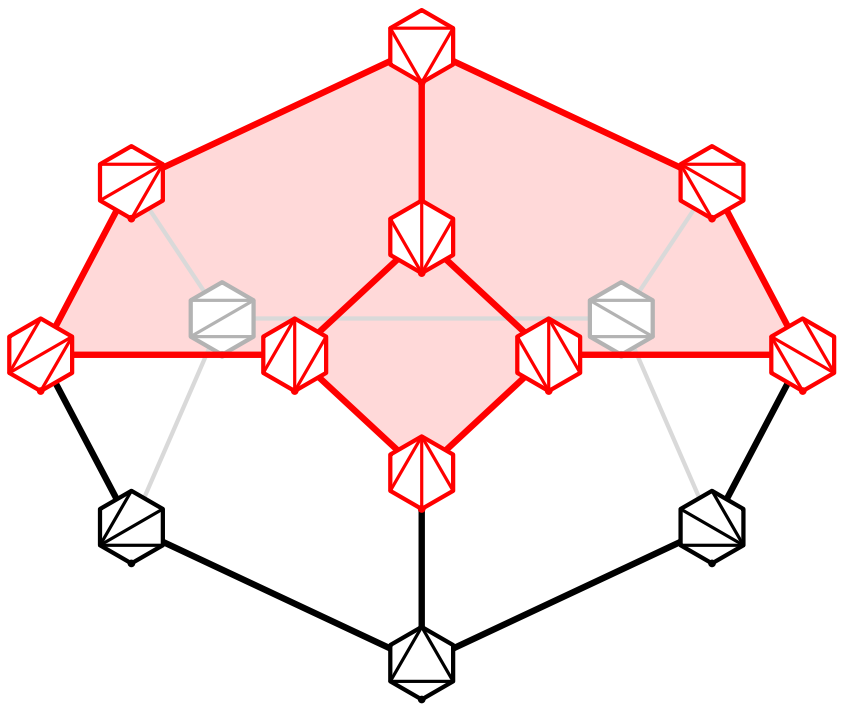

\end{example}

\begin{remark}
In the classical work of Cayley~\cite{Cay90}, the number of ways to partition a convex $r$-gon into $k$ parts using nonintersecting diagonals was studied.
For $a\ge3$, the $f$-vector of $\mathcal{A}_{a,a-3}$ is the reverse
of the row indexed by $a+1$ in Cayley's triangle of $V$-numbers
(cf.~\cite[A259476]{OEIS}).
Thus, the $f$-vectors of the complexes $\mathcal{A}_{a,b}$ may be viewed as a natural extension of Cayley's enumerative framework.
\end{remark}

The precise connection between these polyhedral complexes and the graded dimensions of the Specht modules is established in the following theorem.

\begin{theorem}\label{thm:h-vector of Aak equals Sak}
Let $0\le k\le a$. The $h$-polynomial of $\mathcal{A}_{a,a-k}$ satisfies
\[
h_{\mathcal{A}_{a,a-k}}(q^2)
= q^{a-k}G_{(a,a-k)}^{(2)}(q).
\]
\end{theorem}
\begin{proof}
If $k\le1$, then $\mathcal{A}_{a,a-k}=\mathcal{A}_a$, or a point when
$a=0$. For $a\ge1$, Remark~\ref{rmk: h An}(b), the symmetry
$\frakN_{A_a}(x)=x^{a+1}\frakN_{A_a}(x^{-1})$ of the Narayana numbers
and~\eqref{eq: q2 rescaling} give
\[
h_{\mathcal{A}_a}(q^2)=q^{-2}\frakN_{A_a}(q^2)=q^aG_{(a,a)}^{(2)}(q)
=q^{a-1}G_{(a,a-1)}^{(2)}(q).
\]
Let $k\ge2$. Number the regions cut out by the marked diagonals in
their order around $v$, starting with the rightmost region. The
numbers of sides of these regions give the ordered compositions
in~\eqref{eq: decomposition of A_a,a-(2d-1)}
and~\eqref{eq: decomposition of A_a,a-2d} below, and each such
composition determines a unique marking.

Let us first prove the result for the odd difference case, where $k=2d-1$. Following Case 1 in Definition~\ref{def: associahedra A_a,k}, we consider an $(a-d+3)$-gon with a fixed vertex $v$. For a tuple of marked diagonals $(m_1, \dots, m_{d-1})$ incident to $v$, let 
\[
    \mathcal{A}_{a,a-(2d-1)}(m_1, \dots, m_{d-1})
\]
be the polyhedral subcomplex of $\mathcal{A}_{a,a-(2d-1)}$ whose faces are partial triangulations of the $(a-d+3)$-gon using these marked diagonals. The faces of this complex correspond to partial triangulations of $d$ convex polygons partitioned by the diagonals $(m_1, \dots, m_{d-1})$. This complex is a convex polytope equivalent to a product of associahedra.  If the marked diagonals partition the $(a-d+3)$-gon into polygons with $(n_1+3, n_2+3, \dots, n_d+3)$ sides, the complex factors as:
\[
    \mathcal{A}_{a,a-(2d-1)}(m_1, \dots, m_{d-1}) = \prod_{r=1}^{d} \mathcal{A}_{n_r+1,n_r}.
\]
Consequently, $\mathcal{A}_{a,a-(2d-1)}$ admits the following disjoint union decomposition:
\begin{equation}\label{eq: decomposition of A_a,a-(2d-1)}
\begin{aligned}
\mathcal{A}_{a,a-(2d-1)}
&=\bigsqcup_{(m_1,\ldots,m_{d-1})}
\mathcal{A}_{a,a-(2d-1)}(m_1,\ldots,m_{d-1})=\bigsqcup_{\substack{n_1,\ldots,n_d\ge0\\
n_1+\cdots+n_d=a-2d+1}}
\prod_{r=1}^d\mathcal{A}_{n_r+1,n_r}.
\end{aligned}
\end{equation}

For the even case, $k=2d$, a similar argument holds. By Case 2 in Definition~\ref{def: associahedra A_a,k}, we consider an $(a-d+3)$-gon with a fixed vertex $v$. For a tuple of marked diagonals $(m_1, \dots, m_{d-1})$ incident to $v$, let $\mathcal{A}_{a,a-2d}(m_1, \dots, m_{d-1})$ be the polyhedral subcomplex whose faces are partial triangulations using the marked diagonals $(m_1,\dots,m_{d-1})$ satisfying the additional condition on the rightmost region. In this case, the first partitioned polygon must contain at least one diagonal incident to $v$.  If the diagonals partition the polygon into regions of size $(n_1+4,n_2+3,\dots,n_d+3)$, the complex factors as:
\[
    \mathcal{A}_{a,a-2d}(m_1, \dots, m_{d-1}) = \mathcal{A}_{n_1+2,n_1} \times \prod_{r=2}^{d} \mathcal{A}_{n_r+1,n_r}.
\]

The full complex then decomposes as:
\begin{equation}\label{eq: decomposition of A_a,a-2d}
    \mathcal{A}_{a,a-2d} = \bigsqcup_{\substack{n_1,\ldots,n_d\ge0\\n_1+\cdots+n_d=a-2d}} \left( \mathcal{A}_{n_1+2,n_1} \times \prod_{r=2}^d \mathcal{A}_{n_r+1,n_r} \right).
\end{equation}

By the case $k\le1$, each factor $\mathcal A_{n_r+1,n_r}$ corresponds to
$B_{n_r}^{(2)}(q)$. In the even case, it remains to show that the factor
$\mathcal A_{n_1+2,n_1}$ corresponds to
$G_{(n_1+2,n_1)}^{(2)}(q)$, which is the base case $k=2$ below.

 Every summand in the odd decomposition has dimension
$\sum_{r=1}^d n_r=a-2d+1$, and every nonempty summand in the even
decomposition has dimension
$\sum_{r=1}^d n_r=a-2d$.

Thus we may use additivity of $h$-polynomials under these disjoint
unions, as well as multiplicativity under products.

For odd $k=2d-1$, compare the geometric decomposition
\eqref{eq: decomposition of A_a,a-(2d-1)} with the polynomial
factorization~\eqref{eq: Narayana recursion} at $e=2$ and $n=a-2d+1$.
The additivity and multiplicativity of $h$-polynomials give the claim.
For even $k=2d$, compare
\eqref{eq: decomposition of A_a,a-2d} with
\eqref{eq: factorization by basic family} at $e=2$, $\ell=1$,
and $n=a-2d$.  This reduces the claim to the base case $k=2$:
\begin{align} \label{eq: q half}
h(\mathcal{A}_{a,a-2}) = q^{(a-2)/2}G_{(a,a-2)}^{(2)}(q^{1/2}).
\end{align}
By the branching rule in Theorem~\ref{thm: branching},
we have 
\[
qG_{(a,a-2)}^{(2)}(q) = G_{(a,a-1)}^{(2)}(q) - \qi \cdot G_{(a-1,a-2)}^{(2)}(q),
\]
which is equivalent to 
\[
q\cdot q^{(a-2)/2}G_{(a,a-2)}^{(2)}(q^{1/2}) = q^{(a-1)/2}G_{(a,a-1)}^{(2)}(q^{1/2})-  q^{(a-2)/2} G_{(a-1,a-2)}^{(2)}(q^{1/2}).
\]
Thus, it suffices to show that $q\cdot h(\mathcal{A}_{a,a-2}) = h(\mathcal{A}_{a,a-1}) - h(\mathcal{A}_{a-1,a-2})$. In terms of $f$-vectors, this requires:
\[
    f(\mathcal{A}_{a,a-2}) = f(\mathcal{A}_{a,a-1}) - (1+q)f(\mathcal{A}_{a-1,a-2}).
\]
The complex $\mathcal{A}_{a,a-1}$ represents all partial triangulations of an $(a+2)$-gon, while $\mathcal{A}_{a,a-2}$ is the subset of triangulations containing at least one diagonal incident to $v$. The term $(1+q)f(\mathcal{A}_{a-1,a-2})$ accounts for triangulations that avoid $v$ by considering the inclusion or exclusion of the diagonal connecting $v$'s neighbors. Subtracting these from the total leaves exactly the triangulations with a diagonal incident to $v$.
\end{proof}

\begin{remark} \label{rmk: q half}
We note that two different rescaling conventions appear throughout the paper.
Expressions such as $q^n\mathfrak N_{A_n}(q^{-2})$ in~\eqref{eq: q2 rescaling} arise naturally from the Laurent grading convention for graded Specht modules, while in the geometric setting of $h$-polynomials it is more natural to view them as ordinary polynomials via the substitution $q \mapsto q^{1/2}$ as in~\eqref{eq: q half}. We keep the same convention throughout the next subsection.
\end{remark}

\subsection{Type-$B$ associahedra and hook cases}

The \emph{type-$B$ associahedron}, more commonly known as the \emph{cyclohedron} and denoted by $\mathcal{B}_n$, is an $n$-dimensional convex polytope whose
structure encodes type-$B$ Catalan combinatorics. Geometrically, $\mathcal{B}_n$ can be realized such that its faces correspond to the \emph{centrally symmetric} partial triangulations of a centrally symmetric convex $2(n+1)$-gon \cite{Sim03}.

Under this correspondence, a $k$-dimensional face is indexed by a centrally symmetric partial triangulation consisting of exactly $n-k$ symmetric pairs of noncrossing diagonals (where a diameter is treated as its own symmetric pair).  In this setting, the $0$-faces correspond to complete, centrally symmetric triangulations, and $1$-faces correspond to centrally symmetric diagonal flips. The face lattice is ordered by reverse inclusion, mirroring the type-$A$ case. 

The face counts of the cyclohedron are well-studied; the $f$-vector is related to the type-$B$ Kirkman numbers, while the $h$-vector entries correspond to the type-$B$ Narayana numbers \cite{Sim03}.

\begin{definition}\label{def: cyclohedra B_a|a}
Let $0\le k\le a$, and write $k=2d$ or $k=2d+1$ with $d\ge0$. We set
$\mathcal{B}_{0|0}$ to be a point. For $a\ge1$, let $v$ be a distinguished vertex of a regular $2(a - d + 1)$-gon. We define the right half of the polygon with respect to $v$ as the closed region lying to the right of the directed axis of symmetry extending from $v$ through the center.

The polyhedral complex $\mathcal{B}_{a|a-k}$ is then defined according to the parity of $k$:

\begin{itemize}
    \item \textbf{Case 1: Even difference ($k=2d$).} The faces of the complex $\mathcal{B}_{a|a-2d}$ correspond to centrally symmetric partial triangulations of a $2(a-d+1)$-gon that include $d$ marked symmetric pairs of diagonals. For each of these $d$ pairs, exactly one diagonal must connect the fixed vertex $v$ to a vertex located in the right half of the polygon. One of these pairs may be the diameter $vv^*$ joining $v$ to its antipodal vertex $v^*$. 

    A $j$-dimensional face corresponds to a centrally symmetric partial triangulation that contains exactly $a-2d-j$ additional symmetric pairs of diagonals.    
    \item \textbf{Case 2: Odd difference ($k=2d+1$).} Similarly, the faces of the complex $\mathcal{B}_{a|a-(2d+1)}$ correspond to centrally symmetric partial triangulations of a $2(a-d+1)$-gon that include $d$ marked symmetric pairs of diagonals. As in Case 1, exactly one diagonal from each marked pair must connect the fixed vertex $v$ to a vertex in the right half. 

    In this case, no diameter is marked.
    This case introduces an additional geometric restriction. Let $\delta$ be the marked diagonal incident to $v$
    that is closest to the center of the polygon, and let $\delta^*$ be its centrally symmetric counterpart incident to the antipodal vertex $v^*$. The parallel diagonals $\delta$ and $\delta^*$ bound a \emph{central region} within the polygon (if $d=0$, this region is the entire polygon). To define a valid face of $\mathcal{B}_{a|a-(2d+1)}$, the partial triangulation must contain at least one additional, unmarked diagonal connecting $v$ to a vertex in the right half of this central region, including the antipodal vertex $v^*$.
    Consistent with Case 1, a $j$-dimensional face corresponds to a partial triangulation containing exactly $a-2d-j$ additional unmarked symmetric pairs of diagonals.
\end{itemize}

For each fixed marking, take a separate geometric copy of the
corresponding subcomplex. The full complex is their disjoint union;
faces belonging to different markings are not identified.

In Case 2, the central region depends only on the marking.
Adding compatible unmarked diagonal orbits preserves the conditions
in both cases.
The same face-closure argument as in
Definition~\ref{def: associahedra A_a,k} therefore shows that these
collections form polyhedral complexes.

\end{definition}

\begin{example}
As a representative example, consider $\mathcal{B}_{3|2}$. Here $a=3$ and $a-(2d+1)=2$, which implies $d=0$. The faces correspond to partial triangulations of an $8$-gon ($2(a-d+1)=8$) with no marked diagonals ($d=0$). However, Case 2 of Definition~\ref{def: cyclohedra B_a|a}
requires at least one unmarked diagonal orbit with a representative
from $v$ into the closed right half of the central region.
In this example, the central region is the entire octagon,
since there is no marked diagonal. The $f$-vector is $(10,12,3)$ and the $h$-vector is $(3,6,1)$. Note that the 0-face
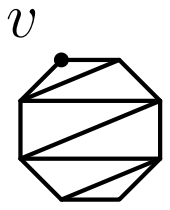
\[
\begin{tikzpicture}[
    thick,
    line cap=round,
    line join=round,
    octnode/.style={
        regular polygon,
        regular polygon sides=8,
        minimum size=1cm, 
        draw,
        thick,
        fill=white,
        inner sep=0pt,
        outer sep=0pt
    },
    diag_diam/.style={thick},
    diag_pair1/.style={thick},
    diag_pair2/.style={thick},
]

    \node[octnode] (SW1) at (0,0) {};
    \filldraw (SW1.corner 2) circle (1pt)
        node[above left] {$v$};

    \draw[diag_diam] (SW1.corner 4) -- (SW1.corner 8);

    \draw[diag_pair1] (SW1.corner 3) -- (SW1.corner 8);
    \draw[diag_pair1] (SW1.corner 4) -- (SW1.corner 7);

    \draw[diag_pair2] (SW1.corner 1) -- (SW1.corner 3);
    \draw[diag_pair2] (SW1.corner 5) -- (SW1.corner 7);

\end{tikzpicture}
\]
shown above
is not in the complex $\mathcal{B}_{3|2}$ because it violates the condition
that the right half of the central region must contain a diagonal incident to $v$.

\end{example}

The
precise connection between the polyhedral complexes
\(\mathcal{B}_{a|a-k}\) and the shifted cograded dimensions
\(H_{a,a-k}^{(2)}(q)\) of the Specht modules indexed by hook partitions is
established in the following theorem.
\Cref{lemma: hook = prod two row * hook} provides the key decomposition.

\begin{theorem}
For integers $a\ge b\ge0$, put $k=a-b$.
The $h$-polynomial satisfies
\[
h_{\mathcal{B}_{a|a-k}}(q^2)
= q^{a-k}H_{a,a-k}^{(2)}(q).
\]
\end{theorem}

\begin{proof}
If $k=0$, then $\mathcal{B}_{a|a}$ is the cyclohedron $\mathcal{B}_a$,
or a point when $a=0$, and the claim is Remark~\ref{rmk: h Bn}.

For the even difference case, where $k=2d$, following Case 1 of Definition~\ref{def: cyclohedra B_a|a}, we consider a $2(a-d+1)$-gon with a fixed vertex $v$. For a tuple of marked symmetric pairs of diagonals $(m_1, \dots, m_{d})$,  where one diagonal from each pair must be incident to $v$ in the right half of the polygon, let $$    \mathcal{B}_{a|a-2d}(m_1, \dots, m_d)$$be the polyhedral subcomplex of $\mathcal{B}_{a|a-2d}$ whose faces are centrally symmetric partial triangulations of the $2(a-d+1)$-gon using these marked symmetric pairs. Suppose first that none of the marked diagonals is a diameter.
The faces of this complex correspond to partial triangulations of
$2d+1$ polygons partitioned by the diagonals $(m_1, \dots, m_d)$. Since $2d$ of these polygons appear in symmetric pairs, the triangulation can be viewed as the product of partial triangulations of $d$ polygons and one centrally symmetric partial triangulation of the central polygon.

This complex is a convex polytope equivalent to the product of $d$
associahedra and one cyclohedron. Specifically, if the marked diagonals
partition the $2(a-d+1)$-gon into $d$ pairs of polygons with
$(n_2+3,\dots,n_{d+1}+3)$ sides and a central $2(n_1+1)$-gon, the
complex factors as:
\[
\mathcal{B}_{a|a-2d}(m_1,\dots,m_d)
=
\mathcal{B}_{n_1|n_1}
\times
\prod_{s=2}^{d+1}\mathcal{A}_{n_s+1,n_s}.
\]
If a diameter is marked, the dissection instead consists of
$d$ centrally symmetric pairs of polygons, with no central polygon.
The same product formula applies with $n_1=0$, where
$\mathcal{B}_{0|0}=\mathcal{B}_0$ is a point.

Label the central factor by $n_1$, and number the remaining polygon
pairs from the central factor outward along the right half. For a
marked diameter, use the point factor $n_1=0$ in the same order. This
fixes the indexing by ordered compositions without any extra
permutation or symmetry factor.

Consequently, $\mathcal{B}_{a|a-2d}$ admits the following disjoint union
decomposition:
\begin{equation}\label{eq: decomposition of B_a,a-2d}
\mathcal{B}_{a|a-2d}
=
\bigsqcup_{(m_1,\dots,m_d)}
\mathcal{B}_{a|a-2d}(m_1,\dots,m_d)
=
\bigsqcup_{\substack{n_1,\ldots,n_{d+1}\ge0\\
n_1+\cdots+n_{d+1}=a-2d}}
\left(
\mathcal{B}_{n_1|n_1}
\times
\prod_{s=2}^{d+1}\mathcal{A}_{n_s+1,n_s}
\right).
\end{equation}

For the odd case $k=2d+1$, a similar argument holds. By Case 2 of Definition~\ref{def: cyclohedra B_a|a}, we again consider a $2(a-d+1)$-gon with a fixed vertex $v$. For a tuple of marked symmetric pairs $(m_1,\dots,m_d)$,
the central region must now contain at least one unmarked
diagonal orbit with a representative joining $v$ to a vertex
in the closed right half of the central region.  If the marked
diagonals partition the polygon into $d$ pairs of polygons with
$(n_2+3,\dots,n_{d+1}+3)$ sides and a central $2(n_1+2)$-gon, the
complex factors as:
\[
\mathcal{B}_{a|a-(2d+1)}(m_1,\dots,m_d)
\cong
\mathcal{B}_{n_1+1|n_1}
\times
\prod_{s=2}^{d+1}\mathcal{A}_{n_s+1,n_s}.
\]
The full complex then decomposes as:
\begin{equation}\label{eq: decomposition of B_a,a-(2d+1)}
\mathcal{B}_{a|a-(2d+1)}
=
\bigsqcup_{\substack{n_1,\ldots,n_{d+1}\ge0\\
n_1+\cdots+n_{d+1}=a-2d-1}}
\left(
\mathcal{B}_{n_1+1|n_1}
\times
\prod_{s=2}^{d+1}\mathcal{A}_{n_s+1,n_s}
\right).
\end{equation}

 Every summand in the even decomposition has dimension
$n_1+\sum_{s=2}^{d+1}n_s=a-2d$, and every nonempty summand
in the odd decomposition has dimension
$n_1+\sum_{s=2}^{d+1}n_s=a-2d-1$.

Thus the $h$-polynomial of each disjoint union is the sum of the
$h$-polynomials of its summands.

Notably, \eqref{eq: decomposition of B_a,a-2d} and \eqref{eq: decomposition of B_a,a-(2d+1)} are structurally parallel to the identity in Lemma~\ref{lemma: hook = prod two row * hook}. For $k=2d$, the claim follows directly from \eqref{eq: decomposition of B_a,a-2d} and \eqref{eq: B even}, utilizing the property that the $h$-polynomial of a product of complexes is the product of their $h$-polynomials: $h(X \times Y) = h(X)h(Y)$.

For $k=2d+1$, comparing \eqref{eq: decomposition of B_a,a-(2d+1)} with \eqref{eq: B odd} reduces the problem to the base case $k=1$:
\[
  h(\mathcal{B}_{a|a-1}) = q^{(a-1)/2}H_{a,a-1}^{(2)}(q^{1/2}).
\]
For $a=1$, $\mathcal{B}_{1|0}$ is a point and
$H_{1,0}^{(2)}(q)=1$, so the assertion holds.
Henceforth assume $a\ge2$.
By the branching rule in Proposition~\ref{prop:shifted branching in hook}, we have 
\[
  H_{a,a-1}^{(2)}(q) = q^{-1} \cdot H_{a,a-2}^{(2)}(q) + H_{a-1,a-1}^{(2)}(q).
\]
This is equivalent to 
\[
  q^{(a-1)/2}H_{a,a-1}^{(2)}(q^{1/2}) = q^{(a-2)/2} H_{a,a-2}^{(2)}(q^{1/2}) + q^{(a-1)/2}H_{a-1,a-1}^{(2)}(q^{1/2}).
\]
Thus, it suffices to show:
$$ h(\mathcal{B}_{a|a-1}) = h(\mathcal{B}_{a|a-2}) + h(\mathcal{B}_{a-1|a-1}). $$
In terms of $f$-vectors, this is equivalent to 
$$ f(\mathcal{B}_{a|a-1}) = (1+q) \cdot f(\mathcal{B}_{a|a-2}) + f(\mathcal{B}_{a-1|a-1}). $$

Let $v$ be a fixed vertex of a $2(a+1)$-gon $P$, and let $v'$ and $v''$ be the next two consecutive vertices following $v$ in counterclockwise order. Every partial triangulation of $P$ that corresponds to a face of $\mathcal{B}_{a|a-1}$ must include at least one diagonal (as part of a centrally symmetric pair) incident to $v$ within the right half of $P$ (Case 2 of Definition~\ref{def: cyclohedra B_a|a}). We partition these faces (triangulations) based on whether:
\begin{enumerate}
    \item there is a diagonal connecting $v$ and $v''$, or
    \item there is no diagonal connecting $v$ and $v''$.
\end{enumerate}

In the first case, we simply delete $v'$ (and its antipode) and regard the diagonal connecting $v$ and $v''$ and its symmetric pair as edges of a new $2a$-gon. This yields the faces of $\mathcal{B}_{a-1|a-1}$. This procedure is illustrated in Figure~\ref{fig: deletion process}. The faces of the polyhedral complex $\mathcal{B}_{3|2}$ where the deletion process occurs are given in Figure~\ref{case 1 diagonal v connecting v''}. One can see this is isomorphic to the polyhedral complex $\mathcal{B}_{2|2}$.

\begin{figure}
  \centering
  \scalebox{0.7}{%
\begin{minipage}{\linewidth}
\centering
\begin{tikzpicture}[scale=0.8, transform shape]
      \node[
          regular polygon,
          regular polygon sides=8,
          minimum size=3cm, 
          draw,
          thick,
          shape border rotate=45, 
          line join=round
      ] (H) at (0,0) {};
      \fill[gray!30] (H.corner 1) -- (H.corner 2) -- (H.corner 3) -- cycle;
      \fill[gray!30] (H.corner 5) -- (H.corner 6) -- (H.corner 7) -- cycle;

      \filldraw (H.corner 1) circle (1.5pt);

      \node[anchor=south east] at (H.corner 1) {$v$};

      \foreach \i in {2,3,4,5,6,7,8} {
          \filldraw (H.corner \i) circle (1pt);
      }
      \draw[thick,black] (H.corner 3) -- (H.corner 1) (H.corner 1) -- (H.corner 4) (H.corner 4) -- (H.corner 8) (H.corner 8) -- (H.corner 5) (H.corner 5) -- (H.corner 7);
      \draw[very thick,black] (H.corner 1) -- (H.corner 2) -- (H.corner 3) -- (H.corner 4) -- (H.corner 5) -- (H.corner 6) -- (H.corner 7) -- (H.corner 8) -- cycle;
  \end{tikzpicture} \qquad\qquad
    \begin{tikzpicture}[scale=0.8, transform shape]
      \node[
          regular polygon,
          regular polygon sides=6,
          minimum size=3cm, 
          draw,
          thick,
          shape border rotate=60, 
          line join=round
      ] (H) at (0,0) {};

      \filldraw (H.corner 1) circle (1.5pt);

      \node[anchor=south east] at (H.corner 1) {$v$};

      \foreach \i in {2,3,4,5,6} {
          \filldraw (H.corner \i) circle (1pt);
      }
      \draw[thick,black] (H.corner 1) -- (H.corner 3) (H.corner 3) -- (H.corner 6) (H.corner 6) -- (H.corner 4);
      \draw[very thick,black] (H.corner 1) -- (H.corner 2) -- (H.corner 3) -- (H.corner 4) -- (H.corner 5) -- (H.corner 6) -- cycle;
  \end{tikzpicture}
\end{minipage}%
}

  \caption{A triangulation of an 8-gon with the regions to be deleted shaded,
  and the triangulation of a 6-gon obtained after deletion.}

  \label{fig: deletion process}
\end{figure}
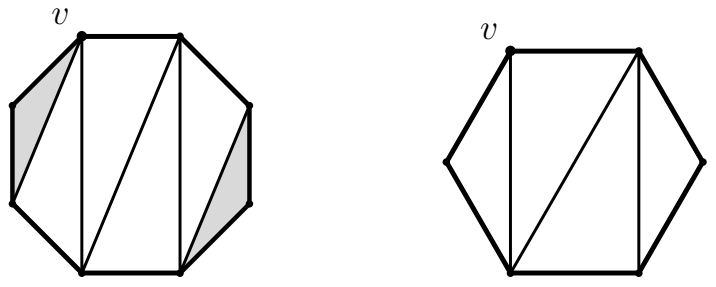

\begin{figure}
    \centering

    \begin{tikzpicture}[
        scale=0.5,
        thick,
        line cap=round,
        line join=round,
        octnode/.style={
            regular polygon,
            regular polygon sides=8,
            minimum size=0.8cm,
            draw,
            thick,
            inner sep=0pt,
            outer sep=0pt
        },
        fg_edge/.style={very thick, black},
        bg_edge/.style={very thick, gray!30},
        high_edge/.style={very thick, red},
        diag_diam/.style={thick},
        diag_pair1/.style={thick},
        diag_pair2/.style={thick}
      ]

      \newcommand{\localoct}[6]{
          \node[octnode,#6,fill=white] (N_#1) at (#2) {};
          \fill[#6] (N_#1.corner 2) circle (1.2pt);
          \foreach \u/\v in {#3} {
              \draw[diag_diam,#6] (N_#1.corner \u) -- (N_#1.corner \v);
          }
          \foreach \u/\v in {#4} {
              \draw[diag_pair1,#6] (N_#1.corner \u) -- (N_#1.corner \v);
          }
          \foreach \u/\v in {#5} {
              \draw[diag_pair2,#6] (N_#1.corner \u) -- (N_#1.corner \v);
          }
      }

      \begin{scope}
          \coordinate (N) at (0, 2);
          \coordinate (E) at (2.25, 0);
          \coordinate (S) at (0, -2);
          \coordinate (W) at (-2.25, 0);

          \coordinate (NE1) at (1.5, 5.5);
          \coordinate (NE2) at (2.75, 2.75);
          \coordinate (NE3) at (5.5, 1.5);
          \coordinate (NE4) at (4.5, 4.5);

          \coordinate (SE1) at (5.5, -1.5);
          \coordinate (SE2) at (2.75, -2.75);
          \coordinate (SE3) at (1.5, -5.5);
          \coordinate (SE4) at (4.5, -4.5);

          \coordinate (SW1) at (-1.5, -5.5);
          \coordinate (SW2) at (-2.75, -2.75);
          \coordinate (SW3) at (-5.5, -1.5);
          \coordinate (SW4) at (-4.5, -4.5);

          \coordinate (NW1) at (-5.5, 1.5);
          \coordinate (NW2) at (-2.75, 2.75);
          \coordinate (NW3) at (-1.5, 5.5);
          \coordinate (NW4) at (-4.5, 4.5);

          \fill[red!15] (N)--(S)--(SE2)--(SE1)--(NE3)--(NE2)--cycle;

          \draw[bg_edge] (W)--(E) (NW4)--(W)--(SW4) (NE4)--(E)--(SE4);

          \draw[fg_edge] (NE1)--(NE2)--(NE3)--(NE4)--cycle;
          \draw[fg_edge] (SE1)--(SE2)--(SE3)--(SE4)--cycle;
          \draw[fg_edge] (SW1)--(SW2)--(SW3)--(SW4)--cycle;
          \draw[fg_edge] (NW1)--(NW2)--(NW3)--(NW4)--cycle;
          \draw[fg_edge] (NW3)--(NE1) (NE3)--(SE1) (SE3)--(SW1) (SW3)--(NW1);
          \draw[fg_edge] (NW2)--(N)--(NE2) (SW2)--(S)--(SE2);
          \draw[fg_edge,red!85] (N)--(S)--(SE2)--(SE1)--(NE3)--(NE2)--cycle;

          \localoct{N}{N}{2/6}{2/4,6/8}{2/8,4/6}{red!85}
          \localoct{E}{E}{1/5}{1/3,5/7}{3/5,1/7}{gray!30}
          \localoct{S}{S}{4/8}{2/8,4/6}{2/4,6/8}{red!85}
          \localoct{W}{W}{3/7}{3/5,1/7}{1/3,5/7}{gray!30}

          \localoct{NE1}{NE1}{2/6}{2/5,1/6}{3/5,1/7}{black}
          \localoct{NE2}{NE2}{2/6}{2/5,1/6}{2/4,6/8}{red!85}
          \localoct{NE3}{NE3}{1/5}{2/5,1/6}{2/4,6/8}{red!85}
          \localoct{NE4}{NE4}{1/5}{2/5,1/6}{3/5,1/7}{black}

          \localoct{SE1}{SE1}{1/5}{1/4,5/8}{2/4,6/8}{red!85}
          \localoct{SE2}{SE2}{4/8}{1/4,5/8}{2/4,6/8}{red!85}
          \localoct{SE3}{SE3}{4/8}{1/4,5/8}{1/3,5/7}{black}
          \localoct{SE4}{SE4}{1/5}{1/4,5/8}{1/3,5/7}{black}

          \localoct{SW1}{SW1}{4/8}{3/8,4/7}{1/3,5/7}{black}
          \localoct{SW2}{SW2}{4/8}{3/8,4/7}{2/8,4/6}{black}
          \localoct{SW3}{SW3}{3/7}{3/8,4/7}{2/8,4/6}{black}
          \localoct{SW4}{SW4}{3/7}{3/8,4/7}{1/3,5/7}{black}

          \localoct{NW1}{NW1}{3/7}{2/7,3/6}{2/8,4/6}{black}
          \localoct{NW2}{NW2}{2/6}{2/7,3/6}{2/8,4/6}{black}
          \localoct{NW3}{NW3}{2/6}{2/7,3/6}{3/5,1/7}{black}
          \localoct{NW4}{NW4}{3/7}{2/7,3/6}{3/5,1/7}{black}
      \end{scope}
    \end{tikzpicture}
    \caption{The red hexagonal subcomplex consists of the faces of
    $\mathcal{B}_{3|2}$ containing $vv''$ and its antipodal counterpart;
    the remaining faces of the ambient cyclohedron are shown for context.}    \label{case 1 diagonal v connecting v''}
\end{figure}
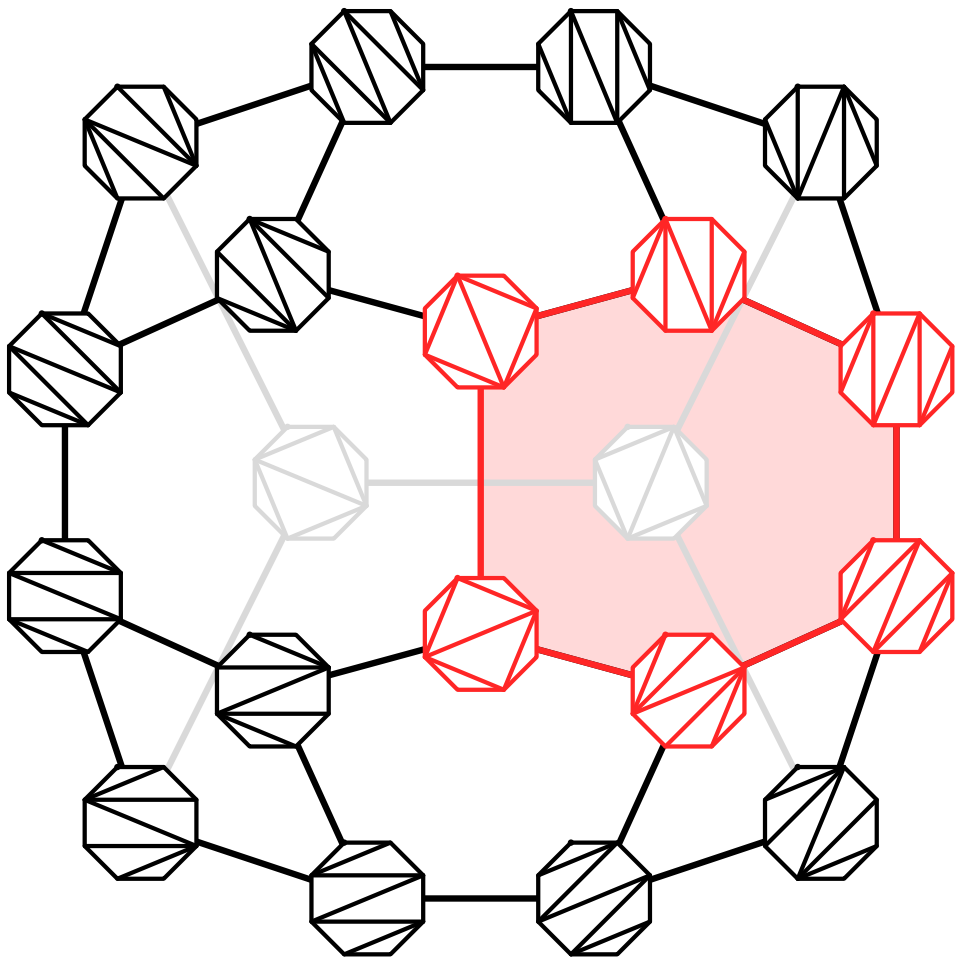

In the second case, let $w$ be the first vertex encountered
counterclockwise from $v$ in the closed right half of $P$
such that $vw$ is a diagonal of the partial triangulation.
Contract the boundary edge $vv'$ and its antipodal edge
simultaneously, carry all diagonals to  the $2a$-gon obtained by these contractions,
and remove repeated images.
Mark the centrally symmetric orbit of the image of $vw$.
 The marked partial triangulation  represents a face
of $\mathcal{B}_{a|a-2}$.
This procedure is illustrated in
Figure~\ref{fig: contraction example}.

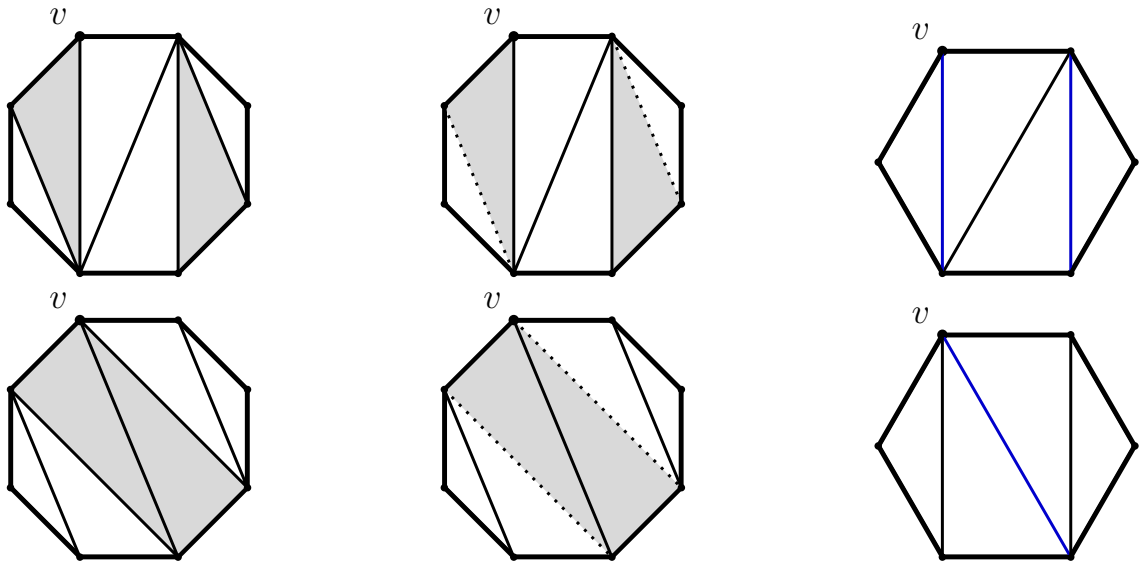
\begin{figure}
  \centering
  \scalebox{0.7}{%
\begin{minipage}{\linewidth}
\centering
\begin{tikzpicture}[scale=0.8, transform shape]
      \node[
          regular polygon,
          regular polygon sides=8,
          minimum size=3cm, 
          draw,
          thick,
          shape border rotate=45, 
          line join=round
      ] (H) at (0,0) {};
      \fill[gray!30] (H.corner 1) -- (H.corner 2) -- (H.corner 4) -- cycle;
      \fill[gray!30] (H.corner 5) -- (H.corner 6) -- (H.corner 8) -- cycle;

      \filldraw (H.corner 1) circle (1.5pt);

      \node[anchor=south east] at (H.corner 1) {$v$};

      \foreach \i in {2,3,4,5,6,7,8} {
          \filldraw (H.corner \i) circle (1pt);
      }
      \draw[thick,black] (H.corner 1) -- (H.corner 4) (H.corner 4) -- (H.corner 8) (H.corner 8) -- (H.corner 5) (H.corner 2) -- (H.corner 4) (H.corner 6) -- (H.corner 8);
      \draw[very thick,black] (H.corner 1) -- (H.corner 2) -- (H.corner 3) -- (H.corner 4) -- (H.corner 5) -- (H.corner 6) -- (H.corner 7) -- (H.corner 8) -- cycle;
  \end{tikzpicture}
  \qquad\qquad
  \begin{tikzpicture}[scale=0.8, transform shape]
      \node[
          regular polygon,
          regular polygon sides=8,
          minimum size=3cm, 
          draw,
          thick,
          shape border rotate=45, 
          line join=round
      ] (H) at (0,0) {};
      \fill[gray!30] (H.corner 1) -- (H.corner 2) -- (H.corner 4) -- cycle;
      \fill[gray!30] (H.corner 5) -- (H.corner 6) -- (H.corner 8) -- cycle;

      \filldraw (H.corner 1) circle (1.5pt);

      \node[anchor=south east] at (H.corner 1) {$v$};

      \foreach \i in {2,3,4,5,6,7,8} {
          \filldraw (H.corner \i) circle (1pt);
      }
      \draw[thick,black] (H.corner 1) -- (H.corner 4) (H.corner 4) -- (H.corner 8) (H.corner 8) -- (H.corner 5);
      \draw[thick, dotted] (H.corner 2) -- (H.corner 4) (H.corner 6) -- (H.corner 8);
      \draw[very thick,black] (H.corner 1) -- (H.corner 2) -- (H.corner 3) -- (H.corner 4) -- (H.corner 5) -- (H.corner 6) -- (H.corner 7) -- (H.corner 8) -- cycle;
  \end{tikzpicture}
    \qquad\qquad
  \begin{tikzpicture}[scale=0.8, transform shape]
      \node[
          regular polygon,
          regular polygon sides=6,
          minimum size=3cm, 
          draw,
          thick,
          shape border rotate=60, 
          line join=round
      ] (H) at (0,0) {};

      \filldraw (H.corner 1) circle (1.5pt);

      \node[anchor=south east] at (H.corner 1) {$v$};

      \foreach \i in {2,3,4,5,6} {
          \filldraw (H.corner \i) circle (1pt);
      }
      \draw[thick,black] (H.corner 3) -- (H.corner 6);
      \draw[thick,blue!80!black] (H.corner 1) -- (H.corner 3) (H.corner 6) -- (H.corner 4);
      \draw[very thick,black] (H.corner 1) -- (H.corner 2) -- (H.corner 3) -- (H.corner 4) -- (H.corner 5) -- (H.corner 6) -- cycle;
  \end{tikzpicture}

  \begin{tikzpicture}[scale=0.8, transform shape]
      \node[
          regular polygon,
          regular polygon sides=8,
          minimum size=3cm, 
          draw,
          thick,
          shape border rotate=45, 
          line join=round
      ] (H) at (0,0) {};
      \fill[gray!30] (H.corner 1) -- (H.corner 2) -- (H.corner 5) -- cycle;
      \fill[gray!30] (H.corner 5) -- (H.corner 6) -- (H.corner 1) -- cycle;

      \filldraw (H.corner 1) circle (1.5pt);

      \node[anchor=south east] at (H.corner 1) {$v$};

      \foreach \i in {2,3,4,5,6,7,8} {
          \filldraw (H.corner \i) circle (1pt);
      }
      \draw[thick,black] (H.corner 4) -- (H.corner 2) (H.corner 2) -- (H.corner 5) (H.corner 5) -- (H.corner 1) (H.corner 1) -- (H.corner 6) (H.corner 6) -- (H.corner 8);
      \draw[very thick,black] (H.corner 1) -- (H.corner 2) -- (H.corner 3) -- (H.corner 4) -- (H.corner 5) -- (H.corner 6) -- (H.corner 7) -- (H.corner 8) -- cycle;
  \end{tikzpicture}
  \qquad\qquad
  \begin{tikzpicture}[scale=0.8, transform shape]
      \node[
          regular polygon,
          regular polygon sides=8,
          minimum size=3cm, 
          draw,
          thick,
          shape border rotate=45, 
          line join=round
      ] (H) at (0,0) {};
      \fill[gray!30] (H.corner 1) -- (H.corner 2) -- (H.corner 5) -- cycle;
      \fill[gray!30] (H.corner 5) -- (H.corner 6) -- (H.corner 1) -- cycle;

      \filldraw (H.corner 1) circle (1.5pt);

      \node[anchor=south east] at (H.corner 1) {$v$};

      \foreach \i in {2,3,4,5,6,7,8} {
          \filldraw (H.corner \i) circle (1pt);
      }
      \draw[thick,black] (H.corner 4) -- (H.corner 2) (H.corner 5) -- (H.corner 1)  (H.corner 6) -- (H.corner 8);
      \draw[thick, dotted]  (H.corner 2) -- (H.corner 5) (H.corner 1) -- (H.corner 6);
      \draw[very thick,black] (H.corner 1) -- (H.corner 2) -- (H.corner 3) -- (H.corner 4) -- (H.corner 5) -- (H.corner 6) -- (H.corner 7) -- (H.corner 8) -- cycle;
  \end{tikzpicture}  \qquad\qquad
  \begin{tikzpicture}[scale=0.8, transform shape]
      \node[
          regular polygon,
          regular polygon sides=6,
          minimum size=3cm, 
          draw,
          thick,
          shape border rotate=60, 
          line join=round
      ] (H) at (0,0) {};

      \filldraw (H.corner 1) circle (1.5pt);

      \node[anchor=south east] at (H.corner 1) {$v$};

      \foreach \i in {2,3,4,5,6} {
          \filldraw (H.corner \i) circle (1pt);
      }
      \draw[thick,blue!80!black] (H.corner 1) -- (H.corner 4);
      \draw[thick,black] (H.corner 1) -- (H.corner 3) (H.corner 6) -- (H.corner 4);
      \draw[very thick,black] (H.corner 1) -- (H.corner 2) -- (H.corner 3) -- (H.corner 4) -- (H.corner 5) -- (H.corner 6) -- cycle;
  \end{tikzpicture}
\end{minipage}%
}

\caption{The contraction procedure. In each row, the two
partial triangulations of the octagon contract to the same marked
partial triangulation of the hexagon.}    \label{fig: contraction example}
\end{figure}

To invert the contraction, split the distinguished vertex back
into $v$ and $v'$, and simultaneously split its antipode.
Restore the orbit of $vw$ from the marked orbit.
For every other diagonal incident to the distinguished vertex,
attach its endpoint to $v'$ if it lies on the side of the
marked diagonal containing the boundary edge toward the image
of $v''$; otherwise, attach it to $v$.
Make the antipodal assignments simultaneously and leave all
remaining diagonals unchanged.

The only choice is whether to add the centrally symmetric
orbit of $v'w$.
These are exactly the two preimages, including when the marked
diagonal is a diameter.
If the target face has dimension $j$, it contains $a-1-j$
diagonal orbits.
The two preimages therefore have dimensions $j$ and $j+1$,
according as the optional orbit is present or absent.
Thus the faces in the second case contribute
$(1+q)f(\mathcal{B}_{a|a-2})$.
This completes the proof.
\end{proof}

\bibliographystyle{amsplain}
\bibliography{ref}{}
\end{document}